\documentclass[10pt]{amsart}

\usepackage{amsmath,amsfonts,amssymb,amsthm,epsfig,color}

\usepackage{esint}
\usepackage{color}
\usepackage{enumitem}
\usepackage{mathtools}
\mathtoolsset{showonlyrefs} 
\usepackage{import}

\usepackage{appendix}
\usepackage{cancel}
\usepackage{mathrsfs}
\usepackage{dsfont}
\usepackage{bbm}
\usepackage{bm}
\usepackage{graphicx}
\usepackage{subfig}
\usepackage{xcolor}
\usepackage{tikz}
\usetikzlibrary{patterns}
\usepackage{pdfsync}

\usepackage[final,allcolors=blue,colorlinks=true]{hyperref}
\usepackage[leqno]{amsmath}

\theoremstyle{plain}
\newtheorem{theorem}{Theorem}[section]
\newtheorem{lemma}[theorem]{Lemma}
\newtheorem{proposition}[theorem]{Proposition}

\newtheorem{coroll}[theorem]{Corollary}
\newtheorem{definition}[theorem]{Definition}
\theoremstyle{definition}

\newtheorem{remark}[theorem]{Remark}

\numberwithin{equation}{section}

\newcommand{\R}{\mathbb{R}}
\newcommand{\N}{\mathbb{N}}

\newcommand{\medint}{-\kern  -,395cm\int}
\newcommand{\medintdue}{-\kern  -,31cm\int}
\renewcommand{\div}{\mathrm{div}}

\newcommand{\la}{\langle}
\newcommand{\ra}{\rangle}
\newcommand{\pa}{\partial}

\renewcommand{\MR}[1]{\null}
 \newcommand{\fr}{\penalty-20\null\hfill\(\blacksquare\)}

\definecolor{ddorange}{rgb}{1,0.5,0}
\definecolor{ddcyan}{rgb}{0,0.2,1.0}

\newcommand{\medintinrigo}{-\kern -,34cm\int}

\title[Consistency of flat flows]{Consistency of flat flow solutions to the anisotropic\\ volume-preserving mean curvature flow }

\author[A. Kubin]{Andrea Kubin}
\address[Andrea Kubin]{Institut de Recherche en Math\'ematique et Physique (IRMP),
	Universit\'e catholique de Louvain, Chemin du Cyclotron 2, Box L7.01.05,
	1348 Louvain-la-Neuve, Belgium}
\email{andrea.kubin@uclouvain.be}

\begin{document}
	\begin{abstract} 
	 In this paper we consider flat flow solutions of the anisotropic volume-preserving mean curvature flow with mobility in $\R^n$, obtained by means of the discrete minimizing movements scheme introduced by Almgren, Taylor and Wang and by Luckhaus and Sturzenhecker. Using this scheme, we prove short-time existence and uniqueness of strong solutions of the anisotropic volume-preserving mean curvature flow with mobility, in every dimension and for sufficiently regular initial data. Moreover, we prove that every flat flow coincides with the classical solution as long as the latter exists, and that the discrete flows converge to it in $C^{2,\alpha}$.
	\end{abstract}
	
	\maketitle

\section{Introduction}
Over the last decades, variational schemes for geometric evolution equations having a gradient flow structure have attracted increasing interest in the mathematical community. In this direction, we recall the pioneering works of Almgren, Taylor and Wang~\cite{AlmTayWang1993} and of Luckhaus and Sturzenhecker~\cite{LuckSturz1995}, who introduced a minimizing movement scheme approximating the mean curvature flow; the limits of the resulting discrete flows, as the time step tends to zero, are called \emph{flat flows}. In this paper we use the scheme introduced in~\cite{AlmTayWang1993,LuckSturz1995}, in the form considered in~\cite{MSS2016} and, in the anisotropic setting, in~\cite{KimKwon2025}, to approximate the anisotropic volume-preserving mean curvature flow with mobility. This flow is described by the evolution law
\begin{equation}\label{eq:main}
	V_t = \psi^0(\nu_{E_t})\big( \overline{H}{}^{\varphi}_{E_t} - H^\varphi_{E_t} \big) \quad \text{on } \pa E_t, \qquad \overline{H}{}^{\varphi}_{E_t}:= \frac{\int_{\pa E_t} \psi^0(\nu_{E_t})\, H^\varphi_{E_t} \, d \mathcal{H}^{n-1}}{\int_{\pa E_t} \psi^0(\nu_{E_t}) \, d \mathcal{H}^{n-1}},
\end{equation}
where $(E_t)_{t}$ is a family of sets in $\R^n$, $\nu_{E_t}$ and $V_t$ denote the outer unit normal and the outer normal velocity of $\pa E_t$, respectively, and $\varphi,\psi:\R^n\to[0,+\infty)$ are norms which are smooth in $\R^n\setminus\{0\}$ and uniformly elliptic (see~\eqref{ellipticity_phi} and~\eqref{26_11_26_prima_pranzo} for the precise assumptions). The dual norm $\psi^0$ of $\psi$ plays the role of a mobility, $H^\varphi_{E_t}$ is the anisotropic mean curvature of $\pa E_t$, and $\overline{H}{}^{\varphi}_{E_t}$ is its average on $\pa E_t$ weighted by the mobility. Before describing our results in detail, we briefly discuss the motivations of our analysis. 

One of the main motivations for the study of~\eqref{eq:main} comes from its physical interpretation. Equation~\eqref{eq:main} describes the evolution of an interface whose normal velocity is determined by its anisotropic mean curvature, that is, by the first variation of a surface energy whose density $\varphi$ depends on the orientation of the interface. The velocity is weighted by the mobility $\psi^0(\nu_{E_t})$ and is determined up to the Lagrange multiplier $\overline{H}{}^{\varphi}_{E_t}$ associated with the volume constraint. Anisotropic surface energies and the corresponding curvature-driven motions are classical topics in materials science; see, for instance, the works of Cahn and Hoffman~\cite{CahnHoffman1972}, Gurtin~\cite{Gurtin1982}, Mullins~\cite{Mullins1956,Mullins1963} and Taylor~\cite{Taylor1991}. In this framework, the volume constraint accounts for incompressibility or mass conservation in closed systems, as in the dynamics of grains in polycrystalline materials~\cite{Mullins1956}, of vesicle membranes or of bubbles in anisotropic fluids, and~\eqref{eq:main} is closely related to the theories of constrained capillarity and of incompressible multiphase flows~\cite{AMcFW1998,EG1994}. From the physical point of view, such flows describe coarsening phenomena, the relaxation of crystals towards their equilibrium shapes and, more generally, the evolution of interfaces in materials science.

From the mathematical point of view, \eqref{eq:main} is a nonlocal quasilinear parabolic equation and, for sufficiently smooth initial sets, it admits a unique smooth solution for a short time; see, for instance,~\cite{ES1998} for the isotropic case. The long-time behaviour of the flow has been extensively studied, mostly in the isotropic case. A classical result of Huisken~\cite{H1987} shows that, if the initial set is convex, the solution exists for all times and converges exponentially fast to a ball. In the anisotropic case, Andrews~\cite{Andrews2001} proved that convex initial sets converge to the Wulff shape; see also~\cite{ALWX}. Similarly, the flow exists for all times and converges exponentially fast if the initial set is sufficiently close to a ball~\cite{ES1998} or, in the flat torus, to a strictly stable set~\cite{N2021,DGDKK}. In the crystalline case, the volume-preserving flow starting from a compact convex set was constructed in~\cite{BCCN2009}, where it is also proved that it converges, up to translations, to the Wulff shape with the same volume, while global existence in a nonconvex setting was addressed in~\cite{KKP2022}. However, for general initial sets, singularities may develop in finite time~\cite{M2001,MS2000}. In contrast with the curve shortening flow, under which embedded curves remain embedded until they shrink to a point, in the plane the volume-preserving flow may lose embeddedness in finite time, and this may happen while the curvature remains uniformly bounded up to the singular time; see~\cite{EI2005,M2001,MS2000}. Another substantial difference with respect to the mean curvature flow is that, because of the nonlocal term $\overline{H}{}^{\varphi}_{E_t}$, equation~\eqref{eq:main} does not satisfy a comparison principle. As a consequence, the level-set approach based on viscosity solutions, developed by Chen, Giga and Goto~\cite{CGG1991} and by Evans and Spruck~\cite{ES1991}, cannot be applied directly; nevertheless, Kim and Kwon~\cite{KK2020} constructed viscosity solutions of the isotropic volume-preserving mean curvature flow for star-shaped sets. These facts motivate the study of weak solutions of~\eqref{eq:main} defined by variational methods.

The starting point of the variational approach of~\cite{AlmTayWang1993,LuckSturz1995} is the gradient flow structure of the mean curvature flow: at least formally, the evolving boundaries move in the direction of steepest descent of the perimeter with respect to an $L^2$-type metric on normal velocities. However, the natural candidate metrics are completely degenerate, in the sense that the induced geodesic distance between two hypersurfaces vanishes identically~\cite{MM2006}, so that the gradient flow cannot be constructed directly by means of the general theory of gradient flows in metric spaces~\cite{DeG1993,AGS2005}. A natural question is therefore whether one can design a minimizing movement scheme that captures this gradient flow structure and has the following two properties:
\begin{itemize}
	\item[(i)] it provides a notion of weak solution which is defined globally in time, is H\"older continuous in time with respect to the $L^1$-convergence of sets, and is therefore able to continue the evolution past the singularities that may develop along the flow;
	\item[(ii)] these weak solutions coincide with the classical solution as long as the latter exists, that is, up to the first singular time.
\end{itemize}
The flat flows introduced in~\cite{AlmTayWang1993,LuckSturz1995} provide a notion of weak solution satisfying~(i), and the main purpose of this paper is to establish property~(ii) for~\eqref{eq:main}.

In our setting we use the following modification of the algorithm of~\cite{AlmTayWang1993,LuckSturz1995}, as in~\cite{KimKwon2025}: given an initial set $E_0 \subset \R^n$ with $|E_0|=1$ and a time step $h>0$, the sets $E_k$, $k \geq 1$, are obtained iteratively by minimizing the functional
\begin{equation}\label{17072025_1}
	E \mapsto P_\varphi(E)+ \frac{1}{h}\mathcal{D}^\psi(E,E_{k-1})+ \frac{1}{\sqrt{h}}\big||E|-1\big|,
\end{equation}
where $P_\varphi$ is the anisotropic perimeter defined in~\eqref{def_anis_perim} (see also~\eqref{perim_reduced_bdry}) and
\[
\mathcal{D}^\psi(E,E_{k-1}):=\int_{E \Delta E_{k-1}} {\rm dist}^\psi_{\pa E_{k-1}}(x)\,dx
\]
is the one-half squared $L^2$-``distance'' of~\cite{AlmTayWang1993,LuckSturz1995}, computed with respect to the norm $\psi$. The last term in~\eqref{17072025_1} is a volume penalization, introduced in~\cite{MSS2016} in the isotropic case, which replaces the volume constraint. Accordingly, the flat flows are defined as the cluster points, as $h\to0^+$, of the piecewise constant families of sets $(E^h_t)_{t\geq0}$, with $E^h_t:=E_k$ for $t\in[kh,(k+1)h)$, generated by the variational procedure just described, the convergence being the $L^1$-convergence of sets, locally uniformly in time; see Definition~\ref{12092023def1}.

We recall that property~(i) for the scheme~\eqref{17072025_1} has already been established in~\cite{MSS2016} in the isotropic case and in~\cite{KimKwon2025} in the anisotropic one. Property~(ii), which is the main object of this paper, is often referred to in the literature as the \emph{consistency} of the scheme.
The main results of this paper are two: a short-time existence result for~\eqref{eq:main}, which is obtained by means of the minimizing movement scheme~\eqref{17072025_1} only (Theorem~\ref{thm:short_time}), and the consistency of the scheme, that is, property~(ii) (Theorem~\ref{thm:consistency}). Let us now recall the consistency results available in the literature.
 For the anisotropic volume-preserving mean curvature flow with regular anisotropies, the consistency of flat flows was proved in~\cite{KLMP2025} in the planar case, by means of a different approximation of the $L^2$-metric between curves. Outside the class of regular anisotropies considered here, we also mention~\cite{CKub}, which deals with the planar crystalline case for rectangular initial sets and where the analysis is carried out both in the continuum setting and in the discrete setting of crystals in the square lattice. Moreover, in the planar crystalline case, the consistency of flat flows for regular initial sets was recently proved in~\cite{Kim2026}. In the isotropic case without mobility, that is, for $\varphi=\psi=|\cdot|$, the consistency of flat flows was proved by Julin and Niinikoski~\cite{JN}.

However, only some of the geometric estimates of~\cite{JN} can be carried over to our setting, while the strategy developed by Julin and Niinikoski to prove the regularity estimates and to iterate them along the scheme relies on two tools which do not seem to be adaptable to the anisotropic setting. The first one is the pair of identities
\[
\Delta_{\pa E}\,x=-H_E\,\nu_E \qquad \text{and} \qquad \Delta_{\pa E}\,\nu_E=-|B_E|^2\nu_E+\nabla_{\pa E}H_E \qquad \text{on } \pa E,
\]
where $\Delta_{\pa E}$ denotes the Laplace--Beltrami operator on $\pa E$ (see~\eqref{LaplaceBeltraimiop}) and $B_E$ the second fundamental form of $\pa E$. These identities play a fundamental role in their analysis, but they have no exact counterpart for the anisotropic mean curvature. The second one is the two-point function method due to Huisken, which~\cite{JN} adapt to the discrete setting; however, this construction is tailored to Euclidean balls and, to the best of our knowledge, no two-point quantity with analogous properties is available in the anisotropic setting. For this reason, we follow a different approach, introduced in~\cite{CFJKsd} to prove the consistency of the flat flow of the surface diffusion flow in three dimensions. This approach is based on high-order Sobolev estimates, uniform with respect to the time step, which do not rely on the identities above or on any two-point function. We now point out two main novelties of our analysis with respect to~\cite{CFJKsd}. First, we extend the argument, which in~\cite{CFJKsd} is three-dimensional, to every dimension $n\geq2$, by estimating the curvature of the discrete flow in $H^{2m}$ with $m$ depending on $n$. Second, we deal with the anisotropy and the mobility, which turn the leading operator of the Euler--Lagrange equation into a divergence-form operator with coefficients depending on the normal, not commuting with the powers of the Laplace--Beltrami operator; this requires commutator formulas of arbitrary order on hypersurfaces (see Appendix~\ref{appendix}). Compared with~\cite{JN}, the only price to pay is that we have to assume more regularity on the initial set, and that the required regularity increases with the dimension (see Theorem~\ref{thm:short_time}).

Our main results can be summarized as follows. Let $E_0\subset\R^n$, $n\geq2$, be a bounded and sufficiently regular set with $|E_0|=1$.  In Theorem~\ref{thm:short_time} we prove that there exists $\sigma_0>0$, depending only on $n$, $\varphi$, $\psi$, on the radius of the uniform ball condition satisfied by $E_0$, on the radius of a ball containing $E_0$ and on $\|H_{E_0}\|_{H^{2m}(\pa E_0)}$ (see Theorem~\ref{thm:short_time} for the precise definition of $m$), such that, for $h$ small, the discrete flat flows starting from $E_0$ are normal graphs over $\pa E_0$ in $[0,\sigma_0]$, with height functions bounded in $C^{2,\beta}(\pa E_0)$ uniformly with respect to $h$, and converge in $C^{2,\alpha}$ to the unique strong solution of~\eqref{eq:main} with initial datum $E_0$. In particular, Theorem~\ref{thm:short_time} provides a direct proof, based only on the minimizing movement scheme, of the short-time existence and uniqueness of strong solutions of~\eqref{eq:main}. In Theorem~\ref{thm:consistency} we prove that, if the classical solution of~\eqref{eq:main} starting from $E_0$ exists in $[0,T^*)$, then every flat flow starting from $E_0$ coincides with it in $[0,T^*)$, and the discrete flat flows converge to it in $C^{2,\alpha}$, uniformly on every interval $[0,T]$ with $T<T^*$.

We now describe the strategy of the proof, which consists of four main steps. In the first step (Section~\ref{sec:hausdorff}) we prove some geometric estimates for the incremental problem: if $E_{k-1}$ satisfies the uniform ball condition with radius $r_0$, then every minimizer $E_k$ of~\eqref{17072025_1} has volume $1$ and satisfies $\sup_{E_k\Delta E_{k-1}}|d_{E_{k-1}}|\leq Ch/r_0$ (Lemma~\ref{lemma:vicinanza_h}); this is the only estimate in which the strategy of~\cite{JN} carries over naturally to our setting. As a consequence, we prove that the minimizers are $\Lambda$-minimizers of the anisotropic perimeter, with $\Lambda$ independent of $h$ (Lemma~\ref{lemma:F_Lambda_min}), and that $\pa E_k$ is a normal graph over $\pa E_{k-1}$ with a small height function $u_k$ (Proposition~\ref{prop:regularity_F}). In the second step (Section~\ref{sec:regularity}) we prove regularity estimates for $u_k$ and for the curvature of $\pa E_k$ in high-order Sobolev norms, which are uniform with respect to $h$ (Proposition~\ref{lem:upgrade_regularity_u} and Lemma~\ref{lem:geometric_regularity_F}). This part of the analysis relies on elliptic regularity estimates for the Euler--Lagrange equation~\eqref{eq:Euler_Lagrange_u} of the incremental problem, written on the reference hypersurface $\pa E_{k-1}$. As anticipated above, this requires the commutator formulas of Appendix~\ref{appendix} (see Lemma~\ref{lem:iterated_commutator}) and a careful control of the remainder terms in~\eqref{eq:Euler_Lagrange_u} (see Lemma~\ref{lem:estimate_R3}). In the third step (Section~\ref{iterazionesezione}) we prove an iteration lemma of parabolic type, which allows us to propagate these estimates along the scheme (Lemma~\ref{lem:iteration}). Finally, in the fourth step (Section~\ref{sec:proof_main}) we prove Theorems~\ref{thm:short_time} and~\ref{thm:consistency}. 

The paper is organized as follows. In Section~\ref{sec:preliminaries} we introduce the notation used throughout the paper, recall some notions of Riemannian geometry, the function spaces involved and some interpolation inequalities, and collect some properties of sets of finite anisotropic perimeter, of $\Lambda$-minimizers of the anisotropic perimeter and of the $L^2$-``distance'' $\mathcal{D}^\psi$; at the end of the section we define the minimizing movement scheme and the flat flow solutions. In Section~\ref{sec:hausdorff} we estimate the Hausdorff distance between the minimizers of the incremental problem and the previous set of the scheme, and we prove that these minimizers are $\Lambda$-minimizers of the anisotropic perimeter. Section~\ref{sec:regularity} is devoted to the regularity estimates for the height function and for the curvature of the minimizers of the incremental problem, and Section~\ref{iterazionesezione} to the proof of the iteration lemma. In Section~\ref{sec:proof_main} we state and prove our main results, namely Theorems~\ref{thm:short_time} and~\ref{thm:consistency}. Finally, Appendix~\ref{appendix} contains the commutator formulas on hypersurfaces used in Section~\ref{sec:regularity}, and Appendix~\ref{appendixb} an elliptic estimate for the anisotropic mean curvature.

	\section{Preliminaries}\label{sec:preliminaries}
	\subsection{Notation and conventions of the paper}\label{sezioneprel}
	Throughout the paper we work in the $n$-dimensional Euclidean space $\R^n$, $n \geq 2$, endowed with the standard inner product $x \cdot y$ and the associated Euclidean norm $\lvert \cdot \rvert$. We denote by $\{e_1, \dots, e_n\}$ the canonical basis of $\R^n$ and we write the points of $\R^n$ as $x=(y,t)$ with $y \in \R^{n-1}$ and $t \in \R$, whenever convenient. For $x \in \R^n$ and $r > 0$ we set
	\[
	B_r(x) := \{ z \in \R^n : \lvert x - z \rvert < r \},
	\]
	and we simply write $B_r := B_r(0)$. Similarly, for $y \in \R^{n-1}$ we set $ B'_r(y):= \{z \in \R^{n-1}: | z- y | <r\}$ and we simply write $B'_r:= B'_r(0)$. If $r=+ \infty$, we use the convention $B_{+ \infty}(x)=\R^n$. For a set $E \subset \R^n$, we denote by $\mathrm{cl}(E)$ and $\mathrm{int}(E)$ its closure and its interior, respectively, with respect to the Euclidean topology. If $E$ is Lebesgue measurable, $\lvert E \rvert$ denotes its Lebesgue measure. For $s \in [0,n]$, $\mathcal{H}^s$ denotes the $s$-dimensional Hausdorff measure.  Finally, $C(\star, \dots, \star)$ denotes a positive constant depending only on the parameters $\star, \dots, \star$, whose value may change from line to line; the dependence on the dimension $n$ is always understood and will not be indicated explicitly.
	\subsection{Distance function, regular sets, anisotropy and anisotropic mean curvature}
	\subsubsection{Distance function}
	In what follows, $\psi : \R^n \to [0,+\infty)$ denotes a regular strictly convex norm, i.e., a norm on $\R^n$ such that $\psi \in C^\infty(\R^n \setminus \{0\})$ and
	\begin{equation}\label{26_11_26_prima_pranzo}
		\begin{split}
			\nabla^2 \psi(\nu) \xi \cdot \xi \geq J_\psi |\xi|^2 \quad &\text{ for every } \nu, \xi \in \R^n \text{ with } |\nu|=1 \text{ and } \nu \cdot \xi=0,\\
				c_\psi |\xi| \leq \psi(\xi) \leq C_\psi |\xi|\quad &\text{ for every }\xi \in \R^n,
		\end{split}
	\end{equation}
where $J_\psi, c_\psi, C_\psi>0$. We denote by $\psi^0(x)= \sup_{y \in \R^n \setminus \{0\}} (x \cdot y) / \psi(y)$ the dual norm of $\psi$. Given a set $E\subset\R^n$ and a point $x\in\R^n$, we denote by $\mathrm{dist}_E^\psi(x)$ the distance from $x$ to $E$, namely
	\[
	\mathrm{dist}_E^\psi(x):=\inf_{y\in E}\psi( x-y) .
	\]
 The \emph{signed distance function} to $E$ is defined by
	\begin{equation}\label{distsd}
		d_E^\psi(x):=
		\begin{cases}
			\mathrm{dist}_E^\psi(x) & \text{if } x\in\R^n\setminus E,\\[2pt]
			-\mathrm{dist}_{\R^n\setminus E}^\psi(x) & \text{if } x\in E.
		\end{cases}
	\end{equation}
	Observe that $\lvert d_E^\psi(x)\rvert=\mathrm{dist}_{\pa E}^\psi(x)$ for every $x\in\R^n$.
 Given $\delta > 0$, we define the $(\delta,\psi)$-neighborhood of $E \subset \R^n$ by
	\begin{equation}\label{def_neighbourhood}
		\mathcal{I}_{\delta}^\psi(E) := \left\{ x \in \R^n :\, \mathrm{dist}_E^\psi(x) < \delta \right\}.
	\end{equation}
If $\psi$ coincides with the Euclidean norm, we simply write ${\rm dist}_E,\, d_E$ and $\mathcal{I}_{\delta}(E)$.
	\subsubsection{Regular sets}
	
	We begin by recalling the definitions of the uniform ball condition and of $C^{k,\alpha}$-regular sets.
	\begin{definition}
		We say that a set $E \subset \mathbb{R}^n$ satisfies the \emph{uniform ball condition} (\textsc{UBC}) with radius $r_0>0$ if, for every $x \in \partial E$, there exist balls $B_{r_0}(x_{+})$ and $B_{r_0}(x_{-})$ such that
		\begin{equation}
			B_{r_0}(x_{+}) \subset \R^n \setminus E, \quad B_{r_0}(x_{-}) \subset E \text{ and } x \in \pa B_{r_0}(x_{+}) \cap \pa B_{r_0}(x_{-}).
		\end{equation}

		A set $E \subset \R^n$ is said to be $C^{k,\alpha}$-regular, for some integer $k \geq 1$ and $ \alpha \in [0,1]$, if for every $x \in \pa E$ there exist $r>0$ and a function $f \in C^{k,\alpha}(\R^{n-1})$ such that, up to an isometry of $\R^n$,
		\begin{equation}\label{27_11_26_dopo_pranzo}
			B_r(x) \cap  E = B_r(x) \cap \left\{ (y,t) \in \R^n : \, t \leq f(y),\, y \in \R^{n-1}  \right\}.
		\end{equation}
	\end{definition}
	If $E$ satisfies the \textsc{UBC} with radius $r_0$, then, for every $x \in \pa E$, up to an isometry of $\R^n$, one has
	\begin{equation}\label{24112025form1}
		B_{\frac{r_0}{2}}(x) \cap E = B_{\frac{r_0}{2}}(x) \cap \left\{ (y,t) \in \R^n : \, t \leq f(y),\, y \in \R^{n-1}  \right\},
	\end{equation}
	where the isometry maps $x$ to $0$, $x_+$ to $r_0e_n$ and $x_-$ to $-r_0e_n$, and $f \in C^{1,1}(\R^{n-1})$ satisfies $f(0)=0$, $\nabla f(0)=0$, $\|\nabla f\|_{L^\infty(B'_{r_0/2})} \leq C$ and $\|\nabla^2 f\|_{L^\infty(B'_{r_0/2})} \leq \frac{C}{r_0}$ for a constant $C>0$ depending only on $n$ (see, for instance,~\cite[Theorem 2.6]{Da2018},~\cite[Proposition 2.7]{JN},~\cite[Proposition 2.1]{MM2000}).  We now recall the definition of uniform $C^{k,\alpha}$-regularity.
	\begin{definition}
		Let $k \geq 1$ and $ \alpha \in [0,1]$. A set $E \subset \R^n$ is said to be uniformly $C^{k,\alpha}$-regular with constants $r_0>0,\,C_0>0$ if it satisfies the \textsc{UBC} with radius $r_0$ and the function $f $ appearing in~\eqref{24112025form1} satisfies $ \| f \|_{C^{k,\alpha}(B'_{\frac{r_0}{2}}) } \leq C_0$.
	\end{definition}
	Below we introduce some objects that will be used repeatedly throughout the paper. Let $E \subset \R^n$ be a bounded $C^1$-regular set.
	\begin{itemize}\label{26082026itemize}
		\item For every $x \in \partial E$ we denote by $\nu_E(x)$ the outward unit normal vector.
		\item For every $x \in \pa E$ we denote by $T_{x} \pa E := \langle \nu_E(x) \rangle^{\bot}$ the tangent hyperplane to $\pa E$ at $x$.
		\item We define the matrix-valued map
		\begin{equation}
			P_{\pa E}: \pa E \rightarrow \R^{n \times n}, \quad  P_{\pa E}(x):= I- \nu_{E}(x) \otimes \nu_E(x).
		\end{equation}
		For every $x \in \pa E$, the matrix $P_{\pa E}(x)$ is the orthogonal projection onto the tangent hyperplane $T_x \pa E$.
		\item Given $m \geq 1$ and $X \in C^1(\R^n, \R^m)$, we define the tangential differential of $X$ as the map $ \nabla_{\pa E} X : \pa E \rightarrow \R^{m \times n}$ given by
		\begin{equation}
			\nabla_{\pa E} X= \nabla X P_{\pa E}= \nabla X- \nabla X \nu_E \otimes \nu_E.
		\end{equation}
		\item For $X \in C^1(\R^n, \R^n)$, we define the tangential divergence of $X$ by $\div_{\pa E} X= {\rm tr} (\nabla_{\pa E} X)$.
		\item For every $x\in \partial E$, we denote by $I_x$ the natural inclusion of $T_x \pa E$ into $\R^n$, namely the linear map $I_x : T_x \pa E \rightarrow \R^n$, $ I_x \tau := \tau$.
		\item The tangential Jacobian of $X \in C^1(\R^n,\R^n)$ at $x\in \partial E$ is then defined as
		\begin{equation}\label{26082026Jaco}
			J_{\pa E} X(x):= \sqrt{ \det \left( \left( \nabla_{\pa E} X(x)I_x \right)^T \left( \nabla_{\pa E} X(x)I_x \right)  \right)  }.
		\end{equation}
	\end{itemize}
	Assume now that $ E \subset \R^n$ is a bounded $C^2$-regular set that satisfies the \textsc{UBC} with radius $r_0$. We collect below further definitions and properties that will be used repeatedly throughout the paper.
	\begin{itemize}
		\item The projection $\pi_{\pa E}$ onto $\pa E$ is well defined on $\mathcal{I}_{r_0}(\pa E)$, $d_E \in C^2( \mathcal{I}_{r_0}(\pa E))$, $ | \nabla d_E (x)|=1$ for every $x \in \mathcal{I}_{r_0}(\pa E)$, and
		\begin{equation}
			x=\pi_{\pa E}(x)+ d_E(x)\nabla d_E(x) \text{ for every }x \in \mathcal{I}_{r_0}(\pa E).
		\end{equation}
		\item For $X \in C^1(\pa E, \R^m)$, the tangential differential of $X$ is defined by extending $X$ to a tubular neighborhood of $\partial E$ via $\widetilde{X}:= X \circ \pi_{\pa E}$ and setting $ \nabla_{\pa E} X:= \nabla_{\pa E} \widetilde{X}$.
		\item For $X \in C^1(\pa E, \R^n)$, we define the tangential divergence of $X$ by $ \div_{\pa E} X:=\div_{\pa E} \widetilde{X}$.
		\item We denote by $B_E:= \nabla_{\pa E} \nu_E$ the symmetric matrix associated with the second fundamental form. For every $x \in \pa E$, we have
		$$B_E(x)= \sum_{i=1}^{n-1} \kappa_i(x) \, \tau_i(x) \otimes \tau_i(x),$$
		where $\kappa_1, \dots, \kappa_{n-1}$ are the principal curvatures and $\tau_1, \dots, \tau_{n-1}$ are the associated (orthonormal) principal directions in the tangent hyperplane $T_x \pa E$. We observe that $|\kappa_i(x)| \leq 1/r_0$ for every $i \in \{1,\dots,n-1\}$, and hence $ \vert B_E (x) \vert \leq \sqrt{n-1}/r_0$ for every $x \in \pa E$.
		\item We define the mean curvature of $\pa E$ at $x$ by $H_E(x):= {\rm tr} \left( B_E(x) \right)$, so that $H_E= \sum_{i=1}^{n-1} \kappa_i$.
		\item For $f \in C^2(\pa E)$, we define the Laplace--Beltrami operator by
		\begin{equation}\label{LaplaceBeltraimiop}
			\Delta_{\pa E} f:= \div_{\pa E} \nabla_{\pa E}f = \mathrm{tr}\big( \nabla_{\pa E}^2 \widetilde{f} \,\big).
		\end{equation}
		\item For every vector field $ X \in C^1(\pa E,\R^n)$, the divergence theorem on $\partial E$ reads
		\begin{equation}
			\int_{\pa E}\div_{\pa E} X \, d \mathcal{H}^{n-1}= \int_{\pa E} H_E \left( X \cdot \nu_E \right) \, d \mathcal{H}^{n-1}.
		\end{equation}
	\end{itemize}
	We now recall the definition of a normal graph.
	\begin{definition}
		Let $E \subset \R^n$ be a bounded $C^2$-regular set that satisfies the \textsc{UBC} with radius $r_0$.  Let $F \subset \R^n$ be a bounded set. We say that $\pa F$ is a normal graph over $\pa E$ if there exists a function $u: \pa E \rightarrow (-r,r)$ with $r < r_0$, called the height function, such that
		\begin{equation}
			\pa F= \{ x + u(x)\nu_{E}(x) : x \in \pa E\} \text{ and } E \Delta F \subset {\rm cl} \big( \mathcal{I}_r(\pa E) \big).
		\end{equation}
	\end{definition}
\subsubsection{Anisotropy and anisotropic mean curvature}
Throughout the paper, $\varphi : \R^n \rightarrow [0,+\infty)$ denotes a regular strictly convex norm, namely a norm on $\R^n$ such that $\varphi \in C^\infty(\R^n \setminus \{0\})$ and there exists $J_\varphi>0$ such that
\begin{equation}\label{ellipticity_phi}
	\begin{split}
	\nabla^2 \varphi(\nu) \xi \cdot \xi \geq J_\varphi |\xi|^2 \quad &\text{for every } \nu, \xi \in \R^n \text{ with } |\nu|=1 \text{ and } \nu \cdot \xi=0,\\
		c_\varphi |\xi| \leq \varphi(\xi) \leq C_\varphi |\xi| \quad&\text{ for every }\xi \in \R^n,
	\end{split}
\end{equation}
where $c_\varphi,\,C_\varphi>0$. We denote by $\varphi^0(\xi):= \sup_{\eta \in \R^n \setminus \{0\}} \frac{\xi \cdot \eta}{\varphi(\eta)}$ the dual norm of $\varphi$. Given a $C^2$-regular set $E \subset \R^n$, we define the \emph{anisotropic mean curvature} of $\pa E$ by
\begin{equation}\label{def_anis_curv}
	H^\varphi_E:= \div_{\pa E} \big( \nabla \varphi(\nu_E) \big)= {\rm tr}\big( \nabla^2 \varphi(\nu_E) B_E \big).
\end{equation}
	\subsection{Riemannian geometry notation for embedded manifolds}
In this subsection, we recall standard notation from Riemannian geometry. For a complete treatment of the topic, we refer to~\cite{DoCarmobook, KobayashiNomizu1963, LeeBook, LeeBook2018}.  Let $E \subset \R^n$ be a bounded $C^\infty$-regular set; the notation introduced below is also used when $E$ is only $C^m$-regular, $m \geq 2$. The boundary $\pa E$ is an $(n-1)$-dimensional embedded submanifold of $\R^n$ and carries the natural Riemannian structure $g$ induced by the Euclidean metric of $\mathbb{R}^n$. We will always identify the tangent hyperplane $T_p \pa E \subset \R^n$ with the tangent space of $\pa E$ at $p$ in the sense of differential geometry. Given an open neighborhood $U \subset \pa E$ of a point $p \in \pa E$, a local frame on $U$ is a family $\{ E_1(q),\dots,E_{n-1}(q)\}_{q \in U}$ such that $ \{ E_1(q),\dots,E_{n-1}(q)\}$ is a basis of $T_q \pa E$ for every $q \in U$ and the maps $q \in U \mapsto E_i(q)$, $i=1,\dots,n-1$, are smooth sections of the tangent bundle $T \pa E$ over $U$. Given two vectors $X_p, Y_p \in T_p \pa E$, we denote their inner product by $ g( X_p, Y_p )$. In local coordinates, we have $ g( X_p, Y_p ) = \sum_{i,j=1}^{n-1}g_{ij}(p)X_p^iY_p^j$ and, thanks to our identification, $g( X_p, Y_p )= X_p \cdot Y_p$. Throughout the paper, we also use the notation $\langle \cdot, \cdot \rangle_p$ when no ambiguity arises. We denote by $\mathfrak{X}(\pa E)$ the space of smooth vector fields on $\pa E$ and by $\mathfrak{X}^*(\pa E)$ the space of smooth $1$-forms. Given $h, k \in \N$, we denote by $T^{(h,k)}(T\pa E)$ the space of $(h,k)$-tensor fields on $\pa E$; namely, $F \in T^{(h,k)}(T\pa E)$ if and only if $F$ is a $C^\infty(\pa E)$-multilinear map
\begin{equation}
	F :\underbrace{\mathfrak{X}^*(\pa E) \times \cdots \times \mathfrak{X}^*(\pa E)}_{h \text{ factors}} \times \underbrace{\mathfrak{X}(\pa E) \times \cdots \times \mathfrak{X}(\pa E)}_{k \text{ factors}} \rightarrow C^\infty(\pa E).
\end{equation}
The inner product extends in a natural way to tensor fields. We denote the Levi-Civita connection on $\pa E$ by $\overline{\nabla}$. Given $X, Y \in \mathfrak{X}(\pa E)$, in a local frame near $p \in \pa E$, the Levi-Civita connection can be expressed as
\begin{equation}\label{conessioneskaska}
	\overline{\nabla}_X Y= \sum_{i,j,k=1}^{n-1} \big( X^i E_i(Y^k)+ X^i Y^j \Gamma_{ij}^k  \big) E_k,
\end{equation}
where $\Gamma^{k}_{ij}$ are the Christoffel symbols. Given a function $f \in C^\infty(\pa E)$, we define
\begin{equation}
	\overline{\nabla}f (X):= \overline{\nabla}_X f=  X (f) \text{ for every } X \in \mathfrak{X}(\pa E),
\end{equation}
that is, $\overline{\nabla}f \in \mathfrak{X}^*(\pa E)$. We denote the components of the covariant derivative of $f$ in a local frame by $ \overline{\nabla}_{i} f:= \overline{\nabla}_{E_i} f$. We denote by $\overline{\nabla}T \in T^{(h,k+1)}(T\pa E)$ the covariant derivative of a smooth tensor field $T \in T^{(h,k)}(T\pa E)$; for the definition, see~\cite{LeeBook}. We also recall that the $m$-th covariant derivative of a tensor field $T \in  T^{(h,k)}(T\pa E)$ is $ \overline{\nabla}^{m} T  \in T^{(h,k+m)}(T\pa E) $. Let $X \in \mathfrak{X}(\pa E)$. Since $\mathfrak{X}(\pa E)= T^{(1,0)}(T\pa E)$, we have $\overline{\nabla} X \in  T^{(1,1)}(T\pa E)$. Via the canonical identification of $T^{(1,1)}(T \pa E)$ with $ \mathrm{End}(T \pa E)$, we may therefore regard $\overline{\nabla}X$ as an endomorphism of the tangent bundle $T \pa E$, and the intrinsic divergence of $X$ is ${\rm tr} (\overline{\nabla} X)$. Thanks to the identification of tangent spaces, for every $X \in \mathfrak{X}(\pa E)$ and $\tau \in T_p \pa E$ we have
\begin{equation}\label{Gauss_formula}
	\nabla_{\pa E} X(p)\, \tau= \overline{\nabla}_\tau X(p) - \big( B_E(p) X(p) \cdot \tau \big) \nu_E(p),
\end{equation}
where $\nabla_{\pa E}X$ is the tangential differential of $X$ regarded as a map $\pa E \to \R^n$; see \cite[Chapter 6]{DoCarmobook}. Since $\nabla_{\pa E}X\, \nu_E=0$, taking the trace in~\eqref{Gauss_formula} we immediately obtain ${\rm tr}(\overline{\nabla}X)= \div_{\pa E} X$. We denote by ${\rm grad}\, (f)$ the intrinsic gradient of $f$ on $\pa E$. In a local frame, it is given by $ {\rm grad\,} (f)= \sum_{i,j=1}^{n-1}(g^{ij} \overline{\nabla}_{E_j} f )E_i$,
where $ (g^{ij})$ denotes the inverse of the metric matrix $(g_{ij})$. Thanks to the identification of $T_p \pa E$ with a subspace of $\R^n$, it is natural to regard ${\rm grad} \,( f)$ as a vector in $\R^n$. With this identification, $(\nabla_{\pa E} f)^T = {\rm grad}(f)$; with a slight abuse of notation, we identify $\nabla_{\pa E} f$ with its transpose and with $\overline{\nabla} f$, in particular in expressions such as $\div_{\pa E}\nabla_{\pa E} f$. In other words, first-order tangential and covariant derivatives of functions coincide, and we use the notation $\nabla_{\pa E}$ and $\div_{\pa E}$ for the gradient and the divergence on $\pa E$. For derivatives of order $k \geq 2$ we use the covariant derivative $\overline{\nabla}^k$. The only exception is the tangential Hessian of $f \in C^2(\pa E)$,
\begin{equation}\label{tang_Hessian}
	\nabla^2_{\pa E} f:= \nabla_{\pa E}\big( \nabla_{\pa E} f\big) \in \R^{n \times n},
\end{equation}
which, by~\eqref{Gauss_formula} applied to $X= \nabla_{\pa E} f$, is related to the covariant Hessian by
\begin{equation}\label{Hessian_relation}
	\nabla^2_{\pa E} f= \overline{\nabla}^2 f - \nu_E \otimes B_E \nabla_{\pa E} f ,
\end{equation}
where $\overline{\nabla}^2 f$ is regarded, via the metric, as the symmetric endomorphism $P_{\pa E} \nabla^2_{\pa E} f P_{\pa E}$ of $T_p \pa E$. In particular, $\nabla^2_{\pa E} f \, \nu_E=0$, ${\rm tr}\big( M \nabla^2_{\pa E} f \big)= {\rm tr}\big( M \overline{\nabla}^2 f \big)$ for every matrix $M$ with $M \nu_E=0$, and the Laplace--Beltrami operator defined in~\eqref{LaplaceBeltraimiop} satisfies
\begin{equation}
	\Delta_{\pa E} f= \div_{\pa E} \nabla_{\pa E} f = {\rm tr}\big( \nabla^2_{\pa E} f \big) = {\rm tr}_g \big(  \overline{\nabla}^2 f\big),
\end{equation}
where the metric trace of $\overline{\nabla}^2 f$ is taken with respect to the two covariant indices.
Finally, for every $p \in \pa E$ the second fundamental form of $\pa E$ at $p$ is a symmetric bilinear form on $T_p \pa E$; by the identification of tangent spaces, it coincides with the restriction $B_E(p) |_{T_p \pa E \times T_p \pa E}$, and we denote it again by $B_E$. In particular, $\overline{\nabla}^k B_E$ denotes the $k$-th covariant derivative of this $(0,2)$-tensor field. We adopt the notation $S \star T$ from~\cite{Hamilton1982, Mantegazza2002} to denote any tensor obtained as a linear combination, with universal coefficients, of contractions of some indices of the tensors $S$ and $T$ by means of the metric $g$ and its inverse. In the rest of the paper, we will also use the Einstein summation convention over repeated indices.

With the differential-geometric tools just introduced, we can state the following lemma, which provides an expansion of the anisotropic mean curvature of a set whose boundary is a normal graph over a reference manifold, with the remainder expressed in terms of the second fundamental form and of the covariant derivatives of the height function. For the proof in the three-dimensional case we refer to \cite[Lemma 3.7]{KubKub2026}; the argument extends verbatim to every dimension $n \geq 2$. For the isotropic case, see \cite[Lemma 2.5]{CFJKsd}.
\begin{lemma}
	\label{lem:expand-mean-curv}
	Assume that $E\subset\R^n$ is $C^3$-regular and satisfies the \textsc{UBC} with radius $r_0$, and that $F\subset\R^n$ is a $C^2$-regular set such that $\pa F$ is a normal graph over $\pa E$ with height function $u \in C^2(\pa E)$ satisfying $\| u\|_{L^\infty(\pa E)} \leq \frac{r_0}{4}$. Then, for every $x \in \pa E$, we have
	\begin{equation}\label{eq:expand-anis-curv}
	H^\varphi_F(U(x)) = - {\rm tr}\Big( \nabla^2 \varphi\big(\nu_E(x)\big) \nabla^2_{\pa E}u(x) \Big)  + H^\varphi_E(x) + R_0(x),
	\end{equation}
	where $U(x):= x+ u(x)\nu_E(x)$. The error term is of the form
	\begin{equation}
		\label{eq:error-R-0}
		R_0 = \la  A_1(u B_E ,\nabla_{\pa E} u, \nu_E ),  \overline{\nabla}^2 u  \ra +  \la  A_2(u B_E,\nabla_{\pa E} u, \nu_E ) ,  \overline{\nabla}  (u B_E)\ra  + a_0(u,\nabla_{\pa E}  u , B_E, \nu_E),
	\end{equation}
	where $A_1,A_2$ are smooth tensor fields such that $A_i(0,0,\cdot) = 0$, $i=1,2$, and $a_0$ is a smooth function with $a_0(0,0,\cdot,\cdot) = 0$.
\end{lemma}
Since $\nabla^2 \varphi(\nu_E)\nu_E=0$, by~\eqref{Hessian_relation} the leading term in~\eqref{eq:expand-anis-curv} can equivalently be written as ${\rm tr}\big( \nabla^2 \varphi(\nu_E) \nabla^2_{\pa E}u \big)= {\rm tr}\big( \nabla^2 \varphi(\nu_E) \overline{\nabla}^2u \big)$. This term can also be rewritten in divergence form. We set
\begin{equation}\label{derivsecvarphi}
	\mathcal{A}(\nu_E):= \nabla^2 \varphi(\nu_E) \quad \text{on } \pa E.
\end{equation}
Since $\nabla^2 \varphi(\nu_E)$ is symmetric and $\nabla^2 \varphi(\nu_E) \nu_E=0$, we have $\nu_E \cdot \mathcal{A}(\nu_E) v= \mathcal{A}(\nu_E)\nu_E \cdot v=0$ for every $v \in \R^n$, that is, $(I- \nu_E \otimes \nu_E) \mathcal{A}(\nu_E)= \mathcal{A}(\nu_E)$. Hence, for every $x \in \pa E$, $\mathcal{A}(\nu_E)(x)$ maps $T_x \pa E$ into itself, it is symmetric and, by~\eqref{ellipticity_phi}, it satisfies $\mathcal{A}(\nu_E)(x)\tau \cdot \tau \geq J_\varphi |\tau|^2$ for every $\tau \in T_x \pa E$. In particular, $\mathcal{A}(\nu_E) \in T^{(1,1)}(T \pa E)$.

In the following corollary, we present the expansion of the anisotropic mean curvature that will be used in the subsequent analysis.
\begin{coroll}\label{zonzo}
	Let $E, F \subset \R^n$ be as in Lemma~\ref{lem:expand-mean-curv}. Then, for every $x \in \pa E$, the following identity holds:
	\begin{equation}\label{expcurvcondiv}
		H_F^\varphi(x+ u(x)\nu_E(x))= - \div_{\pa E} \big( \mathcal{A}(\nu_E) \nabla_{\pa E} u \big)(x) + H^\varphi_E(x)+ \widetilde{R}_0(x).
	\end{equation}
	Here, $\mathcal{A}(\nu_E)$ is the field of symmetric positive definite endomorphisms of the tangent spaces $T_x \pa E$ defined in~\eqref{derivsecvarphi} and the error term $\widetilde{R}_0$ is given by
	\begin{equation}\label{nuovoresto}
		\widetilde{R}_0 =\langle \widetilde{A}_1(u B_E, \nabla_{\pa E} u, \nu_E), \overline{\nabla}^2 u \rangle+ \langle \widetilde{A}_2(u B_E, \nabla_{\pa E} u, \nu_E), \overline{\nabla}(u B_E) \rangle+\tilde{a}_0(u, \nabla_{\pa E} u, B_E, \nu_E) ,
	\end{equation}
	where $\widetilde{A}_1, \, \widetilde{A}_2$ are smooth tensor fields satisfying $\widetilde{A}_1(0,0,\cdot)=0$, $\widetilde{A}_2(0,0,\cdot)=0$, and $\tilde{a}_0$ is a smooth function such that $\tilde{a}_0(0,0,\cdot,\cdot)=0$.
\end{coroll}
	\subsection{Function spaces and interpolation results}
We define the Sobolev space $W^{l,p}(\pa E)$, for $p \in [1,\infty]$ and $l \in \N$, as in~\cite{AubinBook2}. Given $f \in W^{l,p}(\pa E)$, we set, for $p < \infty$,
\begin{equation}
	\| f\|_{W^{l,p}(\pa E)}^p := \sum_{k = 0}^l \int_{\pa E} |\overline{\nabla}^k f|^p\, d \mathcal{H}^{n-1}
\end{equation}
and for $p = \infty$
\[
\| f\|_{W^{l,\infty}(\pa E)} := \sum_{k = 0}^l \text{ess}\sup_{\!\!\!\!\!\!\!\!\!\!\!x \in \pa E} |\overline{\nabla}^k f|.
\]
We set $H^l(\pa E) := W^{l,2}(\pa E)$.
These definitions extend naturally to tensor fields. For every integer $m \geq 0$ we set $\| u\|_{C^{m}(\pa E)} := \| u\|_{W^{m,\infty}(\pa E)}$. We remark that, in order to define the space $W^{k,p}(\pa E)$ for $k \geq 2$, it suffices that $\pa E$ be $C^{k-1,1}$-regular. Moreover, since $\overline{\nabla} f= \nabla_{\pa E} f$, the first-order Sobolev space of real-valued functions can be equivalently defined by means of tangential derivatives, and we adopt this point of view throughout the paper. For higher-order Sobolev spaces, as well as for Sobolev spaces of tensor fields, it is instead necessary to work with covariant derivatives.

For $\alpha \in (0,1]$, we define the H\"older norm of a continuous function $f : \pa E \to \R$ by
\[
\| f\|_{C^\alpha(\pa E)} :=  \sup_{\substack{x \neq y \\ x,y \in \pa E}} \frac{|f(y) - f(x)|}{d_{\pa E}(y,x)^\alpha} + \|f\|_{L^\infty(\pa E)},
\]
where $d_{\pa E}(y,x)$ denotes the geodesic distance between $x$ and $y$ on $\pa E$.
Following~\cite{JL2024}, we define the H\"older norm of a covariant tensor field $T$ of order $k$ on $\pa E$ by
\[
\| T\|_{C^\alpha(\pa E)} := \sup \{ \| T(X_1, \dots, X_k) \|_{C^\alpha(\pa E)} : X_i \in \mathfrak{X}(\pa E) \, \text{ with } \, \|X_i \|_{C^1(\pa E)} \leq 1\}.
\]
For $k \geq 1$ and $\alpha \in (0,1]$, we set $\|f\|_{C^{k,\alpha}(\pa E)} := \|f\|_{C^{k}(\pa E)} + \|\overline{\nabla}^k f\|_{C^{\alpha}(\pa E)}$. We now recall the following interpolation result for Sobolev spaces on embedded hypersurfaces with bounded second fundamental form; see \cite[Proposition 6.5]{Mantegazza2002} and \cite[Proposition 4.4]{DFM2023}.
\begin{proposition}
	\label{prop:interpolation}
	Assume that $\| B_{E}\|_{L^{\infty}(\pa E)}, \mathcal{H}^{n-1}(\pa E)\leq C_0$ and that $\pa E$ is $C^{m}$-regular for some $m \geq 2$. Then, for all integers $0\leq k < l \leq m$, all $p \in [1,\infty)$, $q,r \in [1,\infty]$ and $\theta \in [k/l,1]$, every $C^l$-regular tensor field $T$ on $\pa E$ satisfies
	\begin{equation}
		\| \overline{\nabla}^k T\|_{L^p(\pa E)} \leq C \| T\|_{W^{l,q}(\pa E)}^\theta \| T\|_{L^{r}(\pa E)}^{1-\theta}
	\end{equation}
	for a constant $C=C(k,l,p,q,r,\theta,C_0)$, provided that
	\begin{equation}
		\frac{1}{p} = \frac{k}{n-1} + \theta \left( \frac{1}{q} - \frac{l}{n-1} \right) + \frac{1}{r}(1 - \theta).
	\end{equation}
	Moreover, if $f: \pa E \to \R$ is a smooth function with $\int_{\Gamma} f\,d\mathcal{H}^{n-1}=0$ on every connected component $\Gamma$ of $\pa E$, then the above inequality can be improved to
	\begin{equation}
		\|\overline{\nabla}^k f\|_{L^p(\pa E)} \leq C \| \overline{\nabla}^l f\|_{L^{q}(\pa E)}^\theta \| f\|_{L^{r}(\pa E)}^{1-\theta}.
	\end{equation}
\end{proposition}
Under the same assumptions as in Proposition~\ref{prop:interpolation}, the standard Sobolev embedding $\|f\|_{C^{\alpha}(\pa E)} \leq C_p \|f\|_{W^{1,p}(\pa E)}$ holds for $p> n-1$ and $\alpha = 1- \frac{n-1}{p}$. If $E \subset B_{R_0} \subset  \R^n$ is uniformly $C^{m,\beta}$-regular for some $m \geq 2$, with constants $r_0,C_0$, then the classical interpolation inequality in H\"older norms also holds: for $0 < \alpha < \beta \leq1$ and $0 \leq k \leq l \leq m$,
\begin{equation} \label{eq:Holder-interpolate}
	\|f\|_{C^{k,\alpha}(\pa E)} \leq C \|f\|_{C^{l,\beta}(\pa E)}^\theta\|f\|_{C^{0}(\pa E)}^{1-\theta}, \qquad \text{for }\, \theta = \frac{k+\alpha}{l+\beta},
\end{equation}
where the constant $C$ depends on $r_0, R_0, C_0, k,l,\alpha,\beta $; see, for instance, \cite[Example 1.9]{Lunardi2018}.
The interpolation inequality of Proposition~\ref{prop:interpolation} implies the following useful estimate; see \cite[Proposition 2.3]{JN} and \cite[Proposition 3.7]{Taylor} for a proof. For a multi-index $\alpha \in \N^l$, we set
\[
|\alpha| := \alpha_1+\cdots + \alpha_l .
\]
\begin{lemma}
	\label{lem:Leibniz}
	Assume that $\|B_{E}\|_{L^{\infty}(\pa E)}, \mathcal{H}^{n-1}(\pa E)\leq C_0$, that $\pa E$ is $C^{m}$-regular for some $m \geq 2$, and that $T_1, \dots, T_l$ are $C^m$-regular tensor fields on $\pa E$. Then, for every multi-index $\alpha \in \N^l$ with $|\alpha|  \leq  k \leq m$, we have
	\[
	\| |\overline{\nabla}^{\alpha_1} T_1| \cdots  |\overline{\nabla}^{\alpha_l} T_l| \|_{L^2(\pa E)} \leq C \sum_{\sigma \in S_l} \|T_{\sigma(1)}\|_{L^\infty(\pa E)} \cdots  \|T_{\sigma(l-1)}\|_{L^\infty(\pa E)}  \,    \|T_{\sigma(l)}\|_{H^k(\pa E)},
	\]
	where the sum runs over the permutation group $S_l$. In particular,
	\[
	\| |\overline{\nabla}^{k} \la T_1 , T_2\ra  | \|_{L^2(\pa E)} \leq C \|T_1\|_{L^\infty(\pa E)}   \|T_2\|_{H^k(\pa E)}    + C \|T_2\|_{L^\infty(\pa E)}   \|T_1\|_{H^k(\pa E)}  .
	\]
\end{lemma}
We also need to control the full $H^{2k}$-norm of a function $f$ in terms of $\| \Delta^k_{\pa E} f\|_{L^{2}(\pa E)}$ and $ \| f\|_{L^\infty(\pa E)}$. Similarly, we need to control the $H^{2k-2}$-norm and the $H^{2k-1}$-norm of $B_E$ in terms of $\| \Delta^{k-1}_{\pa E} H_{E}\|_{L^{2}(\pa E)}$ and $\| \nabla_{\pa E} \Delta^{k-1}_{\pa E} H_{E}\|_{L^{2}(\pa E)}$, respectively. Both estimates are provided by the following lemma, whose proof can be found, e.g., in \cite[Lemma 2.5 and Proposition 2.6]{JN}.
\begin{lemma}
	\label{lem:hilbert-norm}
	Let $k \geq 1$ be an integer and assume that $\pa E \subset \R^{n}$ is $C^{2k+1}$-regular with $ \mathcal{H}^{n-1}(\pa E), \|B_E\|_{L^\infty(\pa E)} \leq C$. Then, for every $f \in C^{2k}(\pa E)$, we have
	\[
	\begin{split}
		&\|f\|_{H^{2k}(\pa E)} \leq C_k\big( \|\Delta_{\pa E}^k f\|_{L^{2}(\pa E)} +  (1+  \| \nabla_{\pa E} \Delta_{\pa E}^{k-1}  H_{E} \|_{L^{2}(\pa E)})  \|f\|_{L^{\infty}(\pa E)}\big),\\
		&\|f\|_{H^{2k-1}(\pa E)} \leq C_k\big( \| \nabla_{\pa E} \Delta_{\pa E}^{k-1} f\|_{L^{2}(\pa E)} +  (1+ \| \Delta_{\pa E}^{k-1} H_{E} \|_{L^{2}(\pa E)}  )  \|f\|_{L^{\infty}(\pa E)}\big).
	\end{split}
	\]

	Moreover,
	\[
	\begin{split}
		&\|B_E \|_{H^{2k-2}(\pa E)} \leq C_k (1 + \| \Delta_{\pa E}^{k-1} H_{E} \|_{L^{2}(\pa E)} ), \\
		&\|B_E \|_{H^{2k-1}(\pa E)} \leq C_k (1 + \| \nabla_{\pa E} \Delta_{\pa E}^{k-1}  H_{E} \|_{L^{2}(\pa E)} ).
	\end{split}
	\]
	Here the constant $C_k$ depends only on $k$ and $C$.
\end{lemma}
	\subsection{Sets of finite anisotropic perimeter, $\Lambda$-minimizers and the $L^2$-``distance''}
	\subsubsection{Sets of finite anisotropic perimeter}
Given a Borel set $E \subset \R^n$, we define its anisotropic perimeter by
\begin{equation}\label{def_anis_perim}
	P_\varphi(E):= \sup \left\{ \int_{E} \div T \, dx : T \in C^1_c(\R^n,\R^n),\, \sup_{x \in \R^n} \varphi^0(T(x)) \leq 1   \right\}.
\end{equation}
In the isotropic case $\varphi= \vert \cdot \vert$, we simply write $P(E)$ instead of $P_{\vert \cdot \vert}(E)$, and we say that $E$ has finite perimeter if $P(E) < + \infty$.
By \eqref{ellipticity_phi}, we have
\begin{equation}\label{equiv_perim}
	c_\varphi P(E) \leq P_\varphi(E) \leq C_\varphi P(E) \quad \text{for every Borel set } E \subset \R^n;
\end{equation}
in particular, $P_{\varphi}(E)< + \infty$ if and only if $P(E)< +\infty$.
For every set $E  \subset \R^n$ of finite perimeter, we denote by $\partial^* E$ its reduced boundary and by $\nu_{E}: \partial^* E \rightarrow \mathbb{S}^{n-1}$ the measure-theoretic outer unit normal (see, for instance,~\cite[Definition 3.53]{AmbFuscPall}). By De Giorgi's structure theorem (see, for instance,~\cite[Theorem 3.59]{AmbFuscPall} and~\cite[Theorem 15.19]{Maggibook}), if $E \subset \R^n$ has finite perimeter, then
\begin{equation}\label{perim_reduced_bdry}
	P(E)=\mathcal{H}^{n-1}(\partial^*E) \quad \text{and} \quad P_\varphi(E)= \int_{\pa^* E} \varphi(\nu_E) \, d \mathcal{H}^{n-1}.
\end{equation}
We recall that sets of finite perimeter are defined up to sets of measure zero. For this reason, throughout the paper, whenever we consider a set of finite perimeter $E \subset \R^n$, we always refer to its topological representative, namely
\begin{equation}\label{021126form2}
	E = E^{(1)}= \left\{  x \in \R^n\, :\,\exists \lim_{r \rightarrow 0^+} \frac{ \vert E \cap B_r(x)\vert }{\vert B_r(x) \vert}=1 \right\}.
\end{equation}
For this representative, we have $ \mathrm{cl}(\pa^* E)= \pa E$. We denote by $E^{(0)}$ the set
\begin{equation}\label{021126form1}
	E^{(0)}= \left\{  x \in \R^n\, :\,\exists \lim_{r \rightarrow 0^+} \frac{ \vert E \cap B_r(x)\vert }{\vert B_r(x) \vert}=0 \right\}.
\end{equation}
Furthermore, we recall that the sets $E^{(1)}$ and $E^{(0)}$ are well defined for every Borel set, including sets with infinite perimeter.

We now recall the first variation of the anisotropic perimeter. Let $E \subset \R^n$ be a bounded $C^2$-regular set and let $X \in C^1_c(\R^n,\R^n)$. We denote by $(\Upsilon (t,\cdot))_{t \in \R}$ the flow of $X$, namely the unique solution of the Cauchy problem
\begin{equation}
	\begin{cases}
		\frac{\pa }{\pa t} \Upsilon (t,x)= X\big( \Upsilon(t,x) \big) & \text{for every } x \in \R^n, \, t \in \R,\\
		\Upsilon(0,x)=x & \text{for every } x \in \R^n.
	\end{cases}
\end{equation}
Then
\begin{equation}\label{FeulPANI}
	\frac{d}{d t} \bigg|_{t=0} P_\varphi\big( \Upsilon(t,E) \big)= \frac{d}{d t} \bigg|_{t=0} \int_{\pa \Upsilon(t,E)} \varphi (\nu_{\Upsilon(t,E)})\, d \mathcal{H}^{n-1} = \int_{\pa E} H_E^{\varphi} \, X \cdot \nu_E \, d \mathcal{H}^{n-1},
\end{equation}
where $H^\varphi_E$ is the anisotropic mean curvature defined in~\eqref{def_anis_curv}.
	\subsubsection{$\Lambda$-minimizers of the anisotropic perimeter} We now recall the notion of $(\Lambda,\rho_0)$-minimizer of the anisotropic perimeter, which is the natural counterpart of the corresponding notion in the isotropic case; see~\cite[Definition 2.6]{CFJKsd} and~\cite[Chapter 21]{Maggibook}.
	\begin{definition}
		\label{def:lambda-mini}
		Let $\Lambda \geq 0$ and $\rho_0 \in (0,+\infty]$. We say that a set of finite perimeter $F\subset \R^n$ is a \emph{$(\Lambda,\rho_0)$-minimizer of the anisotropic perimeter} if
		\[
		P_\varphi(F) \leq P_\varphi(G) + \Lambda |F\Delta G|
		\]
		for every set of finite perimeter $G \subset \R^n$ such that $F \Delta G \subset B_{r}(x)$ for some $x \in \R^n$ and some $r \leq \rho_0$. When $\rho_0=+\infty$ we simply say that $F$ is a \emph{$\Lambda$-minimizer of the anisotropic perimeter}.
	\end{definition}
	It is well known that, if $E\subset \R^n$ is a $(\Lambda,\rho_0)$-minimizer of the anisotropic perimeter, then (with the representative fixed in~\eqref{021126form2}) the reduced boundary $\pa^* E$ is a relatively open subset of $\pa E$ and a hypersurface of class $C^{1,\eta}$ for every $\eta \in (0,\frac{1}{2})$, while the singular set $\pa E \setminus \pa^* E$ satisfies $\mathcal{H}^{n-3}(\pa E \setminus \pa^* E)=0$; in particular, $\pa E$ is of class $C^{1,\eta}$ if $n \leq 3$. We refer to~\cite{AlmgrenSimonSchoen1977}, \cite{Bombieri1982} and~\cite{DePMa2015}, and, in the case where $\varphi$ is the Euclidean norm, to~\cite[Theorem~1.9]{Tamanini1984}.

	We now recall some properties of $\Lambda$-minimizers of the anisotropic perimeter. We begin with the following lemma, which states that every bounded set satisfying the \textsc{UBC} is a $\Lambda$-minimizer of the anisotropic perimeter; its proof is very similar to that of~\cite[Lemma 4.1]{AFM}, and we omit it.
	\begin{lemma}\label{lem:UBC-lambda-min}
		Let $E \subset \R^n$ be a bounded set satisfying the \textsc{UBC} with radius $r_0$. Then, for every set of finite perimeter $G \subset \R^n$, we have
		\[
		P_\varphi(E) \leq P_\varphi(G)+ \Lambda |E \Delta G|,
		\]
		where $\Lambda= \frac{C}{r_0}$ and $C=C(n, \varphi)$. In particular, choosing $G=\emptyset$, we obtain $P_\varphi(E) \leq \Lambda |E|$.
	\end{lemma}
	Let $E \Subset \R^n $ be a set satisfying the \textsc{UBC} with radius $r_0$. There exists a constant $l_\psi>0$, depending only on $\psi$ and $n$, with the following property: setting
	\begin{equation}\label{eq:minkowski_sum}
	E_s^\psi:= \{ x \in \R^n : d_E^\psi(x)<s \} \qquad \text{for } s \in (-l_\psi r_0,l_\psi r_0),
	\end{equation}
	the set $E_s^\psi$ satisfies the \textsc{UBC} with radius $l_\psi r_0$ for every $s \in (-l_\psi r_0,l_\psi r_0)$. Therefore, by Lemma~\ref{lem:UBC-lambda-min} combined with the submodularity inequality $P_\varphi(G\cap E_s^\psi)+P_\varphi(G\cup E_s^\psi) \leq P_\varphi(G)+P_\varphi(E_s^\psi)$, for every set of finite perimeter $G \subset \R^n$ and every $s \in (-l_\psi r_0,l_\psi r_0)$ we have
	\begin{equation}\label{eq:minkowski_ineq}
		P_\varphi(G \cap E_s^\psi) \leq P_\varphi(G)+ \frac{C}{r_0} |G \setminus E_s^\psi| \qquad \text{and} \qquad P_\varphi(G \cup E_s^\psi) \leq P_\varphi(G)+ \frac{C}{r_0} |E_s^\psi \setminus G|,
	\end{equation}
	where $C=C(n,\varphi,\psi)$. In the next lemma we state that, if an almost minimizer of the anisotropic perimeter is close enough to a sufficiently regular set, then its boundary is a normal graph over the boundary of the latter. Since the proof is very similar to those of~\cite[Lemma 2.8]{CFJKsd} and~\cite[Lemma 4.3]{Kub2026}, we omit it.
	\begin{lemma}\label{lem:omega-mini}
		Let $\beta \in (0,1)$ and let $E \subset B_{R_0}$ be a uniformly $C^{2,\beta}$-regular set with constants $r_0, C_0$. Let $F \subset \R^n$ be a $(\Lambda,\rho_0)$-minimizer of the anisotropic perimeter, for some $\Lambda>0$ and $\rho_0 \in (0,+\infty]$. Then, for every $\gamma <\min\{ \beta, \frac12\}$, there exists $\delta_0 \in (0, \frac{r_0}{2})$, depending only on $R_0,r_0,C_0,\Lambda,\rho_0,\gamma$, $\varphi$ and $n$, such that, if
		\[
		F \Delta E \subset \mathcal{I}_{\delta_0}(\pa E),
		\]
		then $\pa F$ is a normal graph over $\pa E$ with height function $u \in C^{1,\gamma}(\pa E)$. Moreover, for every $\varepsilon>0$ there exists $\delta_0=\delta_0(\varepsilon)$, depending also on $\varepsilon$, such that the above inclusion implies $\| u \|_{C^{1,\gamma}(\pa E)} \leq \varepsilon$.
	\end{lemma}
	We now introduce the notion of \emph{constrained $\Lambda$-minimizer of the anisotropic perimeter}.
	\begin{definition}\label{def:constr-lambda-mini}
		Let $E \subset \R^n$ be a bounded set and let $\delta, \Lambda > 0$. A set of finite perimeter $F\subset \R^n$ is called a \emph{constrained $\Lambda$-minimizer of the anisotropic perimeter} (with respect to $E$ and $\delta$) if
		\[
		P_\varphi(F) \leq P_\varphi(G) + \Lambda |F\Delta G|
		\]
		for every set of finite perimeter $G \subset \R^n$ satisfying $G \Delta F \subset {\rm cl} \big( \mathcal{I}_{\delta}(\pa E) \big) $ and $|G|=|F|$.
	\end{definition}
	The next lemma shows that, if $F$ has the same volume as a set $E$ satisfying the \textsc{UBC} and is sufficiently close to it, then the constraint in Definition~\ref{def:constr-lambda-mini} can be removed. The proof is very similar to the one in the isotropic case; see~\cite[Lemma 2.10]{CFJKsd}.
	\begin{lemma}\label{lem:constraint-omega-mini}
		Let $E \subset B_{R_0} \subset \R^n$ be a set satisfying the \textsc{UBC} with radius $r_0$, let $\delta \in (0,\frac{r_0}{4})$, and let $F \subset \R^n$ be a constrained $\Lambda$-minimizer of the anisotropic perimeter in the sense of Definition~\ref{def:constr-lambda-mini}, with $|F|=|E|$ and
		\[
		F \Delta E \subset {\rm cl} \big( \mathcal{I}_{\delta}(\pa E) \big).
		\]
		Then $F$ is a $\Lambda_1$-minimizer of the anisotropic perimeter, that is, a $(\Lambda_1,+\infty)$-minimizer in the sense of Definition~\ref{def:lambda-mini}, for some constant $\Lambda_1>0$ depending only on $\Lambda$, $r_0$, $R_0$, $\varphi$ and $n$.
\end{lemma}  
\subsubsection{The $L^{2}$-``distance''}
	We recall the definition of the one-half squared $L^{2}$-``distance'' introduced in~\cite{AlmTayWang1993,LuckSturz1995}.
\begin{definition}\label{def:L^2-distanza}
	Let $E, F \subset \R^n$ be Borel measurable sets. We define the one-half squared $L^{2}$-``distance'' between $E$ and $F$ by
	\begin{equation}\label{distazapseudopeseudoL2}
		\mathcal{D}^\psi(F,E) := \int_{F \Delta E } {\rm dist}_{ \pa E}^\psi(x)\, dx.
	\end{equation}
\end{definition}
\begin{remark}{\rm 
	Since ${\rm dist}^\psi_{\pa E}=|d^\psi_E|$, for every Borel set $F \subset \R^n$ with $\mathcal{D}^\psi(F,E)<+\infty$ we have
	\[
	\mathcal{D}^\psi(F,E)= \int_{F \setminus E} d^\psi_E(x)\, dx - \int_{E \setminus F} d^\psi_E(x)\, dx = \int_{F} d^\psi_E(x) \, dx - \int_{E} d^\psi_E(x) \, dx,
	\]
	where the last identity holds whenever $d^\psi_E \in L^1(E)$. Hence, for every $X \in C^1_c(\R^n,\R^n)$ and every set $F$ of class $C^1$, the first variation is given by $\int_{\pa F} d^\psi_E \, X \cdot \nu_F \, d\mathcal{H}^{n-1}$. \fr}
\end{remark}
\subsection{Minimizing movement scheme and flat flow solutions}
\label{subsec:flatsol}
Fix a time step $h>0$ and a set of finite perimeter $E \subset \R^n$. For every Borel set $F \subset \R^n$ we define the functional
\begin{equation}\label{energia}
	\mathcal{F}_h(F,E):= P_\varphi(F)+ \frac{1}{h}\mathcal{D}^\psi(F,E)+ \frac{1}{\sqrt{h}}\big||F|-1\big|.
\end{equation}
\begin{definition}[Flat flow] \label{12092023def1}
	Let $h>0$ and let $E_0 \subset \R^n$ be a set of finite perimeter with $|E_0|=1$. We define $\{ E_{hk}^{h}\}_{k \in \mathbb{N}}$ iteratively by setting $E_0^{h}:=E_0$ and, for $k\geq 1$, choosing
	\[
	E_{ hk}^{h} \in \operatorname*{arg\,min} \left\{\mathcal{F}_{h}(F, E_{h(k-1)}^{h}) :  F \subset \R^n \text{ Borel} \right\}.
	\]
	 We then set $E_{t}^{h}:= E_{hk }^{h}$ for every $t \in [k h,\, (k+1)h)$, and we call the family $\{E_t^{h}\}_{t \geq 0}$ a \emph{discrete flat flow} with initial datum $E_0$ and time step $h$.

	We say that a family of sets $\{E_t\}_{t \geq 0}$ is a \emph{flat flow solution to the anisotropic volume-preserving mean curvature flow} with initial datum $E_0$ if $P_\varphi(E_t) < +\infty$ for every $t \geq 0$ and there exist a sequence $h_j \to 0$ and discrete flat flows $\{E^{h_j}_t\}_{t \geq 0}$ with initial datum $E_0$ and time step $h_j$ such that
	\begin{equation}
		\lim_{j \rightarrow + \infty} \vert E^{h_j }_t \Delta E_t \vert =0 \quad \text{locally uniformly in } t \in [0,+\infty).
	\end{equation}
\end{definition}
\section{Estimates in the Hausdorff distance and $\Lambda$-minimality}\label{sec:hausdorff} 
In this section we study some properties of the minimizers of the incremental problem
\begin{equation}\label{cosa_c'e'}
	\min \left\{ \mathcal{F}_h(F,E): F \subset \R^n \text{ Borel} \right\}.
\end{equation}
More precisely, under suitable regularity assumptions on $E$, our aim is to estimate the Hausdorff distance between the minimizers of the incremental problem and the set $E$, and to show that these minimizers are $\Lambda$-minimizers of the anisotropic perimeter.
\begin{remark}\label{rem:equivalent_functional}{\rm 
	The existence of minimizers of~\eqref{cosa_c'e'} can be proved by arguing as in~\cite{MSS2016}. Moreover, as observed in~\cite{MSS2016}, the minimizers of $\mathcal{F}_h(\cdot,E)$ coincide with the minimizers of the functional
	\begin{equation}\label{25_11_26_prima_caffe'}
		F\mapsto P_\varphi(F)+ \frac{1}{h}\int_{F} d^\psi_E(x)\,dx+ \frac{1}{\sqrt{h}}\big||F|-1\big|.
	\end{equation}
	 Therefore, with a slight abuse of notation, in what follows we still denote by $\mathcal{F}_h(F,E)$ the functional in~\eqref{25_11_26_prima_caffe'}. \fr}
\end{remark}
We recall the following lemma, whose proof can be found in \cite[Lemma B.2]{KimKwon2025}.
\begin{lemma}\label{lemma:Kim_vicinanza_Linfty}
	Let $E \Subset \R^n$ be a set of finite perimeter. Then there exists a constant $C=C(n,\varphi, \psi)>0$ such that, for every $h>0$ and every minimizer $F$ of \eqref{cosa_c'e'}, we have
	\begin{equation}\label{vicinanza_Linfty}
		\sup_{F \Delta E} |d_E^\psi| \leq C \sqrt{h}.
	\end{equation}
\end{lemma}
In the next lemma we improve the estimate~\eqref{vicinanza_Linfty} under additional regularity assumptions on $E$.
\begin{lemma}\label{lemma:vicinanza_h}
Let $E \Subset \R^n$ be such that $\vert E \vert = 1$ and assume that $E$ satisfies the \textsc{UBC} with radius $r_0$. Then there exist constants $h_0=h_0(n,\varphi,\psi,r_0)>0$ and $C=C(n,\varphi,\psi)>0$ such that, for every $h \leq h_0$ and every minimizer $F$ of \eqref{cosa_c'e'}, we have
\begin{equation}\label{vicinanza_Linfty-vera}
	\sup_{F \Delta E} |d_E| \leq \frac{C}{r_0} h.
\end{equation}
Moreover, $| F| =1$.
\end{lemma}
\begin{proof}
	We follow the proof of~\cite[Proposition 3.1]{JN}. Throughout the proof we write $\mathcal{F}_h(G):=\mathcal{F}_h(G,E)$ for every Borel set $G \subset \R^n$. Let $C_1=C_1(n,\varphi)$ be the constant $C$ in Lemma~\ref{lem:UBC-lambda-min}, let $C_2=C_2(n,\varphi,\psi)$ be the constant $C$ in \eqref{eq:minkowski_ineq} and let $\widetilde L=\widetilde L(n,\varphi,\psi)$ be the constant $C$ in Lemma~\ref{lemma:Kim_vicinanza_Linfty}. We prove the statement with
	\[
	C:= \frac{4\max \{C_1,C_2\}}{c_\psi}  \qquad \text{and} \qquad h_0:= \min\left\{\left(\frac{r_0}{7\max\{C_1,C_2\}}\right)^2,\ \left(\frac{l_\psi r_0}{8\widetilde L}\right)^2\right\} ,
	\]
	where $c_\psi$ is defined in \eqref{26_11_26_prima_pranzo} and $l_\psi$ is the constant appearing in \eqref{eq:minkowski_sum}. Fix $h \leq h_0$, so that
	\begin{equation}\label{choice_h0}
		\frac{1}{\sqrt h} \geq \frac{7\max\{C_1,C_2\}}{r_0} \qquad \text{and} \qquad \widetilde L \sqrt h \leq \frac{l_\psi r_0}{8}.
	\end{equation}
 If $|F \Delta E|=0$, then~\eqref{vicinanza_Linfty-vera} is trivial and $|F|=|E|=1$. Therefore, we may assume that $|F \Delta E|>0$, and we set
\[
d_+^{\psi} := \operatorname*{sup}_{F \Delta E} d_E^{\psi} \qquad \text{and} \qquad d_-^{\psi}:= \operatorname*{inf}_{F \Delta E} d_E^{\psi}.
\]
We divide the proof into four steps.

\smallskip
\noindent\textit{Step 1: $d_{-}^{\psi}< 0 < d_{+}^{\psi}$.} Assume by contradiction that $d_-^{\psi} \geq 0$. Since $d_E^{\psi}<0$ in $E$, we immediately get $| E \setminus F |=0$; hence $| F \Delta E |= |F \setminus E |>0$ and $F= E \cup (F \setminus E)$. Since $d_E^{\psi}>0$ in $F \setminus E$, we have
\[
\int_E d_E^{\psi}\, dx = \int_F d_E^{\psi} \, dx - \int_{F \setminus E} d_E^{\psi} \, dx < \int_F d_E^{\psi} \, dx.
\]
By Lemma~\ref{lem:UBC-lambda-min} we have $P_\varphi(E) \leq P_\varphi(F)+ \frac{C_1}{r_0}|E \Delta F| = P_\varphi(F)+ \frac{C_1}{r_0}|F\setminus E|$. Therefore, recalling that $|E|=1$, so that $\big||F|-1\big|=|F \setminus E|$, and using~\eqref{choice_h0}, we obtain
\[
\begin{split}
	\mathcal{F}_h(E) &= P_\varphi(E) + \frac1h \int_E d_E^\psi\, dx < P_\varphi(F) + \frac1h \int_F d_E^\psi\, dx + \frac{C_1}{r_0}|F\setminus E| \\
	&= \mathcal{F}_h(F) + \Big(\frac{C_1}{r_0}- \frac{1}{\sqrt h}\Big)|F\setminus E| \leq \mathcal{F}_h(F),
\end{split}
\]
which contradicts the minimality of $F$. Hence $d_-^\psi<0$. An analogous argument shows that $d_{+}^\psi>0$.

\smallskip
\noindent\textit{Step 2: Construction of a competitor.} By Lemma~\ref{lemma:Kim_vicinanza_Linfty}, \eqref{choice_h0} and Step 1, we have
\begin{equation}\label{d_pm_bounds}
	-\frac{l_\psi r_0}{8} \leq d_-^\psi < 0 < d_+^\psi \leq \frac{l_\psi r_0}{8}.
\end{equation}
Recall that, for every $s \in [-l_\psi r_0/8,l_\psi r_0/8]$, the set $E_s^\psi$ satisfies the \textsc{UBC} with radius $l_\psi r_0$, and hence~\eqref{eq:minkowski_ineq} holds with constant $C_2/r_0$. For $t,s \in [-l_\psi r_0/8,l_\psi r_0/8]$ we define the functions
\[
f(t):= |F \setminus E_t^\psi|, \qquad g(s):= |E_s^\psi \setminus F|.
\]
Since the level sets $\{d_E^\psi=s\}$, with $|s|<l_\psi r_0$, have zero Lebesgue measure, it is easy to check that $f$ and $g$ are continuous. Moreover, $f$ is nonincreasing and $g$ is nondecreasing. Furthermore,
\begin{equation}\label{prop_f_g}
	f(t)>0 \text{ for } t<d_+^\psi, \quad f(d_+^\psi)=0, \qquad g(s)>0 \text{ for } s>d_-^\psi, \quad g(d_-^\psi)=0.
\end{equation}
In particular, $g(0)>0$ and $f(t) \to 0$ as $t \to d_+^\psi$. Hence, by the continuity of $f$ and $g$, for every $t \in (0,d_+^\psi)$ sufficiently close to $d_+^\psi$ (so that $f(t)<g(0)$) there exists $\tilde{t} \in (d_-^\psi,0)$ such that
\begin{equation}\label{choice_t_tilde}
	|E_{\tilde t}^\psi\setminus F|= g(\tilde t)= f(t)= |F\setminus E_t^\psi|>0.
\end{equation}
For such a pair $(t,\tilde t)$ we define
\[
G:= (E_t^\psi \cap F) \cup E_{\tilde t}^\psi.
\]
The set $G$ has finite perimeter and, since $E_{\tilde t}^\psi \subset E_t^\psi$, by~\eqref{choice_t_tilde} we have $|G|=|F|-|F\setminus E_t^\psi|+ |E_{\tilde t}^\psi\setminus F|=|F|$.

\smallskip
\noindent\textit{Step 3: Proof of~\eqref{vicinanza_Linfty-vera}.}
By the minimality of $F$ we have $\mathcal{F}_h(F) \leq \mathcal{F}_h(G)$. Combining this with $|G|=|F|$, with the facts that $d_E^\psi<\tilde t$ in $E_{\tilde t}^\psi$ and $d_E^\psi \geq t$ in $F\setminus E_t^\psi$, and with~\eqref{choice_t_tilde}, we obtain
\begin{equation}\label{stima_JN_37}
	\begin{split}
		P_\varphi(F) &\leq P_\varphi(G) + \frac1h \int_{E_{\tilde t}^\psi\setminus F} d_E^\psi\, dx - \frac1h \int_{F\setminus E_t^\psi} d_E^\psi\, dx \\
		&\leq P_\varphi(G) + \frac{\tilde t}{h}\,|E_{\tilde t}^\psi\setminus F| - \frac{t}{h}\,|F\setminus E_t^\psi| = P_\varphi(G) + \frac{\tilde t - t}{h}\,|E_{\tilde t}^\psi\setminus F|.
	\end{split}
\end{equation}
On the other hand, using~\eqref{eq:minkowski_ineq} twice, we obtain
\begin{equation}\label{stima_JN_38}
	\begin{split}
		P_\varphi(G) &= P_\varphi\big((E_t^\psi \cap F)\cup E_{\tilde t}^\psi\big) \leq P_\varphi(E_t^\psi \cap F) + \frac{C_2}{r_0}\,|E_{\tilde t}^\psi\setminus (E_t^\psi\cap F)| \\
		&\leq P_\varphi(F)+ \frac{C_2}{r_0}\,|F\setminus E_t^\psi| + \frac{C_2}{r_0}\,|E_{\tilde t}^\psi\setminus F| = P_\varphi(F) + \frac{2C_2}{r_0}\,|E_{\tilde t}^\psi\setminus F|,
	\end{split}
\end{equation}
where we used that $E_{\tilde t}^\psi\setminus (E_t^\psi\cap F)=E_{\tilde t}^\psi\setminus F$ and~\eqref{choice_t_tilde}. Combining~\eqref{stima_JN_37} and~\eqref{stima_JN_38}, and recalling that $|E_{\tilde t}^\psi\setminus F|>0$, we deduce
\[
\frac{t-\tilde t}{h} \leq \frac{2C_2}{r_0}.
\]
We now let $t \to d_+^\psi$; then the corresponding values $\tilde t$ converge to $d_-^\psi$. Indeed, by~\eqref{choice_t_tilde} we have $g(\tilde t)=f(t)\to 0$; since $\tilde t\in(d_-^\psi,0)$, since $g$ is continuous, and since $g>0$ in $(d_-^\psi,0]$ by~\eqref{prop_f_g}, every limit point of $\tilde t$ must coincide with $d_-^\psi$. Therefore, passing to the limit in the previous inequality, recalling that $d_-^\psi<0<d_+^\psi$ and using that $|d_E|\leq |d_E^\psi|/c_\psi$ by~\eqref{26_11_26_prima_pranzo}, we obtain
\begin{equation}\label{d_pm_final}
\sup_{F\Delta E} |d_E|\leq \frac{1}{c_\psi}	\sup_{F\Delta E} |d_E^\psi| = \frac{1}{c_\psi}\max\{d_+^\psi, -d_-^\psi\} \leq \frac{1}{c_\psi}\big(d_+^\psi - d_-^\psi\big) \leq \frac{2C_2}{c_\psi r_0}\, h,
\end{equation}
which implies \eqref{vicinanza_Linfty-vera}, since $2C_2/c_\psi \leq C$.

\smallskip
\noindent\textit{Step 4: $|F|=1$.} Assume by contradiction that $|F|\neq 1$. We only consider the case $|F|>1$, the case $|F|<1$ being analogous. We set $m:= \big||F|-1\big| = |F|-1>0$. By~\eqref{prop_f_g} and the continuity of $f$, there exists $t\in(d_-^\psi,d_+^\psi)$ such that $|F\cap E_t^\psi|=1$, that is, $f(t)=|F\setminus E_t^\psi|=m$. We set $G:= F \cap E_t^\psi$. Since $d_E^\psi\geq t$ in $F\setminus E_t^\psi$ and, by~\eqref{d_pm_final}, $|t|\leq \max\{d_+^\psi,-d_-^\psi\}\leq 2C_2h/r_0$, we have
\[
	\int_{G} d_E^\psi\, dx = \int_F d_E^\psi\, dx - \int_{F\setminus E_t^\psi} d_E^\psi\, dx \leq  \int_F d_E^\psi\, dx + \frac{2C_2 h}{r_0}\, m.
\]
Combining this with $|G|=1$, the first inequality in~\eqref{eq:minkowski_ineq} and~\eqref{choice_h0}, we deduce
\[
	\mathcal{F}_h(G) \leq P_\varphi(F) + \frac1h \int_F d_E^\psi\, dx + \frac{3C_2}{r_0}\, m = \mathcal{F}_h(F) + \Big( \frac{3C_2}{r_0} - \frac{1}{\sqrt h}\Big) m < \mathcal{F}_h(F),
\]
which contradicts the minimality of $F$. Therefore $|F|=1$.
\end{proof}
As a consequence of Lemma~\ref{lemma:vicinanza_h}, we show that the minimizers of the incremental problem~\eqref{cosa_c'e'} are $\Lambda$-minimizers of the anisotropic perimeter, with $\Lambda$ independent of $h$.
\begin{lemma}\label{lemma:F_Lambda_min}
 	Let $E \subset B_{R_0}$ be such that $|E|=1$ and assume that $E$ satisfies the \textsc{UBC} with radius $r_0$. Then there exist constants $h_1=h_1(n,\varphi,\psi,r_0)>0$ and $\Lambda_1=\Lambda_1(n,\varphi,\psi,r_0,R_0)>0$ such that, for every $h \leq h_1$, every minimizer $F$ of~\eqref{cosa_c'e'} is a $\Lambda_1$-minimizer of the anisotropic perimeter. 
\end{lemma}
\begin{proof}
	Let $h_0$ and $C$ be the constants given by Lemma~\ref{lemma:vicinanza_h}. We define
		\begin{equation}\label{maracaibo_26_11_26}
			h_1:= \min\Big\{h_0, \frac{r_0^2}{40C}\Big\}.
		\end{equation}
		Fix $h \leq h_1$, let $F$ be a minimizer of~\eqref{cosa_c'e'} and set
	\begin{equation}\label{L_albero_pinna_26_11_26}
			\delta:= \frac{5C}{r_0}\,h.
	\end{equation}
	By Lemma~\ref{lemma:vicinanza_h} we have $|F|=1=|E|$ and
	\[
	\sup_{F\Delta E} |d_E| \leq \frac{C}{r_0}\,h < \delta, \qquad \text{so that} \qquad F \Delta E \Subset \mathcal{I}_\delta(\pa E) .
	\]
	\textit{Claim:} the set $F$ is a constrained $\Lambda$-minimizer of the anisotropic perimeter with respect to $E$ and $\delta$, in the sense of Definition~\ref{def:constr-lambda-mini}, with
	\[
	\Lambda:= \frac{5C_\psi C}{r_0},
	\]
	where $C_\psi$ is defined in~\eqref{26_11_26_prima_pranzo}.
	
	 Let $G \subset \R^n$ be a set of finite perimeter such that $G\Delta F \subset {\rm cl}\big(\mathcal{I}_\delta(\pa E)\big)$ and $|G|=|F|=1$. By the minimality of $F$ we get
	\[
	P_\varphi(F) + \frac1h \int_F d_E^\psi\, dx \leq P_\varphi(G) + \frac1h \int_G d_E^\psi\, dx,
	\]
	and therefore
	\begin{equation}\label{26_11_vascorossi}
	P_\varphi(F) \leq P_\varphi(G) + \frac1h \int_{G\setminus F} d_E^\psi\, dx - \frac1h \int_{F\setminus G} d_E^\psi\, dx \leq P_\varphi(G) + \frac1h \int_{G\Delta F} |d_E^\psi|\, dx.
	\end{equation}
	Using \eqref{26_11_26_prima_pranzo}, we deduce
	\begin{equation}\label{26_11_26_vasco1}
	|d_E^\psi(x)|  \leq C_\psi|d_E(x)| \leq C_\psi\,\delta = \frac{5C_\psi C}{r_0}\,h \text{ for every $x \in {\rm cl}\big(\mathcal{I}_\delta(\pa E)\big)$ }.
\end{equation}
Combining \eqref{26_11_vascorossi} and \eqref{26_11_26_vasco1} with the inclusion $G\Delta F \subset {\rm cl}\big(\mathcal{I}_\delta(\pa E)\big)$, we conclude that
\[
P_\varphi(F) \leq P_\varphi(G) + \frac{5C_\psi C}{r_0}\,|G\Delta F| = P_\varphi(G) + \Lambda\,|F\Delta G|,
\]
which proves the claim.  

Finally, since $E \subset B_{R_0}$ satisfies the \textsc{UBC} with radius $r_0$, $\delta \in (0,r_0/4)$ (which follows from~\eqref{maracaibo_26_11_26} and~\eqref{L_albero_pinna_26_11_26}), $|F|=|E|$ and $F\Delta E \subset {\rm cl}\big(\mathcal{I}_\delta(\pa E)\big)$,
 we can apply Lemma~\ref{lem:constraint-omega-mini} and conclude that $F$ is a $\Lambda_1$-minimizer of the anisotropic perimeter, for some constant $\Lambda_1>0$ depending only on $\Lambda$, $r_0$, $R_0$, $\varphi$ and $n$, and hence only on $n$, $\varphi$, $\psi$, $r_0$ and $R_0$.
\end{proof}
\section{Regularity estimates}\label{sec:regularity}
The aim of this section is to prove regularity estimates for the boundary of a minimizer $F$ of the incremental problem~\eqref{cosa_c'e'}, under suitable regularity assumptions on the set $E$. Throughout this section we assume that the set $E$ satisfies
\begin{equation}\label{diogene_e_la_scuola_cinica}
	\begin{split}
		E \subset B_{R_0}, \quad | E|=1, \quad E \text{ satisfies the \textsc{UBC} with radius }r_0 \text{ and } \|H_E\|_{H^{2m}(\pa E)} \leq K_0
	\end{split}
\end{equation}
for some $R_0,r_0,K_0>0$, where
\[
m:= \Big\lceil \frac{n+3}{4} \Big\rceil .
\]
Note that $2m > \frac{n}{2}$ and $2m+1-\frac{n-1}{2} \geq 3$, so that $H^{2m+1}(\pa E)$ embeds into $C^{2,\beta}(\pa E)$ for every $\beta \in (0,1)$.
\begin{proposition}\label{prop:regularity_F}
	Let $E$ be a $C^{2m+1}$-regular set satisfying~\eqref{diogene_e_la_scuola_cinica}, with $m$ as above. Let $\varepsilon>0$ and $\gamma \in (0,1/2)$. Then there exists $h_2=h_2(n,\varphi,\psi,R_0,r_0,K_0,\varepsilon,\gamma)>0$ such that, for every $h \leq h_2$, every minimizer $F$ of~\eqref{cosa_c'e'} is $C^{2m+2}$-regular. Moreover, $\pa F$ is a normal graph over $\pa E$ with height function $u \in C^{1,\gamma}(\pa E)$ satisfying $\| u \|_{C^{1,\gamma}(\pa E)} \leq \varepsilon$.
\end{proposition}
\begin{proof}
  Note first that the assumption $\|H_E\|_{H^{2m}(\pa E)} \leq K_0$ implies $\|B_E\|_{H^{2m}(\pa E)} \leq C$, with $C=C(n,r_0,K_0)$. Indeed, given $x\in\pa E$, up to an isometry of $\R^n$ mapping $x$ to $0$ and $\nu_E(x)$ to $e_n$, we can write $E \cap B_{r_0/2}(x)$ as in~\eqref{24112025form1}, where the function $f\in C^{2m+1}(B'_{r_0/2})$
	satisfies the mean curvature equation in $B'_{r_0/4}$, with right-hand side given by the function $\tilde H(y)=H_E\big((y,f(y))\big)\in H^{2m}(B'_{r_0/4})$. By standard elliptic estimates, $f$ is bounded in $H^{2m+2}(B'_{r_0/8})$, which, in turn, implies that $B_E$ is bounded in $H^{2m}(\pa E)$ and, by the Sobolev embedding theorem and since $2m>\frac n2$, that $E$ is uniformly $C^{2,\beta}$-regular with constants $r_0/4$ and $C_\beta=C_\beta(n,r_0,K_0,\beta)$ for every $\beta \in (0,1)$. Summarizing, since $2m-\frac{n-1}{2}\geq 2$, the Sobolev embedding theorem yields
	\begin{equation}
		\label{eq:geometric-curv-bound}
		\|B_E\|_{C^{1,\beta}(\pa E)} + \| B_E\|_{H^{2m}(\pa E)} \leq C_\beta
	\end{equation}
	for every $\beta \in (0,1)$, where $C_\beta = C_\beta(n,r_0,K_0,\beta)$. Moreover, combining~\eqref{def_anis_curv} with~\eqref{eq:geometric-curv-bound} and the assumption $\|H_E\|_{H^{2m}(\pa E)} \leq K_0$, we obtain
	\begin{equation}
		\|H_E^\varphi\|_{C^{1,\beta}(\pa E)} +  \| H_E^\varphi \|_{H^{2m}(\pa E)}\leq C_\beta,
	\end{equation}
	where $C_\beta = C_\beta(n,\varphi,r_0,K_0,\beta)$. Now let $h_1$ and $\Lambda_1$ be the constants given by Lemma~\ref{lemma:F_Lambda_min}, so that, for every $h \leq h_1$, every minimizer $F$ of~\eqref{cosa_c'e'} is a $\Lambda_1$-minimizer of the anisotropic perimeter. Fix $\varepsilon>0$ and $\gamma \in (0,\frac12)$. Since $E$ is uniformly $C^{2,\beta}$-regular with $\beta=\frac{99}{100}$, we can apply Lemma~\ref{lem:omega-mini} with $\Lambda=\Lambda_1$ and $\rho_0=+\infty$, which provides $\delta_0=\delta_0(\varepsilon)>0$. Then, by Lemma~\ref{lemma:vicinanza_h}, there exists $h_2 \leq h_1$, depending only on $n,\varphi,\psi,R_0,r_0,K_0,\gamma$ and $\varepsilon$, such that, for every $h \leq h_2$, \eqref{vicinanza_Linfty-vera} yields $F \Delta E \subset \mathcal{I}_{\delta_0}(\pa E)$. Therefore, $\pa F$ is a normal graph over $\pa E$ with height function $u \in C^{1,\gamma}(\pa E)$ satisfying $\| u \|_{C^{1,\gamma}(\pa E)} \leq \varepsilon$. We are now in a position to write the Euler--Lagrange equation satisfied by $F$. Since $|F|=1$ by Lemma~\ref{lemma:vicinanza_h}, considering volume-preserving variations of $F$ and using~\eqref{FeulPANI} together with Remark~\ref{rem:equivalent_functional}, we infer that there exists a Lagrange multiplier $\lambda \in \R$ such that
	\begin{equation}\label{eq:Euler_Lagrange_F}
		H^\varphi_F + \frac{1}{h}\, d^\psi_E = \lambda \qquad \text{on } \pa F
	\end{equation}
	in the weak sense. More precisely, for every $x \in \pa F$ there exist $\rho>0$ and, up to an isometry of $\R^n$, a function $g \in C^{1,\gamma}(B'_\rho)$ such that $B_\rho(x) \cap F = B_\rho(x) \cap \{ (y,t) \in \R^n :\, t \leq g(y) \}$, and~\eqref{eq:Euler_Lagrange_F} reads
	\begin{equation}\label{eq:Euler_Lagrange_graph}
		-\div \big( \nabla \Theta(\nabla g) \big) = \lambda - \frac{1}{h}\, d^\psi_E\big((y,g(y))\big) \quad \text{in } B'_\rho, \qquad \text{where } \Theta(p):= \varphi(-p,1),
	\end{equation}
	in the weak sense. Note that $\Theta$ is smooth and, by~\eqref{ellipticity_phi}, the equation~\eqref{eq:Euler_Lagrange_graph} is uniformly elliptic.

	We note that, since $E$ is $C^{2m+1}$-regular, the function $d^\psi_E$ is of class $C^{2m+1}$ in $\{ |d^\psi_E| < c_0 r_0\}$, for a suitable constant $c_0=c_0(n,\psi) \in (0,l_\psi]$; the proof is analogous to that of the isotropic case (see~\cite[Lemma 14.16]{GilTru}), and we omit it. By~\eqref{vicinanza_Linfty-vera} and~\eqref{26_11_26_prima_pranzo}, up to taking $h_2$ smaller, depending only on $n,\varphi,\psi$ and $r_0$, we have $\pa F \subset \{ |d^\psi_E| < c_0 r_0\}$, so that the right-hand side of~\eqref{eq:Euler_Lagrange_graph} belongs to $C^{1,\gamma}(B'_\rho)$. Therefore, by standard elliptic regularity and a bootstrap argument, we obtain $g \in C^{2m+2,\gamma}(B'_{\rho/2})$, and hence $F$ is $C^{2m+2}$-regular. We remark that the resulting bounds on $\|g\|_{C^{2m+2,\gamma}(B'_{\rho/2})}$ depend on $h$ through the factor $\frac1h$, and are therefore not uniform with respect to $h$.
\end{proof}
An important consequence of the previous proposition is that the Euler--Lagrange equation~\eqref{eq:Euler_Lagrange_F} can be written in terms of the height function $u$ describing $\pa F$ as a normal graph over $\pa E$. Indeed, let $h \leq h_2$, where $h_2$ is given by the previous proposition with $\varepsilon \leq \frac{r_0}{4}$, and let $F$ be a minimizer of~\eqref{cosa_c'e'}. Since $F$ is $C^{2m+2}$-regular, $E$ is $C^{2m+1}$-regular and $2m \geq 4$, the height function $u$ belongs to $C^2(\pa E)$ and~\eqref{eq:Euler_Lagrange_F} holds pointwise. Evaluating~\eqref{eq:Euler_Lagrange_F} at the points $x+u(x)\nu_E(x)$, $x \in \pa E$, and using Corollary~\ref{zonzo}, we obtain
	\begin{equation}\label{eq:Euler_Lagrange_u}
		  \frac{u}{h\,\psi^0(\nu_E)} =\div_{\pa E}\big( \mathcal{A}(\nu_E) \nabla_{\pa E} u \big)+ \lambda - H^\varphi_E - \widetilde{R}_0 - \frac{1}{h} R_3 \qquad \text{on } \pa E,
	\end{equation}
	where $\widetilde{R}_0$ is the error term given in~\eqref{nuovoresto} and
	\begin{equation}\label{un_resto_da_stimare}
			R_3(x):= d^\psi_E\big(x+u(x)\nu_E(x)\big) - \frac{u(x)}{\psi^0(\nu_E(x))} \qquad \text{for every } x \in \pa E.
	\end{equation}
	\begin{remark}\label{limitatezadiLagrangeMolt}{\rm
		We observe that the Lagrange multiplier $\lambda$ appearing in~\eqref{eq:Euler_Lagrange_u} is bounded by a constant depending only on $n$, $\varphi$, $\psi$, $r_0$ and $R_0$. Indeed, $\lambda$ is the same Lagrange multiplier as in~\eqref{eq:Euler_Lagrange_F}. On the one hand, by Lemma~\ref{lemma:vicinanza_h} and~\eqref{26_11_26_prima_pranzo}, we have $\frac{1}{h}|d^\psi_E| \leq C(n,\varphi,\psi,r_0)$ on $F \Delta E$. On the other hand, by Lemma~\ref{lemma:F_Lambda_min}, $F$ is a $\Lambda_1$-minimizer of the anisotropic perimeter, with $\Lambda_1=\Lambda_1(n,\varphi,\psi,r_0,R_0)$; since $F$ is $C^2$-regular, this implies that its anisotropic mean curvature is bounded in $L^\infty(\pa F)$ by a constant depending only on $\Lambda_1$. Combining these two facts, we obtain
		\begin{equation}
			|\lambda | \leq \|  H^\varphi_F \|_{L^\infty(\pa F)}+ \frac{1}{h}\sup_{F \Delta E} |d_E^\psi| \leq C(n,\varphi,\psi,r_0,R_0).
		\end{equation}\fr}
	\end{remark}
In the next lemma we prove estimates for the remainder terms $\widetilde{R}_0$ and $R_3$, defined in~\eqref{nuovoresto} and~\eqref{un_resto_da_stimare}, respectively, as well as for the functions $\psi^0(\nu_E)$ and $\psi^0(\nu_E) H^\varphi_E$.
\begin{lemma}\label{lem:estimate_R3}
	Let $E \subset \R^n$ be a $C^{2m+3}$-regular set satisfying~\eqref{diogene_e_la_scuola_cinica}, where $m= \lceil \frac{n+3}{4} \rceil$. Let $\varepsilon \in (0,\min\{1,\frac{r_0}{4}\}]$ and let $h_2$ be the constant provided by Proposition~\ref{prop:regularity_F} with this $\varepsilon$ and $\gamma=\frac14$. Then there exists a constant $C>0$, depending only on $n$, $\varphi$, $\psi$, $R_0$, $r_0$ and $K_0$ (and not on $\varepsilon$), such that, for every $h \leq \min\{h_2,1\}$ and every minimizer $F$ of~\eqref{cosa_c'e'}, the functions $\widetilde{R}_0$ and $R_3$ defined in~\eqref{nuovoresto} and~\eqref{un_resto_da_stimare}, respectively, where $u$ is the height function of $\pa F$ over $\pa E$, satisfy
	 \begin{equation}\label{eq:upg_R3}
	 	\|R_3\|_{L^\infty(\pa E)} \leq Ch^2, \qquad \big\|\psi^0(\nu_E) R_3\big\|_{H^{2m-1}(\pa E)} \leq Ch\big(\|\Delta^m_{\pa E} u\|_{L^2(\pa E)}+h\big)
	 \end{equation}
 and
 \begin{equation}\label{eq:upg_R0}
 	\big\|\psi^0(\nu_E)\widetilde{R}_0\big\|_{H^{2m-1}(\pa E)} \leq C(\varepsilon+h)\|\nabla_{\pa E}\Delta^m_{\pa E} u\|_{L^2(\pa E)}+C\big(\|\Delta^m_{\pa E} u\|_{L^2(\pa E)}+h+\|u\|_{C^1(\pa E)}\big)
 \end{equation}
and
\begin{equation}\label{eq:upg_H}
	\big\|\psi^0(\nu_E) H^\varphi_E\big\|_{H^{2m}(\pa E)}+\big\|\Delta^m_{\pa E}\big(\psi^0(\nu_E)\big)\big\|_{L^2(\pa E)} \leq C.
\end{equation}
\end{lemma}
\begin{proof}
Throughout the proof, $C$ denotes a positive constant depending only on $n$, $\varphi$, $\psi$, $R_0$, $r_0$ and $K_0$, whose value may change from line to line. We use the notation $\star$ and $\mathcal{P}_j$ introduced in Appendix~\ref{appendix}. We divide the proof into three steps.

\smallskip
\noindent\textit{Step 1.} In this step we prove~\eqref{eq:upg_H}. Since $E$ is $C^{2m+3}$-regular, Lemma~\ref{lem:der_tensor_normal} holds for $1 \leq i \leq 2m+2$, and therefore $\overline{\nabla}^i \big(\psi^0(\nu_E)\big)=\mathcal{P}_i$ and $\overline{\nabla}^i \big(\mathcal{A}(\nu_E)\big)=\mathcal{P}_i$ for $1 \leq i \leq 2m+2$. Using~\eqref{eq:geometric-curv-bound} together with Lemma~\ref{lem:Leibniz}, applied with $T_1=\dots=T_\ell=B_E$, we get
\begin{equation}\label{eq:upg_P}
	\|\mathcal{P}_j\|_{L^\infty(\pa E)} \leq C \quad \text{for } 0 \leq j \leq 2, \qquad \|\mathcal{P}_j\|_{L^2(\pa E)} \leq C \quad \text{for } 0 \leq j \leq 2m+1.
\end{equation}
By the definition~\eqref{def_anis_curv}, we have $\psi^0(\nu_E) H^\varphi_E=\psi^0(\nu_E)\,{\rm tr}\big(\nabla^2\varphi(\nu_E)B_E\big)=c(\nu_E)\star B_E$, that is, $\psi^0(\nu_E) H^\varphi_E$ is of the form $\mathcal{P}_1$. Hence, by Lemma~\ref{lem:der_tensor_normal}, $\overline{\nabla}^k\big(\psi^0(\nu_E) H^\varphi_E\big)=\mathcal{P}_{k+1}$ for $0 \leq k \leq 2m$, while $\Delta^m_{\pa E}\big(\psi^0(\nu_E)\big)$ is a contraction of $\mathcal{P}_{2m}$. Therefore,~\eqref{eq:upg_H} follows from~\eqref{eq:upg_P}.

\smallskip
\noindent\textit{Step 2.} In this step we prove~\eqref{eq:upg_R3}. We begin with the following observation. By the assumptions of the lemma and by Proposition~\ref{prop:regularity_F}, $\pa F$ is a normal graph over $\pa E$ with height function $u$ satisfying
\begin{equation}\label{eq:upg_C1eps}
	\|u\|_{C^{1}(\pa E)} \leq \varepsilon \leq 1,
\end{equation}
and $u$ satisfies~\eqref{eq:Euler_Lagrange_u}. Moreover, by Lemma~\ref{lemma:vicinanza_h},
\begin{equation}\label{eq:upg_Linfty}
	\|u\|_{L^\infty(\pa E)} \leq C h.
\end{equation}
Combining~\eqref{eq:upg_Linfty} with Lemma~\ref{lem:hilbert-norm}, applied with $k=m$ and $k=m+1$, and with~\eqref{diogene_e_la_scuola_cinica}, we obtain
 \begin{equation}\label{eq:upg_Hnorms}
 	\|u\|_{H^{2m}(\pa E)} \leq C\big(\|\Delta^m_{\pa E} u\|_{L^2(\pa E)}+h\big), \qquad \|u\|_{H^{2m+1}(\pa E)} \leq C\big(\|\nabla_{\pa E}\Delta^m_{\pa E} u\|_{L^2(\pa E)}+h\big).
 \end{equation}

For every $x \in \pa E$ and every $t \in \R$ with $|t| < c_0 r_0$, where $c_0=c_0(n,\psi)$ is the constant introduced in the proof of Proposition~\ref{prop:regularity_F}, we set $G(x,t):=d^\psi_E\big(x+t\nu_E(x)\big)$. Clearly, $G(x,0)=d^\psi_E(x)=0$. We claim that
\begin{equation}\label{eq:gradient_d_psi}
\nabla d^\psi_E=\frac{\nu_E}{\psi^0(\nu_E)} \qquad \text{on } \pa E,
\end{equation}
so that, in particular, $\nabla d^\psi_E$ is parallel to $\nu_E$ and has the same orientation, and
\[
\pa_t G(x,0)=\nabla d^\psi_E(x)\cdot\nu_E(x)=\frac{1}{\psi^0(\nu_E(x))}.
\]
We first show that $\psi^0(\nabla d^\psi_E)=1$ in $\{|d^\psi_E|<c_0r_0\}$. Indeed, $d^\psi_E$ is $1$-Lipschitz with respect to $\psi$, that is, $|d^\psi_E(z)-d^\psi_E(w)|\leq \psi(z-w)$, so that $\nabla d^\psi_E\cdot v\leq\psi(v)$ for every $v \in \R^n$, and hence $\psi^0(\nabla d^\psi_E)\leq 1$. The opposite inequality follows from the fact that, along a segment joining a point $z$ to a closest point $y \in \pa E$, the function $d^\psi_E$ is affine with slope $\psi(z-y)$ when the segment is parametrized on $[0,1]$, so that $\nabla d^\psi_E(z)\cdot (z-y)=\psi(z-y)$. Moreover, since $d^\psi_E=0$ on $\pa E$, the tangential gradient of $d^\psi_E$ vanishes on $\pa E$, so that $\nabla d^\psi_E(x)=a\,\nu_E(x)$ for some $a \in \R$; since $d^\psi_E<0$ in $E$ and $d^\psi_E>0$ in $\R^n\setminus{\rm cl}(E)$, we have $a\geq 0$. Since $1=\psi^0(a\,\nu_E(x))=a\,\psi^0(\nu_E(x))$, we conclude that $a=\frac{1}{\psi^0(\nu_E(x))}$, which proves~\eqref{eq:gradient_d_psi}.

We are now in a position to write the Taylor expansion of $G(x,\cdot)$ with integral remainder. Recalling the definition~\eqref{un_resto_da_stimare} of $R_3$, we obtain
\begin{equation}\label{eq:R3_Taylor}
	R_3(x)=u^2(x)\,Q\big(x,u(x)\big), \qquad Q(x,t):=\int_0^1(1-s)\,\nabla^2 d^\psi_E\big(x+st\nu_E(x)\big)\nu_E(x)\cdot\nu_E(x)\,ds.
\end{equation}
Since $E$ is $C^{2m+3}$-regular, the function $d^\psi_E$ is of class $C^{2m+3}$ in $\{|d^\psi_E|<c_0r_0\}$, and hence $Q$ is of class $C^{2m+1}$. Moreover, one can show that the derivatives of order $j \geq 2$ of $d^\psi_E$ in $\{|d^\psi_E|<c_0r_0\}$ are controlled by the covariant derivatives of $B_E$ of order at most $j-2$; we omit the proof, which is similar to the one in the isotropic case.  As a consequence, by the chain rule, \eqref{eq:geometric-curv-bound}, \eqref{eq:upg_C1eps} and Lemma~\ref{lem:Leibniz}, the function $x \mapsto Q\big(x,u(x)\big)$ satisfies
\begin{equation}\label{eq:Q_bounds}
\big\|Q(\cdot,u)\big\|_{L^\infty(\pa E)} \leq C, \qquad \big\|Q(\cdot,u)\big\|_{H^{2m-1}(\pa E)} \leq C\big(1+\|u\|_{H^{2m-1}(\pa E)}\big).
\end{equation}
Applying Lemma~\ref{lem:Leibniz} to the product $\psi^0(\nu_E)\, u\, u\, Q(\cdot,u)$ and using~\eqref{eq:upg_P}, \eqref{eq:upg_Linfty} and~\eqref{eq:upg_Hnorms}, we obtain \eqref{eq:upg_R3}.

\smallskip
\noindent\textit{Step 3.} In this step we prove~\eqref{eq:upg_R0}. We first observe that, by Lemma~\ref{lem:Leibniz}, \eqref{eq:geometric-curv-bound}, \eqref{eq:upg_Linfty} and~\eqref{eq:upg_Hnorms},
\begin{equation}\label{eq:upg_uB}
	\|u B_E\|_{H^{2m}(\pa E)} \leq C\big(\|u\|_{L^\infty(\pa E)}\|B_E\|_{H^{2m}(\pa E)}+\|B_E\|_{L^\infty(\pa E)}\|u\|_{H^{2m}(\pa E)}\big) \leq C\big(\|\Delta^m_{\pa E} u\|_{L^2(\pa E)}+h\big).
\end{equation}
\textit{Claim.} Let $T$ be a smooth function (or tensor field) of the variables $(p,q,\nu)$ such that $T(0,0,\nu)=0$, or of the variables $(s,q,b,\nu)$ such that $T(0,0,b,\nu)=0$. Then, for every integer $0 \leq a \leq 2m$,
\begin{equation}\label{eq:upg_comp}
	\begin{split}
		&\|T(uB_E,\overline{\nabla}u,\nu_E)\|_{L^\infty(\pa E)}+\|T(u,\overline{\nabla}u,B_E,\nu_E)\|_{L^\infty(\pa E)} \leq C\|u\|_{C^1(\pa E)},\\
		&\|T(uB_E,\overline{\nabla}u,\nu_E)\|_{H^{a}(\pa E)}+\|T(u,\overline{\nabla}u,B_E,\nu_E)\|_{H^{a}(\pa E)} \leq C\big(\|u\|_{H^{a+1}(\pa E)}+\|u\|_{C^1(\pa E)}\big),
	\end{split}
\end{equation}
where $C$ depends also on $T$.

The first inequality in~\eqref{eq:upg_comp} follows from the smoothness of $T$ and the assumption $T(0,0,\cdot)=0$ (respectively, $T(0,0,\cdot,\cdot)=0$), by the mean value theorem, since all the arguments of $T$ range in a compact set by~\eqref{eq:geometric-curv-bound} and~\eqref{eq:upg_C1eps}. We now prove the second inequality in~\eqref{eq:upg_comp}. By the chain rule, for $1 \leq i \leq a$ the tensor $\overline{\nabla}^i\big[T(uB_E,\overline{\nabla}u,\nu_E)\big]$ is a sum of terms of the form $(\pa^\beta T)(uB_E,\overline{\nabla}u,\nu_E) \star \overline{\nabla}^{\gamma_1}f_1 \star \cdots \star \overline{\nabla}^{\gamma_k}f_k$, with $f_l \in \{uB_E,\overline{\nabla}u,\nu_E\}$, $\gamma_l \geq 1$ and $\sum_l \gamma_l=i$, where $\overline{\nabla}^{\gamma}\nu_E=\overline{\nabla}^{\gamma-1}B_E$. If no $f_l$ involves $u$, then $\pa^\beta T$ is a derivative with respect to $\nu$ only, so that $|\pa^\beta T| \leq C(|u|+|\overline{\nabla}u|)$; otherwise, at least one of the factors $f_l$ involves $u$. In both cases, Lemma~\ref{lem:Leibniz}, applied with the tensors $u$, $\overline{\nabla}u$ and $B_E$, together with~\eqref{eq:geometric-curv-bound} and~\eqref{eq:upg_C1eps}, gives the claim. The case of $T(u,\overline{\nabla}u,B_E,\nu_E)$ is analogous, since the derivatives of $T$ with respect to $(b,\nu)$ also vanish at $(0,0,b,\nu)$.

We now estimate $\widetilde{R}_0$. Multiplying~\eqref{nuovoresto} by $\psi^0(\nu_E)$, we may write
\[
\psi^0(\nu_E)\widetilde{R}_0=\big\langle\widehat{A}_1(uB_E,\overline{\nabla}u,\nu_E),\overline{\nabla}^2u\big\rangle+\big\langle\widehat{A}_2(uB_E,\overline{\nabla}u,\nu_E),\overline{\nabla}(uB_E)\big\rangle+\hat{a}_0(u,\overline{\nabla}u,B_E,\nu_E),
\]
where $\widehat{A}_i:=\psi^0(\nu)\widetilde{A}_i$, $i=1,2$, and $\hat{a}_0:=\psi^0(\nu)\tilde{a}_0$ are smooth and satisfy $\widehat{A}_i(0,0,\cdot)=0$ and $\hat{a}_0(0,0,\cdot,\cdot)=0$. We estimate the three terms separately.

\smallskip
\noindent\textit{Estimate of $\big\|\big\langle\widehat{A}_1,\overline{\nabla}^2u\big\rangle\big\|_{H^{2m-1}(\pa E)}$.} Every covariant derivative of order at most $2m-1$ of $\big\langle T_1,\overline{\nabla}T_2\big\rangle$ is a sum of terms of the form $\overline{\nabla}^{\alpha_1}T_1\star\overline{\nabla}^{\alpha_2}T_2$ with $|\alpha| \leq 2m$. Hence, by Lemma~\ref{lem:Leibniz} with $k=2m$, $T_1=\widehat{A}_1(uB_E,\overline{\nabla}u,\nu_E)$ and $T_2=\overline{\nabla}u$, and by~\eqref{eq:upg_comp} with $a=2m$, \eqref{eq:upg_C1eps} and~\eqref{eq:upg_Hnorms}, we get
\[
\begin{split}
	\big\|\big\langle\widehat{A}_1,\overline{\nabla}^2u\big\rangle\big\|_{H^{2m-1}(\pa E)} &\leq C\|\widehat{A}_1\|_{L^\infty(\pa E)}\|\overline{\nabla}u\|_{H^{2m}(\pa E)}+C\|\overline{\nabla}u\|_{L^\infty(\pa E)}\|\widehat{A}_1\|_{H^{2m}(\pa E)}\\
	&\leq C\|u\|_{C^1(\pa E)}\big(\|u\|_{H^{2m+1}(\pa E)}+\|u\|_{C^1(\pa E)}\big)\\
	& \leq C\varepsilon\big(\|\nabla_{\pa E}\Delta^m_{\pa E} u\|_{L^2(\pa E)}+h\big)+C\|u\|_{C^1(\pa E)}.
\end{split}
\]
\smallskip
\noindent\textit{Estimate of $\big\|\big\langle\widehat{A}_2,\overline{\nabla}(uB_E)\big\rangle\big\|_{H^{2m-1}(\pa E)}$.} Similarly, by Lemma~\ref{lem:Leibniz} with $k=2m$, $T_1=\widehat{A}_2(uB_E,\overline{\nabla}u,\nu_E)$ and $T_2=uB_E$, and by~\eqref{eq:upg_comp}, \eqref{eq:upg_C1eps}, \eqref{eq:upg_Linfty}, \eqref{eq:upg_Hnorms} and~\eqref{eq:upg_uB}, recalling that $\|uB_E\|_{L^\infty(\pa E)} \leq C\|u\|_{L^\infty(\pa E)} \leq Ch$, we obtain
\[
\begin{split}
	\big\|\big\langle\widehat{A}_2,\overline{\nabla}(uB_E)\big\rangle\big\|_{H^{2m-1}(\pa E)} &\leq C\|\widehat{A}_2\|_{L^\infty(\pa E)}\|uB_E\|_{H^{2m}(\pa E)}+C\|uB_E\|_{L^\infty(\pa E)}\|\widehat{A}_2\|_{H^{2m}(\pa E)}\\
	&\leq C\varepsilon\big(\|\Delta^m_{\pa E} u\|_{L^2(\pa E)}+h\big)+Ch\big(\|\nabla_{\pa E}\Delta^m_{\pa E} u\|_{L^2(\pa E)}+h+\|u\|_{C^1(\pa E)}\big).
\end{split}
\]
\smallskip
\noindent\textit{Estimate of $\|\hat{a}_0(u,\overline{\nabla}u,B_E,\nu_E)\|_{H^{2m-1}(\pa E)}$.} Arguing as above, by~\eqref{eq:upg_comp} with $a=2m-1$ and~\eqref{eq:upg_Hnorms}, we obtain
\[
\|\hat{a}_0(u,\overline{\nabla}u,B_E,\nu_E)\|_{H^{2m-1}(\pa E)} \leq C\big(\|u\|_{H^{2m}(\pa E)}+\|u\|_{C^1(\pa E)}\big) \leq C\big(\|\Delta^m_{\pa E} u\|_{L^2(\pa E)}+h+\|u\|_{C^1(\pa E)}\big).
\]

Collecting the last three estimates and recalling that $\varepsilon,h \leq 1$, we obtain~\eqref{eq:upg_R0}. Note that the constant $C$ does not depend on $\varepsilon$, since we only used $\varepsilon \leq 1$.
\end{proof}

In the next proposition we prove a regularity estimate for the solution $u$ of~\eqref{eq:Euler_Lagrange_u}, which will be needed in the proof of the consistency of the flat flows introduced in Definition~\ref{12092023def1}.
 \begin{proposition}\label{lem:upgrade_regularity_u}
 	Let $E \subset \R^n$ be a $C^{2m+3}$-regular set satisfying~\eqref{diogene_e_la_scuola_cinica}, where $m= \lceil \frac{n+3}{4} \rceil$. Then there exist $h_3>0$ and $C_1>0$, depending only on $n$, $\varphi$, $\psi$, $R_0$, $r_0$ and $K_0$, with the following property: for every $h \leq h_3$ and every minimizer $F$ of~\eqref{cosa_c'e'}, $\pa F$ is a normal graph over $\pa E$ whose height function $u \in C^{2m+2}(\pa E)$ satisfies~\eqref{eq:Euler_Lagrange_u} and
 	\begin{equation}\label{eq:upgrade_regularity_u}
 		\frac{1}{h}\, \|\Delta^m_{\pa E} u\|^2_{L^2(\pa E)} + \|\nabla_{\pa E}\Delta^m_{\pa E} u\|^2_{L^2(\pa E)} \leq C_1 h .
 	\end{equation}
 \end{proposition}

\begin{proof}
 Throughout the proof, $C$ denotes a positive constant depending only on $n$, $\varphi$, $\psi$, $R_0$, $r_0$ and $K_0$, whose value may change from line to line; if it also depends on a further parameter $\delta$, we write $C_\delta$. We use the notation $\star$ and $\mathcal{P}_j$ introduced in Appendix~\ref{appendix}. We divide the proof into four steps.

\smallskip
\noindent\textit{Step 1.} Let $\varepsilon \in (0,\min\{1,\frac{r_0}{4}\}]$ be a parameter, depending only on $n$, $\varphi$, $\psi$, $R_0$, $r_0$ and $K_0$, which will be fixed in Step~4, let $h \leq \min\{h_2,1\}$, where $h_2$ is given by Proposition~\ref{prop:regularity_F} with this $\varepsilon$ and $\gamma=\frac14$, and let $F$ be a minimizer of~\eqref{cosa_c'e'}, with height function $u$ over $\pa E$ given by Proposition~\ref{prop:regularity_F}. Since $E$ is $C^{2m+3}$-regular, arguing as in the proof of Proposition~\ref{prop:regularity_F}, one can easily show that $F$ is $C^{2m+4}$-regular. Moreover, the implicit function theorem yields $u \in C^{2m+2}(\pa E)$: indeed, $\nu_E \in C^{2m+2}(\pa E)$ and $u(x)$ is the unique small solution $t$ of $d_F\big(x+t\nu_E(x)\big)=0$, where $\pa_t \big[d_F\big(x+t\nu_E(x)\big)\big]=\nu_F\cdot\nu_E \geq \frac12$ by~\eqref{eq:upg_C1eps}, up to choosing $\varepsilon$ smaller. In addition, by Lemma~\ref{lem:estimate_R3} and its proof (applied with the same $\varepsilon$ and $h$), the function $u$ satisfies~\eqref{eq:Euler_Lagrange_u}, \eqref{eq:upg_C1eps}, \eqref{eq:upg_Linfty} and~\eqref{eq:upg_Hnorms}, the estimates~\eqref{eq:upg_P} and~\eqref{eq:upg_H} hold, and the remainder terms $\widetilde{R}_0$ and $R_3$ satisfy~\eqref{eq:upg_R3} and~\eqref{eq:upg_R0}, with constants independent of $\varepsilon$. We claim that, for every $\delta \in (0,1)$,
\begin{equation}\label{eq:upg_C1}
\|u\|_{C^1(\pa E)}^2 \leq \frac{\delta}{h}\|\Delta^m_{\pa E} u\|_{L^2(\pa E)}^2+C_\delta h^2.
\end{equation}
Indeed, by the Sobolev embedding theorem applied to the function $|\overline{\nabla}u|$ (recall that $|\nabla_{\pa E}|\overline{\nabla}u|| \leq |\overline{\nabla}^2 u|$ a.e.) combined with Proposition~\ref{prop:interpolation} with $k\in\{1,2\}$, $l=2m$, $q=2$, $r=\infty$ and a suitable $p>n-1$, there exists $\theta=\theta(n) \in (0,1)$ such that
\[
\|u\|_{C^1(\pa E)} \leq C\big(\|u\|_{H^{2m}(\pa E)}^\theta\|u\|_{L^\infty(\pa E)}^{1-\theta}+\|u\|_{L^\infty(\pa E)}\big)
\]
(here $\theta<1$ because $2m-\frac{n-1}{2}\geq 2$: indeed, choosing $k=2$ in Proposition~\ref{prop:interpolation}, the condition $p>n-1$ is equivalent to $\theta>\frac{2}{4m-n+1}$, and $\frac{2}{4m-n+1}\leq\frac12$ since $4m\geq n+3$).
Combining this with~\eqref{eq:upg_Linfty}, \eqref{eq:upg_Hnorms} and Young's inequality with exponents $\frac1\theta$ and $\frac{1}{1-\theta}$, and using that $h \leq 1$, we deduce that, for every $\delta \in (0,1)$,
\begin{equation}
	\begin{split}
		\|u\|_{C^1(\pa E)}^2 &\leq C \|\Delta^m_{\pa E} u\|_{L^2(\pa E)}^{2\theta}h^{2-2\theta}+Ch^2 = C\bigg(\frac{\|\Delta^m_{\pa E} u\|_{L^2(\pa E)}^2}{h}\bigg)^{\theta}h^{2-\theta}+Ch^2\\
		& \leq \frac{\delta}{h}\|\Delta^m_{\pa E} u\|_{L^2(\pa E)}^2+C_\delta h^2,
	\end{split}
\end{equation}
that is,~\eqref{eq:upg_C1}.

\smallskip
\noindent\textit{Step 2.} Multiplying~\eqref{eq:Euler_Lagrange_u} by $\psi^0(\nu_E)$, we obtain
\begin{equation}\label{eq:upg_EL_rho}
	\frac{u}{h}=\psi^0(\nu_E)\,\div_{\pa E}\big(\mathcal{A}(\nu_E)\nabla_{\pa E}u\big)+\lambda\,\psi^0(\nu_E)-\psi^0(\nu_E) H^\varphi_E-\psi^0(\nu_E)\widetilde{R}_0-\frac{1}{h}\psi^0(\nu_E) R_3 \qquad \text{on } \pa E.
\end{equation}
Since $\psi^0(\nu_E), \mathcal{A}(\nu_E) \in C^{2m+2}(\pa E)$, $u \in C^{2m+2}(\pa E)$, $H^\varphi_E \in C^{2m+1}(\pa E)$, $\widetilde{R}_0 \in C^{2m}(\pa E)$ and $R_3 \in C^{2m+2}(\pa E)$, all the terms in~\eqref{eq:upg_EL_rho} are of class $C^{2m}$, so that we may apply $\Delta^m_{\pa E}$ to~\eqref{eq:upg_EL_rho}. We get
\begin{equation}\label{eq:upg_EL_Delta_m}
	\begin{split}
	\frac{1}{h}\Delta^m_{\pa E}u=\;&\Delta^m_{\pa E}\Big(\psi^0(\nu_E)\,\div_{\pa E}\big(\mathcal{A}(\nu_E)\nabla_{\pa E}u\big)\Big)+\lambda\,\Delta^m_{\pa E}\big(\psi^0(\nu_E)\big)-\Delta^m_{\pa E}\big(\psi^0(\nu_E) H^\varphi_E\big)\\
	&-\Delta^m_{\pa E}\big(\psi^0(\nu_E)\widetilde{R}_0\big)-\frac{1}{h}\Delta^m_{\pa E}\big(\psi^0(\nu_E) R_3\big) \qquad \text{on } \pa E.
	\end{split}
\end{equation}
Now, applying Lemma~\ref{lem:iterated_commutator} with $A=\nabla^2\varphi$, combined with Remark~\ref{rem:iterated_commutator_finite_regularity} with $l=2m+3$, and using the Leibniz rule together with Lemma~\ref{lem:der_tensor_normal} to handle the factor $\psi^0(\nu_E)$, we obtain
\begin{equation}\label{eq:upg_commutator}
	\begin{split}
	\Delta^m_{\pa E}\Big(\psi^0(\nu_E)\,\div_{\pa E}\big(\mathcal{A}(\nu_E)\nabla_{\pa E}u\big)\Big)&=\psi^0(\nu_E)\,\div_{\pa E}\big(\mathcal{A}(\nu_E)\nabla_{\pa E}\Delta^m_{\pa E}u\big)+r_1, \\
	 r_1&=\sum_{j=1}^{2m+1}\mathcal{P}_j\star\overline{\nabla}^{2m+2-j}u.
	\end{split}
\end{equation}
Moreover, since $\pa E$ has no boundary, integrating by parts, we have
\[
\begin{split}
	\int_{\pa E}\psi^0(\nu_E)\,\div_{\pa E}\big(\mathcal{A}(\nu_E)\nabla_{\pa E}\Delta^m_{\pa E}u\big)\,\Delta^m_{\pa E}u\,d\mathcal{H}^{n-1}=&-\int_{\pa E}\psi^0(\nu_E)\,\mathcal{A}(\nu_E)\nabla_{\pa E}\Delta^m_{\pa E}u\cdot\nabla_{\pa E}\Delta^m_{\pa E}u\,d\mathcal{H}^{n-1}\\
	&-\int_{\pa E}\Delta^m_{\pa E}u\,\mathcal{A}(\nu_E)\nabla_{\pa E}\Delta^m_{\pa E}u\cdot\nabla_{\pa E}\big(\psi^0(\nu_E)\big)\,d\mathcal{H}^{n-1}
\end{split}
\]
and $\int_{\pa E}\Delta^m_{\pa E}f\,\Delta^m_{\pa E}u\,d\mathcal{H}^{n-1}=-\int_{\pa E}\nabla_{\pa E}\Delta^{m-1}_{\pa E}f\cdot\nabla_{\pa E}\Delta^m_{\pa E}u\,d\mathcal{H}^{n-1}$ for $f \in\big\{\psi^0(\nu_E)\widetilde{R}_0,\psi^0(\nu_E) R_3\big\}$. Combining~\eqref{eq:upg_EL_Delta_m} with~\eqref{eq:upg_commutator}, multiplying by $\Delta^m_{\pa E}u$, integrating over $\pa E$ and using the last two identities, we obtain
\begin{equation}\label{eq:upg_identity}
	\frac{1}{h}\|\Delta^m_{\pa E} u\|_{L^2(\pa E)}^2+\int_{\pa E}\psi^0(\nu_E)\,\mathcal{A}(\nu_E)\nabla_{\pa E}\Delta^m_{\pa E}u\cdot\nabla_{\pa E}\Delta^m_{\pa E}u\,d\mathcal{H}^{n-1}=I_1+I_2+I_3+I_4+I_5+I_6,
\end{equation}
where
\[
\begin{split}
	&I_1:=-\int_{\pa E}\Delta^m_{\pa E}u\,\mathcal{A}(\nu_E)\nabla_{\pa E}\Delta^m_{\pa E}u\cdot\nabla_{\pa E}\big(\psi^0(\nu_E)\big)\,d\mathcal{H}^{n-1}, \qquad I_2:=\int_{\pa E}r_1\,\Delta^m_{\pa E}u\,d\mathcal{H}^{n-1},\\
	&I_3:=\lambda\int_{\pa E}\Delta^m_{\pa E}\big(\psi^0(\nu_E)\big)\,\Delta^m_{\pa E}u\,d\mathcal{H}^{n-1}, \qquad I_4:=-\int_{\pa E}\Delta^m_{\pa E}\big(\psi^0(\nu_E) H^\varphi_E\big)\,\Delta^m_{\pa E}u\,d\mathcal{H}^{n-1},\\
	&I_5:=\int_{\pa E}\nabla_{\pa E}\Delta^{m-1}_{\pa E}\big(\psi^0(\nu_E)\widetilde{R}_0\big)\cdot\nabla_{\pa E}\Delta^m_{\pa E}u\,d\mathcal{H}^{n-1},\\
	&I_6:=\frac{1}{h}\int_{\pa E}\nabla_{\pa E}\Delta^{m-1}_{\pa E}\big(\psi^0(\nu_E) R_3\big)\cdot\nabla_{\pa E}\Delta^m_{\pa E}u\,d\mathcal{H}^{n-1}.
\end{split}
\]
It is easy to check that
\begin{equation}\label{eq:upg_rho}
	\psi^0(\nu_E) \geq \frac{1}{C_\psi} \qquad \text{on } \pa E,
\end{equation}
where $C_\psi$ is the constant of \eqref{26_11_26_prima_pranzo}. Combining \eqref{ellipticity_phi}  with~\eqref{eq:upg_rho}, we obtain
\begin{equation}\label{eq:upg_coercive}
	\int_{\pa E}\psi^0(\nu_E)\,\mathcal{A}(\nu_E)\nabla_{\pa E}\Delta^m_{\pa E}u\cdot\nabla_{\pa E}\Delta^m_{\pa E}u\,d\mathcal{H}^{n-1} \geq \mu_0 \|\nabla_{\pa E}\Delta^m_{\pa E} u\|_{L^2(\pa E)}^2, \qquad \mu_0:=\frac{J_\varphi}{C_\psi}.
\end{equation}

\smallskip
\noindent\textit{Step 3.}
We now estimate the terms $I_1,\dots,I_6$.

\noindent\textit{Estimate of $I_1$.} Since $\nabla_{\pa E}\big(\psi^0(\nu_E)\big)=\mathcal{P}_1$, by~\eqref{eq:upg_P} and Young's inequality,
\[
|I_1| \leq C\,\|\Delta^m_{\pa E} u\|_{L^2(\pa E)}\|\nabla_{\pa E}\Delta^m_{\pa E} u\|_{L^2(\pa E)} \leq \frac{\mu_0}{8}\|\nabla_{\pa E}\Delta^m_{\pa E} u\|_{L^2(\pa E)}^2+C\|\Delta^m_{\pa E} u\|_{L^2(\pa E)}^2.
\]
\noindent\textit{Estimate of $I_2$.} We first estimate $r_1$. Writing $\overline{\nabla}^{2m+2-j}u=\overline{\nabla}^{2m+1-j}(\overline{\nabla}u)$ and recalling the structure of $\mathcal{P}_j$, we see that each term of $r_1$ is of the form $c(\nu_E)\star\overline{\nabla}^{a_1}B_E\star\cdots\star\overline{\nabla}^{a_\ell}B_E\star\overline{\nabla}^{2m+1-j}(\overline{\nabla}u)$ with $\sum_{i=1}^\ell a_i+2m+1-j=2m+1-\ell\leq 2m$. Hence Lemma~\ref{lem:Leibniz}, applied with $T_1=\dots=T_\ell=B_E$ and $T_{\ell+1}=\overline{\nabla}u$, together with~\eqref{eq:geometric-curv-bound} and~\eqref{eq:upg_Hnorms}, yields
\begin{equation}\label{eq:upg_r1}
	\|r_1\|_{L^2(\pa E)} \leq C\big(\|u\|_{H^{2m+1}(\pa E)}+\|u\|_{C^1(\pa E)}\big) \leq C\big(\|\nabla_{\pa E}\Delta^m_{\pa E} u\|_{L^2(\pa E)}+h+\|u\|_{C^1(\pa E)}\big).
\end{equation}
Hence, by~\eqref{eq:upg_r1} and Young's inequality,
\[
\begin{split}
|I_2| &\leq \|r_1\|_{L^2(\pa E)}\|\Delta^m_{\pa E} u\|_{L^2(\pa E)} \leq C\big(\|\nabla_{\pa E}\Delta^m_{\pa E} u\|_{L^2(\pa E)}+h+\|u\|_{C^1(\pa E)}\big)\|\Delta^m_{\pa E} u\|_{L^2(\pa E)}\\
& \leq \frac{\mu_0}{8}\|\nabla_{\pa E}\Delta^m_{\pa E} u\|_{L^2(\pa E)}^2+C\big(\|\Delta^m_{\pa E} u\|_{L^2(\pa E)}^2+h^2+\|u\|^2_{C^1(\pa E)}\big).
\end{split}
\]
\noindent\textit{Estimate of $I_3$.} By Remark~\ref{limitatezadiLagrangeMolt}, $|\lambda| \leq C$. Hence, by~\eqref{eq:upg_H} and Young's inequality,
\[
|I_3| \leq |\lambda|\,\big\|\Delta^m_{\pa E}\big(\psi^0(\nu_E)\big)\big\|_{L^2(\pa E)}\|\Delta^m_{\pa E} u\|_{L^2(\pa E)} \leq C\|\Delta^m_{\pa E} u\|_{L^2(\pa E)} \leq \frac{1}{8h}\|\Delta^m_{\pa E} u\|_{L^2(\pa E)}^2+Ch.
\]
\noindent\textit{Estimate of $I_4$.} By~\eqref{eq:upg_H} and Young's inequality,
\[
|I_4| \leq \big\|\Delta^m_{\pa E}\big(\psi^0(\nu_E) H^\varphi_E\big)\big\|_{L^2(\pa E)}\|\Delta^m_{\pa E} u\|_{L^2(\pa E)} \leq C\|\Delta^m_{\pa E} u\|_{L^2(\pa E)} \leq \frac{1}{8h}\|\Delta^m_{\pa E} u\|_{L^2(\pa E)}^2+Ch.
\]
\noindent\textit{Estimate of $I_5$.} Since $\nabla_{\pa E}\Delta^{m-1}_{\pa E}f$ is a contraction of $\overline{\nabla}^{2m-1}f$, by~\eqref{eq:upg_R0} and Young's inequality we conclude that
\[
\begin{split}
|I_5| &\leq C\big\|\psi^0(\nu_E)\widetilde{R}_0\big\|_{H^{2m-1}(\pa E)}\|\nabla_{\pa E}\Delta^m_{\pa E} u\|_{L^2(\pa E)}\\
& \leq \Big(C(\varepsilon+h)+\frac{\mu_0}{8}\Big)\|\nabla_{\pa E}\Delta^m_{\pa E} u\|_{L^2(\pa E)}^2+C\big(\|\Delta^m_{\pa E} u\|_{L^2(\pa E)}^2+h^2+\|u\|^2_{C^1(\pa E)}\big).
\end{split}
\]
\noindent\textit{Estimate of $I_6$.} By~\eqref{eq:upg_R3} and Young's inequality,
\[
\begin{split}
|I_6| &\leq \frac{C}{h}\big\|\psi^0(\nu_E) R_3\big\|_{H^{2m-1}(\pa E)}\|\nabla_{\pa E}\Delta^m_{\pa E} u\|_{L^2(\pa E)} \leq C\big(\|\Delta^m_{\pa E} u\|_{L^2(\pa E)}+h\big)\|\nabla_{\pa E}\Delta^m_{\pa E} u\|_{L^2(\pa E)}\\
& \leq \frac{\mu_0}{8}\|\nabla_{\pa E}\Delta^m_{\pa E} u\|_{L^2(\pa E)}^2+C\big(\|\Delta^m_{\pa E} u\|_{L^2(\pa E)}^2+h^2\big).
\end{split}
\]

\smallskip
\noindent\textit{Step 4: Conclusion.} Combining~\eqref{eq:upg_identity}, \eqref{eq:upg_coercive} and the estimates of Step~3, and recalling that $h \leq 1$, we get
\[
\begin{split}
\frac{1}{h}\|\Delta^m_{\pa E} u\|_{L^2(\pa E)}^2+\mu_0\|\nabla_{\pa E}\Delta^m_{\pa E} u\|_{L^2(\pa E)}^2 \leq &\Big(\frac{1}{4h}+C\Big)\|\Delta^m_{\pa E} u\|_{L^2(\pa E)}^2+\Big(\frac{\mu_0}{2}+C(\varepsilon+h)\Big)\|\nabla_{\pa E}\Delta^m_{\pa E} u\|_{L^2(\pa E)}^2\\
& +C\|u\|^2_{C^1(\pa E)}+Ch.
\end{split}
\]
By~\eqref{eq:upg_C1} with $\delta=\frac{1}{8C}$ we have $C\|u\|^2_{C^1(\pa E)} \leq \frac{1}{8h}\|\Delta^m_{\pa E} u\|_{L^2(\pa E)}^2+Ch^2$, and therefore
\[
\Big(\frac{5}{8h}-C\Big)\|\Delta^m_{\pa E} u\|_{L^2(\pa E)}^2+\Big(\frac{\mu_0}{2}-C(\varepsilon+h)\Big)\|\nabla_{\pa E}\Delta^m_{\pa E} u\|_{L^2(\pa E)}^2 \leq Ch.
\]
We now fix $\varepsilon:=\min\big\{1,\frac{r_0}{4},\frac{\mu_0}{8C}\big\}$ (possibly smaller, as required in Step~1) and set
\[
h_3:=\min\Big\{h_2,1,\frac{\mu_0}{8C},\frac{1}{8C}\Big\},
\]
where $h_2$ is given by Proposition~\ref{prop:regularity_F} with this choice of $\varepsilon$ and $\gamma=\frac14$. Note that $\varepsilon$ and $h_3$ depend only on $n$, $\varphi$, $\psi$, $R_0$, $r_0$ and $K_0$. For every $h \leq h_3$ we have $\frac{5}{8h}-C \geq \frac{1}{2h}$ and $\frac{\mu_0}{2}-C(\varepsilon+h) \geq \frac{\mu_0}{4}$, and hence
\[
\frac{1}{2h}\|\Delta^m_{\pa E} u\|_{L^2(\pa E)}^2+\frac{\mu_0}{4}\|\nabla_{\pa E}\Delta^m_{\pa E} u\|_{L^2(\pa E)}^2 \leq Ch,
\]
which gives~\eqref{eq:upgrade_regularity_u} with $C_1:=C\max\{2,\frac{4}{\mu_0}\}$.
\end{proof}
 
The next lemma allows us to compare Sobolev norms on $\pa E$ with Sobolev norms on a normal graph over $\pa E$. 
\begin{lemma}\label{lem:transfer_sobolev_norms}
	Let $m=\lceil\frac{n+3}{4}\rceil$, let $E\subset\R^n$ be a bounded $C^{2m+3}$-regular set satisfying the \textsc{UBC} with radius $r_0$ and such that $\mathcal{H}^{n-1}(\pa E)\leq A$, let $u\in C^{2m+2}(\pa E)$, set $U(x):=x+u(x)\nu_E(x) $ for $x \in \pa E$
	and let $F\subset\R^n$ be a bounded set such that $\pa F=U(\pa E)$. There exist $\delta_0\in(0,1]$ and $C\geq1$, depending only on $n$, $r_0$ and $A$, with the following property: if
	\begin{equation}\label{eq:transfer_delta}
		\delta:=\|u\|_{C^2(\pa E)}+\|u\|_{H^{2m+1}(\pa E)}+\|uB_E\|_{H^{2m}(\pa E)}\leq\delta_0,
	\end{equation}
	then $F$ is $C^{2m+2}$-regular, $U:\pa E\to\pa F$ is a $C^{2m+2}$-diffeomorphism and, for $\ell\in\{2m,2m+1\}$ and every $f\in C^{\ell}(\pa F)$,
	\begin{equation}\label{eq:georeg_transfer}
		\|f\|_{H^{\ell}(\pa F)}\leq(1+C\delta)\,\|f\circ U\|_{H^{\ell}(\pa E)} .
	\end{equation}
\end{lemma}
\begin{proof}
	Throughout the proof, $C$ denotes a positive constant depending only on $n$, $r_0$ and $A$, whose value may change from line to line. We fix $\delta_0<\min\{1,\frac{r_0}{2}\}$, which may be further decreased in the course of the proof. We recall that, since $E$ satisfies the \textsc{UBC} with radius $r_0$, we have $|B_E|\leq\sqrt{n-1}/r_0$ on $\pa E$; moreover, the constants in Lemma~\ref{lem:Leibniz} and in the Sobolev embedding on $\pa E$ depend only on $n$, $r_0$ and $A$. 
	 We divide the proof into four steps.
	
	\smallskip
	\noindent\textit{Step 1.} Thanks to our regularity assumptions on $E$ and $u$ and to the choice of $\delta_0$, it is easy to show that $\pa F=U(\pa E)$ is a compact $C^{2m+2}$-regular hypersurface, so that $F$ is $C^{2m+2}$-regular, and that $U:\pa E\to\pa F$ is a $C^{2m+2}$-diffeomorphism, whose inverse is $\pi_{\pa E}|_{\pa F}$; the details are left to the reader. Denote by $g$ the metric of $\pa E$ and by $\hat g:=U^*g_{\pa F}$ the pull-back of the metric of $\pa F$, that is, $\hat g(X,Y):=(\nabla_{\pa E}U)X\cdot(\nabla_{\pa E}U)Y$ for $X,Y$ tangent to $\pa E$. Since $U$ is a diffeomorphism, $\hat g$ is a Riemannian metric on $\pa E$ and, by construction, $U:(\pa E,\hat g)\to(\pa F,g_{\pa F})$ is an isometry. Since $\nabla_{\pa E}U=P_{\pa E}+uB_E+\nu_E\otimes\nabla_{\pa E}u$, in a local orthonormal frame of $\pa E$ we have
	\begin{equation}\label{eq:transfer_metric_frame}
		\hat g_{ij}=\delta_{ij}+S_{ij}, \qquad S_{ij}:=2u\,B_{ij}+u^2B_{ik}B_{kj}+u_{;i}\,u_{;j}.
	\end{equation}
		Since $|B_E|\leq\sqrt{n-1}/r_0$ and $\delta\leq1$, we have $|S|\leq C\|u\|_{C^1(\pa E)}\leq C\delta$, and hence $(1-C\delta)\,g\leq\hat g\leq(1+C\delta)\,g$. From this comparison, it is easy to deduce that, up to choosing $\delta_0$ smaller,
	\begin{equation}\label{eq:transfer_metric}
	 	|T|^2_{\hat g}\leq(1+C\delta)\,|T|^2_g \qquad\text{and}\qquad d{\rm vol}_{\hat g}\leq(1+C\delta)\,d{\rm vol}_g
	 \end{equation}
	 for every covariant tensor $T$ of order at most $2m+1$, where $d{\rm vol}_{\hat g}$ and $d{\rm vol}_g$ denote the volume forms induced by $\hat g$ and $g$, respectively. 	 
	 
	 \smallskip
	 \noindent\textit{Step 2.}  Let $\widehat\nabla$ be the Levi-Civita connection of $\hat g$. The difference $D:=\widehat\nabla-\overline\nabla$ is a $(1,2)$-tensor field (see~\cite[Proposition~4.13]{LeeBook2018}). This fact can be easily deduced from~\eqref{conessioneskaska}: indeed, the terms $X^iE_i(Y^k)$ cancel out, so that $D(X,Y)=\sum_{i,j,k}X^iY^j\big(\widehat\Gamma^k_{ij}-\Gamma^k_{ij}\big)E_k$, where $\widehat\Gamma^k_{ij}$ denote the Christoffel symbols of $\widehat\nabla$. Moreover, since $\overline\nabla g=0$, in a local orthonormal frame of $\pa E$ we have
	 \begin{equation}\label{eq:transfer_D_formula}
	 	D^k_{ij}=\tfrac12\,\hat g^{kl}\big(S_{jl;i}+S_{il;j}-S_{ij;l}\big).
	 \end{equation}
	Indeed, both sides of~\eqref{eq:transfer_D_formula} are tensor fields; if we fix $p\in\pa E$ and use normal coordinates for $g$ centered at $p$, then the Christoffel symbols of $g$ and the first derivatives of $g$ vanish at $p$, so that~\eqref{eq:transfer_D_formula} at $p$ follows from the coordinate expression of the Christoffel symbols of $\hat g=g+S$ given in~\cite[Corollary~5.11]{LeeBook2018}. Recall now that $\hat g^{-1}=(g+S)^{-1}$ and $S$ are smooth functions of $(uB_E,\overline\nabla u)$, see~\eqref{eq:transfer_metric_frame}, and that
	 \begin{equation}\label{eq:transfer_nablaS}
	 	\overline\nabla S=2\,\overline\nabla(uB_E)+2\,(uB_E)\star\overline\nabla(uB_E)+\overline\nabla u\star\overline\nabla^2u.
	 \end{equation}
	Therefore, setting $v:=(uB_E,\overline\nabla u)$ and combining~\eqref{eq:transfer_D_formula} and~\eqref{eq:transfer_nablaS}, we deduce that
		\[
D=M_1(v)\star\overline\nabla(uB_E)+M_2(v)\star\overline\nabla^2u,
	\]
	where $M_1$ and $M_2$ are smooth functions whose values are tensors built from $g$ only. We claim that
	\begin{equation}\label{eq:transfer_D}
		\|D\|_{L^\infty(\pa E)}+\|D\|_{H^{2m-1}(\pa E)}\leq C\delta \leq 1 .
	\end{equation}
First, by the chain rule and Lemma~\ref{lem:Leibniz}, we have $\|M_q(v)\|_{L^\infty(\pa E)}+\|M_q(v)\|_{H^{2m-1}(\pa E)}\leq C$ for $q\in\{1,2\}$. Hence, using assumption~\eqref{eq:transfer_delta} combined with the Sobolev embedding $H^{2m}(\pa E)\hookrightarrow C^{1}(\pa E)$ (recall that $2m-\frac{n-1}{2}\geq2$), we get $\|D\|_{L^\infty(\pa E)}\leq C\delta$. Moreover, by Lemma~\ref{lem:Leibniz} with $k=2m-1$, we obtain
\[
\begin{split}
	\|D\|_{H^{2m-1}(\pa E)}\leq{}& C\Big(\|M_1(v)\|_{L^\infty(\pa E)}\|\overline\nabla(uB_E)\|_{H^{2m-1}(\pa E)}+\|M_1(v)\|_{H^{2m-1}(\pa E)}\|\overline\nabla(uB_E)\|_{L^\infty(\pa E)}\Big)\\
	&+C\Big(\|M_2(v)\|_{L^\infty(\pa E)}\|\overline\nabla^2u\|_{H^{2m-1}(\pa E)}+\|M_2(v)\|_{H^{2m-1}(\pa E)}\|\overline\nabla^2u\|_{L^\infty(\pa E)}\Big)\\
	\leq{}& C\big(\|uB_E\|_{H^{2m}(\pa E)}+\|u\|_{H^{2m+1}(\pa E)}+\|u\|_{C^2(\pa E)}\big)\leq C\delta,
\end{split}
\]
which proves~\eqref{eq:transfer_D}, up to choosing $\delta_0$ smaller.

\smallskip
\noindent\textit{Step 3.} Since $\widehat\nabla T=\overline\nabla T+D\star T$ for every covariant tensor field $T$, by induction on $k$ we have, for every $\hat f\in C^{\ell}(\pa E)$ and $1\leq k\leq\ell$,
\begin{equation}\label{eq:transfer_conn}
	\widehat\nabla^k\hat f=\overline\nabla^k\hat f+\sum_{j=1}^{k-1}\mathcal{T}_{k-j}\star\overline\nabla^j\hat f,
\end{equation}
where $\mathcal{T}_i$ denotes any finite sum of tensor fields of the form $\overline\nabla^{c_1}D\star\cdots\star\overline\nabla^{c_r}D$, with $r\geq1$ and $\sum_{s=1}^r(c_s+1)=i$; the easy proof of this fact is left to the reader. In each term of~\eqref{eq:transfer_conn}, the total number of derivatives falling on the factors $D,\dots,D$ and $\overline\nabla\hat f$ is $\sum_s c_s+j-1=k-r-1\leq\ell-2\leq 2m-1$. Therefore, by Lemma~\ref{lem:Leibniz} applied with $T_1=\dots=T_r=D$ and $T_{r+1}=\overline\nabla\hat f$, by~\eqref{eq:transfer_D}, by $\|D\|_{L^\infty(\pa E)}\leq1$ and by the Sobolev embedding $H^{2m}(\pa E)\hookrightarrow C^1(\pa E)$, we get
\begin{equation}\label{eq:transfer_diff}
	\big\|\widehat\nabla^k\hat f-\overline\nabla^k\hat f\big\|_{L^2(\pa E)}\leq C\Big(\|D\|_{H^{\ell-2}(\pa E)}\|\overline\nabla\hat f\|_{L^\infty(\pa E)}+\|D\|_{L^\infty(\pa E)}\|\hat f\|_{H^{\ell-1}(\pa E)}\Big)\leq C\delta\,\|\hat f\|_{H^{\ell}(\pa E)} .
\end{equation}

\smallskip
\noindent\textit{Step 4: Conclusion.}
Let $f\in C^{\ell}(\pa F)$ and set $\hat f:=f\circ U\in C^{\ell}(\pa E)$. Since, by construction, $U:(\pa E,\hat g)\to\pa F$ is an isometry, by the property of the Levi-Civita connection (see~\cite[Proposition~5.13]{LeeBook2018}) we have $\widehat\nabla^k\hat f=U^*\big(\overline\nabla^k_{\pa F}f\big)$ for every $k$, and hence, by~\eqref{eq:transfer_metric},
\[
\|f\|^2_{H^{\ell}(\pa F)}=\sum_{k=0}^{\ell}\int_{\pa E}\big|\widehat\nabla^k\hat f\big|^2_{\hat g}\,d{\rm vol}_{\hat g}\leq(1+C\delta)\sum_{k=0}^{\ell}\big\|\widehat\nabla^k\hat f\big\|^2_{L^2(\pa E)} .
\]
By~\eqref{eq:transfer_diff} and the triangle inequality in $\R^{\ell+1}$, we have
\[
\Big(\sum_{k=0}^{\ell}\big\|\widehat\nabla^k\hat f\big\|^2_{L^2(\pa E)}\Big)^{\frac12}\leq\Big(\sum_{k=0}^{\ell}\big\|\overline\nabla^k\hat f\big\|^2_{L^2(\pa E)}\Big)^{\frac12}+C\delta\,\|\hat f\|_{H^{\ell}(\pa E)}=(1+C\delta)\,\|\hat f\|_{H^{\ell}(\pa E)} .
\]
Combining the last two estimates, we obtain~\eqref{eq:georeg_transfer}.
\end{proof}
In the next lemma we transfer the regularity estimates for the height function $u$ provided by Proposition~\ref{lem:upgrade_regularity_u} to the boundary of the minimizer $F$, keeping track of the dependence on $K_0$.

\begin{lemma}\label{lem:geometric_regularity_F}
	Let $E \subset \R^n$ be a $C^{2m+3}$-regular set satisfying~\eqref{diogene_e_la_scuola_cinica} with $K_0 \geq 1$, where $m= \lceil \frac{n+3}{4} \rceil$, let $h_3$ be the constant given by Proposition~\ref{lem:upgrade_regularity_u}, let $h \leq h_3$ and let $F$ be a minimizer of~\eqref{cosa_c'e'}, so that $\pa F$ is a normal graph over $\pa E$ with height function $u \in C^{2m+2}(\pa E)$. Assume that
	\begin{equation}\label{eq:georeg_hyp}
		\|\Delta^m_{\pa E} u\|_{L^2(\pa E)} \leq L_0\, h 
	\end{equation}
	for some $L_0>0$.
	Then there exist $C_2 \geq 1$, depending only on $n$, $\varphi$, $\psi$, $R_0$ and $r_0$, and $h_4 \in (0,h_3]$, depending only on $n$, $\varphi$, $\psi$, $R_0$, $r_0$ and $K_0$, with the following property: if $h \leq h_4$, then $F$ is $C^{2m+4}$-regular, $F \subset B_{R_0+C_2h}$, $F$ satisfies the \textsc{UBC} with radius $\frac{r_0}{2}$ and
	\begin{equation}\label{eq:georeg_thesis}
		\|H^\varphi_F\|_{H^{2m}(\pa F)} + \|H_F\|_{H^{2m}(\pa F)} \leq C_2\big(1+L_0+K_0^{1-\frac{1}{2m}}\big).
	\end{equation}
\end{lemma}
\begin{proof}
	Throughout the proof, $C$ denotes a positive constant depending only on $n$, $\varphi$, $\psi$, $R_0$ and $r_0$ (in particular, independent of $K_0$, $L_0$ and $h$), while $C_{K_0}$ denotes a positive constant depending only on $n$, $\varphi$, $\psi$, $R_0$, $r_0$ and $K_0$; the values of both constants may change from line to line. Since $h \leq h_3 \leq 1$, we may use all the results established in Lemma~\ref{lem:estimate_R3} and Proposition~\ref{lem:upgrade_regularity_u}, as well as the estimates obtained in their proofs. We divide the proof into four steps.

\smallskip
\noindent\textit{Step 1.} We start by observing that $P(E)\leq C$ by Lemma~\ref{lem:UBC-lambda-min}, since $|E|=1$. Moreover, $|B_E|\leq\sqrt{n-1}/r_0$ on $\pa E$, since $E$ satisfies the \textsc{UBC} with radius $r_0$. Then, by Lemma~\ref{lem:hilbert-norm} with $k=m+1$ and since $K_0\geq 1$, we obtain
\begin{equation}\label{eq:georeg_B}
	\|B_E\|_{H^{2m}(\pa E)} \leq C\big(1+\|\Delta^m_{\pa E} H_E\|_{L^2(\pa E)}\big) \leq C K_0 .
\end{equation}
The crucial observation is that the norms of order $2m-1$ depend sublinearly on $K_0$. Indeed, by Proposition~\ref{prop:interpolation} with $k=2m-1$, $l=2m$, $p=q=r=2$ and $\theta=\frac{2m-1}{2m}$, and since $\|H_E\|_{L^2(\pa E)}\leq C$, we have
\begin{equation}\label{eq:georeg_interp}
	\|\nabla_{\pa E}\Delta^{m-1}_{\pa E}H_E\|_{L^2(\pa E)}\leq C\|H_E\|_{H^{2m}(\pa E)}^{1-\frac{1}{2m}}\|H_E\|_{L^2(\pa E)}^{\frac{1}{2m}}\leq CK_0^{1-\frac{1}{2m}},
\end{equation}
so that, by Lemma~\ref{lem:hilbert-norm} with $k=m$,
\begin{equation}\label{eq:georeg_B_sub}
	\|B_E\|_{H^{2m-1}(\pa E)} \leq C\big(1+\|\nabla_{\pa E}\Delta^{m-1}_{\pa E}H_E\|_{L^2(\pa E)}\big)\leq CK_0^{1-\frac{1}{2m}} .
\end{equation}
	Next, by Lemma~\ref{lemma:vicinanza_h},
	\begin{equation}\label{eq:georeg_Linfty}
		\|u\|_{L^\infty(\pa E)}\leq Ch,
	\end{equation}
	where we stress that the constant does not depend on $K_0$. Lemma~\ref{lem:hilbert-norm} with $k=m$, \eqref{eq:georeg_hyp}, \eqref{eq:georeg_interp} and~\eqref{eq:georeg_Linfty} give
	\begin{equation}\label{eq:georeg_H2m}
		\|u\|_{H^{2m}(\pa E)}\leq C\Big(\|\Delta^m_{\pa E}u\|_{L^2(\pa E)}+\big(1+\|\nabla_{\pa E}\Delta^{m-1}_{\pa E}H_E\|_{L^2(\pa E)}\big)\|u\|_{L^\infty(\pa E)}\Big)\leq C\big(L_0+K_0^{1-\frac{1}{2m}}\big)h .
	\end{equation}
	Finally, by Proposition~\ref{lem:upgrade_regularity_u}, \eqref{eq:upg_Hnorms}, \eqref{eq:upg_uB}, \eqref{eq:geometric-curv-bound} and the Sobolev embedding, we have
	\begin{equation}\label{eq:georeg_small}
		\|u\|_{H^{2m}(\pa E)}+\|uB_E\|_{H^{2m}(\pa E)}\leq C_{K_0}h, \qquad \|u\|_{H^{2m+1}(\pa E)}+\|u\|_{C^2(\pa E)}\leq C_{K_0}\sqrt h, \qquad \|B_E\|_{C^1(\pa E)}\leq C_{K_0}.
	\end{equation}
	The estimates~\eqref{eq:georeg_small} will be used only to show that some error terms are small, while the main terms will be estimated by means of~\eqref{eq:georeg_B}--\eqref{eq:georeg_H2m} only.
	
	\smallskip
	\noindent\textit{Step 2: Uniform ball condition of $F$.} By Step~1 of the proof of Proposition~\ref{lem:upgrade_regularity_u}, $F$ is $C^{2m+4}$-regular. By Lemma~\ref{lemma:vicinanza_h}, $|F|=1$ and $F\Delta E\subset{\rm cl}\big(\mathcal{I}_{Ch}(\pa E)\big)$, hence $F\subset B_{R_0+Ch}$. Moreover, $E$ is uniformly $C^{2,\beta}$-regular for every $\beta\in(0,1)$ (see the proof of Proposition~\ref{prop:regularity_F}) and $\|u\|_{C^2(\pa E)}\leq C_{K_0}\sqrt h$ by~\eqref{eq:georeg_small}. Therefore, arguing as in~\cite[Lemma 4.3]{CFJKsd} (see~\cite[Theorem~2.6]{Da2018}), there exists $h_4\in(0,h_3]$, depending only on $n$, $\varphi$, $\psi$, $R_0$, $r_0$ and $K_0$, such that, for $h\leq h_4$, the set $F$ satisfies the \textsc{UBC} with radius $\frac{r_0}{2}$ and $|B_F|\leq 2\sqrt{n-1}/r_0$ on $\pa F$.
	
	\smallskip
	\noindent\textit{Step 3.} We set $U(x):=x+u(x)\nu_E(x)$ for $x\in\pa E$, so that $U:\pa E\to\pa F$ is a $C^{2m+2}$-diffeomorphism, see Lemma~\ref{lem:transfer_sobolev_norms}. Since $F$ is $C^{2m+4}$-regular, the Euler--Lagrange equation~\eqref{eq:Euler_Lagrange_F} holds pointwise on $\pa F$, and we can rewrite it as
	\begin{equation}\label{eq:georeg_EL}
		H^\varphi_F\circ U=\lambda-\frac{1}{h}\,d^\psi_E\circ U  \qquad\text{on }\pa E.
	\end{equation}
Using~\eqref{un_resto_da_stimare} and~\eqref{eq:R3_Taylor}, we write
\[
\frac{1}{h}d^\psi_E\circ U =w_1+w_2, \quad w_1:=\frac{1}{h}\,c(\nu_E)\,u, \quad c:=\frac{1}{\psi^0}\in C^\infty(\mathbb{S}^{n-1}), \qquad w_2:=\frac{R_3}{h}=\frac{1}{h}\,u^2\,Q(\cdot,u).
\]
We claim that
\begin{equation}\label{eq:georeg_w}
\frac{1}{h}	\|d^\psi_E\circ U\|_{H^{2m}(\pa E)}\leq C\big(L_0+K_0^{1-\frac{1}{2m}}\big)+C_{K_0}h .
\end{equation}
\textit{Estimate of $w_1$.} By Lemma~\ref{lem:der_tensor_normal}, $\overline\nabla^k\big(c(\nu_E)\big)=\mathcal{P}_k$ for $1\leq k\leq 2m$, and every term of $\mathcal{P}_k$ is bounded pointwise by $C|\overline\nabla^{a_1}B_E|\cdots|\overline\nabla^{a_\ell}B_E|$, with $\sum_{i}a_i=k-\ell\leq k-1$. Hence, by Lemma~\ref{lem:Leibniz} applied with $T_1=\dots=T_\ell=B_E$ and by~\eqref{eq:georeg_B_sub},
\[
\|c(\nu_E)\|_{H^{2m}(\pa E)}\leq C\big(1+\|B_E\|_{H^{2m-1}(\pa E)}\big)\leq CK_0^{1-\frac{1}{2m}} .
\]
Applying Lemma~\ref{lem:Leibniz} with $T_1=u$ and $T_2=c(\nu_E)$, and using~\eqref{eq:georeg_Linfty} and~\eqref{eq:georeg_H2m}, we get
\begin{equation}\label{eq:georeg_w1}
	\|w_1\|_{H^{2m}(\pa E)}\leq\frac{C}{h}\Big(\|c(\nu_E)\|_{L^\infty(\pa E)}\|u\|_{H^{2m}(\pa E)}+\|u\|_{L^\infty(\pa E)}\|c(\nu_E)\|_{H^{2m}(\pa E)}\Big)\leq C\big(L_0+K_0^{1-\frac{1}{2m}}\big).
\end{equation}
\textit{Estimate of $w_2$.} Recall that $Q(x,t)=\int_0^1(1-s)\,\nabla^2d^\psi_E\big(x+st\nu_E(x)\big)\nu_E(x)\cdot\nu_E(x)\,ds$, see~\eqref{eq:R3_Taylor}. Arguing exactly as in Step~2 of the proof of Lemma~\ref{lem:estimate_R3} (see~\eqref{eq:Q_bounds}), but with $2m$ in place of $2m-1$, we obtain
\[
\|Q(\cdot,u)\|_{L^\infty(\pa E)}\leq C_{K_0}, \qquad \|Q(\cdot,u)\|_{H^{2m}(\pa E)}\leq C_{K_0}\big(1+\|u\|_{H^{2m}(\pa E)}\big)\leq C_{K_0}.
\]
Hence, by Lemma~\ref{lem:Leibniz} with $T_1=T_2=u$ and $T_3=Q(\cdot,u)$, \eqref{eq:georeg_Linfty} and~\eqref{eq:georeg_small},
\begin{equation}\label{eq:georeg_w2}
	\|w_2\|_{H^{2m}(\pa E)}\leq\frac{C}{h}\Big(\|u\|^2_{L^\infty(\pa E)}\|Q(\cdot,u)\|_{H^{2m}(\pa E)}+\|u\|_{L^\infty(\pa E)}\|Q(\cdot,u)\|_{L^\infty(\pa E)}\|u\|_{H^{2m}(\pa E)}\Big)\leq C_{K_0}h .
\end{equation}
Combining~\eqref{eq:georeg_w1} and~\eqref{eq:georeg_w2}, we obtain~\eqref{eq:georeg_w}.

\smallskip
\noindent\textit{Step 4: Conclusion.} We observe that, by~\eqref{eq:georeg_small},
$$ 	\delta=\|u\|_{C^2(\pa E)}+\|u\|_{H^{2m+1}(\pa E)}+\|uB_E\|_{H^{2m}(\pa E)} \leq C_{K_0} \sqrt{h},$$
where $\delta$ is exactly the quantity defined in~\eqref{eq:transfer_delta}. Therefore, up to decreasing $h_4$ so that $C_{K_0}\sqrt{h_4}\leq\delta_0$, where $\delta_0$ is given by Lemma~\ref{lem:transfer_sobolev_norms} with $A=C$, we may apply Lemma~\ref{lem:transfer_sobolev_norms}, and~\eqref{eq:georeg_transfer} holds with $1+C_{K_0}\sqrt h$ in place of $1+C\delta$. Now, using~\eqref{eq:georeg_transfer} with $\ell=2m$ and $f=H^\varphi_F$, combined with~\eqref{eq:georeg_EL}, $\mathcal{H}^{n-1}(\pa E)\leq C$ and~\eqref{eq:georeg_w}, we have
\[
\begin{split}
	\|H^\varphi_F\|_{H^{2m}(\pa F)}&\leq\big(1+C_{K_0}\sqrt h\big)\Big(|\lambda|\,\mathcal{H}^{n-1}(\pa E)^{\frac12}+\frac1h\|d^\psi_E\circ U\|_{H^{2m}(\pa E)}\Big)\\
	&\leq\big(1+C_{K_0}\sqrt h\big)\Big(C\big(1+L_0+K_0^{1-\frac{1}{2m}}\big)+C_{K_0}h\Big),
\end{split}
\]
and hence, up to decreasing $h_4$,
\begin{equation}\label{eq:georeg_Hphi}
	\|H^\varphi_F\|_{H^{2m}(\pa F)}\leq C\big(1+L_0+K_0^{1-\frac{1}{2m}}\big).
\end{equation}
Finally it is easy to check that we are in the condition to use Lemma~\ref{lem:elliptic_anisotropic_curvature}. Therefore, from~\eqref{eq:georeg_Hphi} we deduce that
\[
\|H_F\|_{H^{2m}(\pa F)}\leq C\big(1+\|H^\varphi_F\|_{H^{2m}(\pa F)}\big)\leq C\big(1+L_0+K_0^{1-\frac{1}{2m}}\big).
\]
Combining this with~\eqref{eq:georeg_Hphi}, we obtain~\eqref{eq:georeg_thesis}.
\end{proof}
As the last result of this section, we prove a technical lemma. More precisely, we show that assumption~\eqref{eq:georeg_hyp} in Lemma~\ref{lem:geometric_regularity_F} can be replaced by the analogous assumption~\eqref{06_12_2026_mattina1} on the function $d^\psi_E\circ U$. This will be needed later, in the proof of the consistency of the flat flow; see Section~\ref{sec:proof_main}.
\begin{lemma}\label{lem:geometric_regularity_xi}
	Let $E$, $h_3$, $h$, $F$ and $u$ be as in Lemma~\ref{lem:geometric_regularity_F}, and set $\xi_{F,E}:=d^\psi_E\circ U$, where $U(x):=x+u(x)\nu_E(x)$ for $x\in\pa E$. Assume that
	\begin{equation}\label{06_12_2026_mattina1}
		\|\Delta^m_{\pa E}\xi_{F,E}\|_{L^2(\pa E)}\leq L_0h
	\end{equation}
	for some $L_0>0$. Then there exist $\widehat{L}\geq1$, depending only on $n$, $\varphi$, $\psi$, $R_0$ and $r_0$, and $\widehat{h}_4\in(0,h_4]$, depending only on $n$, $\varphi$, $\psi$, $R_0$, $r_0$ and $K_0$, such that, if $h\leq\widehat{h}_4$, then
	\begin{equation}\label{eq:cor_georeg_u}
		\|\Delta^m_{\pa E}u\|_{L^2(\pa E)}\leq\widehat{L}\big(1+L_0+K_0^{1-\frac{1}{2m}}\big)h .
	\end{equation}
\end{lemma}
\begin{proof}
Throughout the proof, $C$ and $C_{K_0}$ are as in the proof of Lemma~\ref{lem:geometric_regularity_F}. We first observe that estimates~\eqref{eq:georeg_interp}, \eqref{eq:georeg_Linfty} and~\eqref{eq:georeg_small}, as well as~\eqref{eq:georeg_w2}, do not rely on assumption~\eqref{eq:georeg_hyp}, and therefore they hold also in the present setting. Moreover, arguing as in the estimate of $\|c(\nu_E)\|_{H^{2m}(\pa E)}$ in Step~3 of the proof of Lemma~\ref{lem:geometric_regularity_F}, with $\psi^0$ in place of $c=\frac{1}{\psi^0}$, we have
\begin{equation}\label{eq:cor_psi0}
	\|\psi^0(\nu_E)\|_{L^\infty(\pa E)}\leq C, \qquad \|\psi^0(\nu_E)\|_{H^{2m}(\pa E)}\leq CK_0^{1-\frac{1}{2m}} .
\end{equation}
Since $d^\psi_E$ vanishes on $\pa E$ and is Lipschitz continuous, we have $\|\xi_{F,E}\|_{L^\infty(\pa E)}\leq C\|u\|_{L^\infty(\pa E)}$; hence, by~\eqref{eq:georeg_Linfty}, $\|\xi_{F,E}\|_{L^\infty(\pa E)}\leq Ch$. Therefore, by Lemma~\ref{lem:hilbert-norm} with $k=m$, \eqref{06_12_2026_mattina1} and~\eqref{eq:georeg_interp},
\begin{equation}\label{eq:cor_xi_H2m}
	\begin{split}
		\|\xi_{F,E}\|_{H^{2m}(\pa E)}&\leq C\Big(\|\Delta^m_{\pa E}\xi_{F,E}\|_{L^2(\pa E)}+\big(1+\|\nabla_{\pa E}\Delta^{m-1}_{\pa E}H_E\|_{L^2(\pa E)}\big)\|\xi_{F,E}\|_{L^\infty(\pa E)}\Big)\\
		&\leq C\big(L_0+K_0^{1-\frac{1}{2m}}\big)h .
	\end{split}
\end{equation}

By~\eqref{un_resto_da_stimare}, we have $u=\psi^0(\nu_E)\big(\xi_{F,E}-R_3\big)$ on $\pa E$. Recalling that $R_3=u^2Q(\cdot,u)$, by~\eqref{eq:georeg_Linfty}, \eqref{eq:georeg_w2} and the bound on $\|Q(\cdot,u)\|_{L^\infty(\pa E)}$ in Step~3 of the proof of Lemma~\ref{lem:geometric_regularity_F}, we get
\[
\|R_3\|_{L^\infty(\pa E)}\leq C_{K_0}h^2, \qquad \|R_3\|_{H^{2m}(\pa E)}=h\,\|w_2\|_{H^{2m}(\pa E)}\leq C_{K_0}h^2 .
\]
Therefore, by Lemma~\ref{lem:Leibniz} with $T_1=\psi^0(\nu_E)$ and $T_2=\xi_{F,E}-R_3$, and by~\eqref{eq:cor_psi0}, \eqref{eq:cor_xi_H2m} and the above bounds on $\xi_{F,E}$ and $R_3$,
\[
\begin{split}
	\|u\|_{H^{2m}(\pa E)}&\leq C\Big(\|\psi^0(\nu_E)\|_{L^\infty(\pa E)}\|\xi_{F,E}-R_3\|_{H^{2m}(\pa E)}+\|\xi_{F,E}-R_3\|_{L^\infty(\pa E)}\|\psi^0(\nu_E)\|_{H^{2m}(\pa E)}\Big)\\
	&\leq C\big(L_0+K_0^{1-\frac{1}{2m}}\big)h+C_{K_0}h^2 .
\end{split}
\]
Since $\|\Delta^m_{\pa E}u\|_{L^2(\pa E)}\leq C\|u\|_{H^{2m}(\pa E)}$, choosing $\widehat{h}_4\in(0,h_4]$ such that $C_{K_0}\widehat{h}_4\leq1$, we obtain~\eqref{eq:cor_georeg_u} for every $h\leq\widehat{h}_4$.
\end{proof}
 \section{Iteration lemma} \label{iterazionesezione}
	In this section we prove an iteration estimate. Throughout this section, $m=\lceil\frac{n+3}{4}\rceil$ and $E\subset\R^n$ is a $C^{2m+3}$-regular set satisfying~\eqref{diogene_e_la_scuola_cinica} with $K_0\geq1$. Let $h\leq h_3$, where $h_3$ is the constant given by Proposition~\ref{lem:upgrade_regularity_u}, and let
	\begin{equation}
		F \in \operatorname*{arg\,min} \left\{ \mathcal{F}_{h}(A,E) : A \subset \R^n \text{ Borel} \right\}.
	\end{equation}
	By Proposition~\ref{lem:upgrade_regularity_u}, $\pa F$ is a normal graph over $\pa E$, that is,
	$
	\pa F=\{x+u_{F,E}(x)\nu_E(x):\, x\in\pa E\},
	$	where the height function $u_{F,E}\in C^{2m+2}(\pa E)$ satisfies
	\begin{equation}\label{eq:iter_upg_FE}
		\frac{1}{h}\|\Delta^m_{\pa E}u_{F,E}\|^2_{L^2(\pa E)}+\|\nabla_{\pa E}\Delta^m_{\pa E}u_{F,E}\|^2_{L^2(\pa E)}\leq C_1h,
	\end{equation}
	and $C_1$ depends only on $n$, $\varphi$, $\psi$, $R_0$, $r_0$ and $K_0$. By Lemmas~\ref{lemma:vicinanza_h} and~\ref{lem:geometric_regularity_F}, there exist $h_4,C_2>0$, depending only on $n$, $\varphi$, $\psi$, $R_0$, $r_0$ and $K_0$, such that, for every $h\leq h_4$, $F$ is $C^{2m+4}$-regular, $|F|=1$, $F\Subset B_{2R_0}$ (indeed, by Lemma~\ref{lem:geometric_regularity_F}, up to increasing $C_2$ we have $F\subset B_{R_0+C_2h}$, and, up to decreasing $h_4$, we may assume that $C_2h_4<R_0$), $F$ satisfies the \textsc{UBC} with radius $\frac{r_0}{2}$, and
	\begin{equation}\label{eq:iter_FE}
		\begin{split}
			&\|u_{F,E}\|_{L^\infty(\pa E)}\leq C_2h, \qquad \|u_{F,E}\|_{H^{2m}(\pa E)}\leq C_2 h,\\
			&\|H^\varphi_F\|_{H^{2m}(\pa F)}+\|H_F\|_{H^{2m}(\pa F)}\leq C_2.
		\end{split}
	\end{equation}
	In particular, $F$ is a $C^{2m+3}$-regular set satisfying~\eqref{diogene_e_la_scuola_cinica} with $2R_0$, $\frac{r_0}{2}$ and $C_2$ in place of $R_0$, $r_0$ and $K_0$, respectively.

	We now apply Proposition~\ref{lem:upgrade_regularity_u} and Lemma~\ref{lem:geometric_regularity_F} with $F$ in place of $E$ and with $2R_0$, $\frac{r_0}{2}$ and $C_2$ in place of $R_0$, $r_0$ and $K_0$, respectively. We denote by $\tilde h_3$ and $\tilde C_1$ the constants given by Proposition~\ref{lem:upgrade_regularity_u}, and by $\tilde C_2\geq1$ and $\tilde h_4\in(0,\tilde h_3]$ the constants given by Lemma~\ref{lem:geometric_regularity_F}; note that all these constants depend only on $n$, $\varphi$, $\psi$, $R_0$, $r_0$ and $K_0$. We set
	\[
	h_5:=\min\Big\{h_4,\tilde h_4,\frac{R_0}{2\tilde C_2}\Big\}.
	\]
	Let $h\leq h_5$ and let
	\begin{equation}
		G \in \operatorname*{arg\,min} \left\{ \mathcal{F}_{h}(A,F) : A \subset \R^n \text{ Borel} \right\}.
	\end{equation}
	By Proposition~\ref{lem:upgrade_regularity_u}, $\pa G$ is a normal graph over $\pa F$, that is,
	$
	\pa G=\{x+u_{G,F}(x)\nu_F(x):\, x\in\pa F\},
	$
	where the height function $u_{G,F}\in C^{2m+2}(\pa F)$ satisfies
	\begin{equation}\label{eq:iter_upg_GF}
		\frac{1}{h}\|\Delta^m_{\pa F}u_{G,F}\|^2_{L^2(\pa F)}+\|\nabla_{\pa F}\Delta^m_{\pa F}u_{G,F}\|^2_{L^2(\pa F)}\leq \tilde C_1h .
	\end{equation}
	Moreover, by Lemmas~\ref{lemma:vicinanza_h} and~\ref{lem:geometric_regularity_F}, $G$ is $C^{2m+4}$-regular, $|G|=1$, $G \subset B_{3R_0}$ (indeed, by Lemma~\ref{lem:geometric_regularity_F} applied with $F$ in place of $E$, we have $G\subset B_{2R_0+\tilde C_2h}\subset B_{3R_0}$, since $\tilde C_2h\leq\tilde C_2h_5\leq \frac{R_0}{2}$), $G$ satisfies the \textsc{UBC} with radius $\frac{r_0}{4}$, and
	\begin{equation}\label{eq:iter_GF}
		\begin{split}
			&\|u_{G,F}\|_{L^\infty(\pa F)}\leq \tilde C_2h, \qquad \|u_{G,F}\|_{H^{2m}(\pa F)}\leq \tilde C_2 h,\\
			&\|H^\varphi_G\|_{H^{2m}(\pa G)}+\|H_G\|_{H^{2m}(\pa G)}\leq \tilde C_2.
		\end{split}
	\end{equation}

	Throughout this section, we use the notation just introduced and we always assume that $h\leq h_5$. Moreover, given a $C^2$-regular set $A\subset\R^n$, we denote by $\overline{\nabla}_{\pa A}$ the Levi-Civita connection on $\pa A$ and by $\overline{\nabla}^k_{\pa A}$ its $k$-th iterate, $k\in\N$, in order to distinguish the covariant derivatives on $\pa E$, $\pa F$ and $\pa G$.
	
	 We now prove a lemma that is essential for establishing the main result of this section. We set $U_{G,F}(x):=x+u_{G,F}(x)\nu_F(x)$ for $x\in\pa F$, and we denote by $R_3^{G,F}$ and $\widetilde R_0^{G,F}$ the remainder terms defined in~\eqref{un_resto_da_stimare} and~\eqref{nuovoresto}, respectively, with $F$, $G$ and $u_{G,F}$ in place of $E$, $F$ and $u$.
\begin{lemma}\label{lem:iter_coercive}
	Let $E$, $F$ and $G$ be as at the beginning of the section and let
	\begin{equation}\label{eq:iter_xi}
		\xi_{G,F}:=d^\psi_F\circ U_{G,F}=\frac{u_{G,F}}{\psi^0(\nu_F)}+R_3^{G,F} \qquad \text{on } \pa F.
	\end{equation}
	There exist constants $C>0$ and $h_6\in(0,h_5]$, depending only on $n$, $\varphi$, $\psi$, $R_0$, $r_0$ and $K_0$, such that, for every $h\leq h_6$,
	\begin{equation}\label{eq:iter_coercive}
		\begin{split}
			\Big(\frac{1}{h}-C\Big)\|\Delta^m_{\pa F}\xi_{G,F}\|^2_{L^2(\pa F)}&+\frac12\int_{\pa F}\frac{1}{\psi^0(\nu_F)}\,\mathcal{A}(\nu_F)\nabla_{\pa F}\Delta^m_{\pa F}u_{G,F}\cdot\nabla_{\pa F}\Delta^m_{\pa F}u_{G,F}\,d\mathcal{H}^{n-1}\\
			&\leq-\int_{\pa F}\Delta^m_{\pa F}H^\varphi_F\,\Delta^m_{\pa F}\xi_{G,F}\,d\mathcal{H}^{n-1}+Ch^2 .
		\end{split}
	\end{equation}
\end{lemma}
\begin{proof}
	Throughout the proof, $C$ denotes a positive constant depending only on $n$, $\varphi$, $\psi$, $R_0$, $r_0$ and $K_0$, whose value may change from line to line; if it also depends on a further parameter $\delta$, we write $C_\delta$. 	We divide the proof into four steps.
	
	\smallskip
	\noindent\textit{Step 1.} Using~\eqref{eq:iter_upg_GF}, \eqref{eq:iter_GF} and~\eqref{eq:upg_Hnorms}, the latter applied with $F$ and $G$ in place of $E$ and $F$, combined with the Sobolev embedding theorem, we obtain
		\begin{equation}\label{eq:iter_C1}
		\|u_{G,F}\|_{C^1(\pa F)}\leq C\big(\|\Delta^m_{\pa F}u_{G,F}\|_{L^2(\pa F)}+h\big), \qquad \|u_{G,F}\|_{C^1(\pa F)}\leq C\sqrt h .
	\end{equation}
	Next, arguing as in the estimate of $w_2$ in the proof of Lemma~\ref{lem:geometric_regularity_F}, with $F$ and $G$ in place of $E$ and $F$, we obtain
\begin{equation}\label{eq:iter_R3}
	\|R_3^{G,F}\|_{H^{2m}(\pa F)}\leq Ch\big(\|\Delta^m_{\pa F}u_{G,F}\|_{L^2(\pa F)}+h\big).
\end{equation}

\smallskip
\noindent\textit{Claim.} Up to choosing $h_6$ small enough, we have
\begin{equation}\label{eq:iter_v_xi}
	\|\Delta^m_{\pa F}u_{G,F}\|_{L^2(\pa F)}\leq C(\|\Delta^m_{\pa F}\xi_{G,F}\|_{L^2(\pa F)}+h).
\end{equation}
Indeed, by the Leibniz rule and Lemma~\ref{lem:der_tensor_normal}, $\Delta^m_{\pa F}\Big(\frac{u_{G,F}}{\psi^0(\nu_F)}\Big)-\frac{1}{\psi^0(\nu_F)}\Delta^m_{\pa F}u_{G,F}$ is a sum of terms of the form $\mathcal{P}_j\star\overline\nabla_{\pa F}^{2m-j}u_{G,F}$, $1\leq j\leq 2m$. Hence, by Lemma~\ref{lem:Leibniz} applied with $T_1=\dots=T_\ell=B_F$, for suitable $\ell\leq j$, and $T_{\ell+1}=u_{G,F}$, by Proposition~\ref{prop:interpolation} (applied, for every $0\leq k\leq 2m-1$, with $l=2m$, $p=q=r=2$ and $\theta=\frac{k}{2m}$), combined with $\|u_{G,F}\|_{L^2(\pa F)}\leq C\|u_{G,F}\|_{L^\infty(\pa F)}\leq Ch$, with~\eqref{eq:upg_Hnorms} applied with $F$ and $G$ in place of $E$ and $F$, which gives $\|u_{G,F}\|_{H^{2m}(\pa F)}\leq C(\|\Delta^m_{\pa F}u_{G,F}\|_{L^2(\pa F)}+h)$, and by Young's inequality, for every $\delta\in(0,1)$ we have
\begin{equation}\label{03_12_26_form1}
\begin{split}
	\Big\|\Delta^m_{\pa F}\Big(\frac{u_{G,F}}{\psi^0(\nu_F)}\Big)-\frac{1}{\psi^0(\nu_F)}\Delta^m_{\pa F}u_{G,F}\Big\|_{L^2(\pa F)}&\leq C\big(\|u_{G,F}\|_{H^{2m-1}(\pa F)}+\|u_{G,F}\|_{L^\infty(\pa F)}\big)\\
	&\leq \delta\|\Delta^m_{\pa F}u_{G,F}\|_{L^2(\pa F)}+C_\delta h .
\end{split}
\end{equation}
Combining this estimate with~\eqref{eq:iter_R3} and with the inequality $\frac{1}{\psi^0(\nu_F)}\geq c_\psi$, which follows from~\eqref{26_11_26_prima_pranzo}, we get
\[
\begin{split}
	c_\psi\|\Delta^m_{\pa F}u_{G,F}\|_{L^2(\pa F)}&\leq \|\Delta^m_{\pa F}\xi_{G,F}\|_{L^2(\pa F)}+\|\Delta^m_{\pa F}R_3^{G,F}\|_{L^2(\pa F)}\\
	&\quad+\Big\|\Delta^m_{\pa F}\Big(\frac{u_{G,F}}{\psi^0(\nu_F)}\Big)-\frac{1}{\psi^0(\nu_F)}\Delta^m_{\pa F}u_{G,F}\Big\|_{L^2(\pa F)}\\
	&\leq \|\Delta^m_{\pa F}\xi_{G,F}\|_{L^2(\pa F)}+(Ch+\delta)\|\Delta^m_{\pa F}u_{G,F}\|_{L^2(\pa F)}+C_\delta h,
\end{split}
\]
and~\eqref{eq:iter_v_xi} follows by choosing $\delta=\frac{c_\psi}{4}$ and $h$ small enough.

As a consequence of~\eqref{eq:iter_v_xi} and~\eqref{03_12_26_form1}, we have
\begin{equation}\label{eq:iter_xi1}
	\begin{split}
		\Big\|\Delta^m_{\pa F}\Big(\frac{u_{G,F}}{\psi^0(\nu_F)}\Big)\Big\|_{L^2(\pa F)}\leq C\big(\|\Delta^m_{\pa F}\xi_{G,F}\|_{L^2(\pa F)}+h\big).
	\end{split}
\end{equation}
Finally, we set $\rho:=\nabla_{\pa F}\Delta^m_{\pa F}\Big(\frac{u_{G,F}}{\psi^0(\nu_F)}\Big)-\frac{1}{\psi^0(\nu_F)}\nabla_{\pa F}\Delta^m_{\pa F}u_{G,F}$. Arguing as above and using~\eqref{eq:iter_v_xi}, we obtain
\begin{equation}\label{eq:iter_rho}
	\|\rho\|_{L^2(\pa F)}\leq C\big(\|u_{G,F}\|_{H^{2m}(\pa F)}+\|u_{G,F}\|_{L^\infty(\pa F)}\big)\leq C(\|\Delta^m_{\pa F}\xi_{G,F}\|_{L^2(\pa F)}+h).
\end{equation}

\smallskip
\noindent\textit{Step 2: The main identity.} Applying~\eqref{eq:Euler_Lagrange_u} with $F$, $G$ and $u_{G,F}$ in place of $E$, $F$ and $u$, and with a Lagrange multiplier $\lambda_G\in\R$, and combining it with~\eqref{un_resto_da_stimare} and~\eqref{eq:iter_xi}, we obtain
\begin{equation}\label{eq:iter_EL}
	\frac{1}{h}\,\xi_{G,F}=\div_{\pa F}\big(\mathcal{A}(\nu_F)\nabla_{\pa F}u_{G,F}\big)+\lambda_G-H^\varphi_F-\widetilde R_0^{G,F} \qquad \text{on } \pa F .
\end{equation}
Since $F$ is $C^{2m+4}$-regular by Lemma~\ref{lem:geometric_regularity_F} and $u_{G,F}\in C^{2m+2}(\pa F)$ by Proposition~\ref{lem:upgrade_regularity_u} applied to $F$ (see the beginning of the section), all the terms in~\eqref{eq:iter_EL} are of class $C^{2m}$, and we may apply $\Delta^m_{\pa F}$ to~\eqref{eq:iter_EL}. By Lemma~\ref{lem:iterated_commutator} with $A=\nabla^2\varphi$, combined with Remark~\ref{rem:iterated_commutator_finite_regularity} with $l=2m+4$, we get
\[
\frac{1}{h}\,\Delta^m_{\pa F}\xi_{G,F}=\div_{\pa F}\big(\mathcal{A}(\nu_F)\nabla_{\pa F}\Delta^m_{\pa F}u_{G,F}\big)+r-\Delta^m_{\pa F}H^\varphi_F-\Delta^m_{\pa F}\widetilde R_0^{G,F}, \quad r=\sum_{j=1}^{2m+1}\mathcal{P}_j\star\overline\nabla_{\pa F}^{2m+2-j}u_{G,F} .
\]
We multiply this identity by $\Delta^m_{\pa F}\Big(\frac{u_{G,F}}{\psi^0(\nu_F)}\Big)=\Delta^m_{\pa F}\xi_{G,F}-\Delta^m_{\pa F}R_3^{G,F}$ and integrate over $\pa F$. Integrating by parts and recalling the definition of $\rho$, we obtain
\begin{equation}\label{eq:iter_identity}
	\begin{split}
		\frac{1}{h}\|\Delta^m_{\pa F}\xi_{G,F}\|^2_{L^2(\pa F)}&+\int_{\pa F}\frac{1}{\psi^0(\nu_F)}\,\mathcal{A}(\nu_F)\nabla_{\pa F}\Delta^m_{\pa F}u_{G,F}\cdot\nabla_{\pa F}\Delta^m_{\pa F}u_{G,F}\,d\mathcal{H}^{n-1}\\
		&=-\int_{\pa F}\Delta^m_{\pa F}H^\varphi_F\,\Delta^m_{\pa F}\xi_{G,F}\,d\mathcal{H}^{n-1}+J_1+J_2+J_3+J_4+J_5,
	\end{split}
\end{equation}
where
\[
\begin{split}
	&J_1:=\frac{1}{h}\int_{\pa F}\Delta^m_{\pa F}\xi_{G,F}\,\Delta^m_{\pa F}R_3^{G,F}\,d\mathcal{H}^{n-1}, \qquad J_2:=\int_{\pa F}\Delta^m_{\pa F}H^\varphi_F\,\Delta^m_{\pa F}R_3^{G,F}\,d\mathcal{H}^{n-1},\\
	&J_3:=-\int_{\pa F}\mathcal{A}(\nu_F)\nabla_{\pa F}\Delta^m_{\pa F}u_{G,F}\cdot\rho\,d\mathcal{H}^{n-1}, \qquad J_4:=\int_{\pa F}r\,\Delta^m_{\pa F}\Big(\frac{u_{G,F}}{\psi^0(\nu_F)}\Big)\,d\mathcal{H}^{n-1},\\
	&J_5:=\int_{\pa F}\nabla_{\pa F}\Delta^{m-1}_{\pa F}\widetilde R_0^{G,F}\cdot\nabla_{\pa F}\Delta^m_{\pa F}\Big(\frac{u_{G,F}}{\psi^0(\nu_F)}\Big)\,d\mathcal{H}^{n-1}.
\end{split}
\]
Moreover, since $\frac{1}{\psi^0(\nu_F)}\geq c_\psi$, by~\eqref{ellipticity_phi} we have, with $\mu_1:=c_\psi J_\varphi$,
\begin{equation}\label{eq:iter_coerc}
	\int_{\pa F}\frac{1}{\psi^0(\nu_F)}\,\mathcal{A}(\nu_F)\nabla_{\pa F}\Delta^m_{\pa F}u_{G,F}\cdot\nabla_{\pa F}\Delta^m_{\pa F}u_{G,F}\,d\mathcal{H}^{n-1}\geq\mu_1\|\nabla_{\pa F}\Delta^m_{\pa F}u_{G,F}\|^2_{L^2(\pa F)} .
\end{equation}

	\smallskip
\noindent\textit{Step 3: Estimate of $J_1,\dots,J_5$.}

	\noindent\textit{Estimate of $J_1$.} By~\eqref{eq:iter_R3}, \eqref{eq:iter_v_xi} and Young's inequality,
\[
\begin{split}
	|J_1|&\leq\frac{1}{h}\,\|\Delta^m_{\pa F}\xi_{G,F}\|_{L^2(\pa F)}\,\|\Delta^m_{\pa F}R_3^{G,F}\|_{L^2(\pa F)}\leq C\|\Delta^m_{\pa F}\xi_{G,F}\|_{L^2(\pa F)}\big(\|\Delta^m_{\pa F}\xi_{G,F}\|_{L^2(\pa F)}+h\big)\\
	&\leq C\big(\|\Delta^m_{\pa F}\xi_{G,F}\|^2_{L^2(\pa F)}+h^2\big).
\end{split}
\]
\noindent\textit{Estimate of $J_2$.} By~\eqref{eq:iter_FE}, \eqref{eq:iter_R3}, \eqref{eq:iter_v_xi} and Young's inequality,
\[
|J_2|\leq C\|\Delta^m_{\pa F}R_3^{G,F}\|_{L^2(\pa F)}\leq Ch\big(\|\Delta^m_{\pa F}\xi_{G,F}\|_{L^2(\pa F)}+h\big)\leq C\big(\|\Delta^m_{\pa F}\xi_{G,F}\|^2_{L^2(\pa F)}+h^2\big).
\]
\noindent\textit{Estimate of $J_3$.} By~\eqref{eq:iter_rho} and Young's inequality,
\[
\begin{split}
	|J_3|&\leq C\,\|\nabla_{\pa F}\Delta^m_{\pa F}u_{G,F}\|_{L^2(\pa F)}\|\rho\|_{L^2(\pa F)}\leq C\,\|\nabla_{\pa F}\Delta^m_{\pa F}u_{G,F}\|_{L^2(\pa F)}\big(\|\Delta^m_{\pa F}\xi_{G,F}\|_{L^2(\pa F)}+h\big)\\
	&\leq\frac{\mu_1}{8}\|\nabla_{\pa F}\Delta^m_{\pa F}u_{G,F}\|^2_{L^2(\pa F)}+C\big(\|\Delta^m_{\pa F}\xi_{G,F}\|^2_{L^2(\pa F)}+h^2\big).
\end{split}
\]
	\noindent\textit{Estimate of $J_4$.} Arguing as in the proof of~\eqref{eq:upg_r1}, and using Step~1, \eqref{eq:iter_C1} and~\eqref{eq:iter_v_xi}, we get
\begin{equation}
	\begin{split}
	\|r\|_{L^2(\pa F)}&\leq C\big(\|u_{G,F}\|_{H^{2m+1}(\pa F)}+\|u_{G,F}\|_{C^1(\pa F)}\big) \\ &\leq C\big(\|\nabla_{\pa F}\Delta^m_{\pa F}u_{G,F}\|_{L^2(\pa F)}+\|\Delta^m_{\pa F}\xi_{G,F}\|_{L^2(\pa F)}+h\big).
\end{split}
\end{equation}
Hence, by~\eqref{eq:iter_xi1} and Young's inequality,
\[
\begin{split}
	|J_4|&\leq\|r\|_{L^2(\pa F)}\Big\|\Delta^m_{\pa F}\Big(\frac{u_{G,F}}{\psi^0(\nu_F)}\Big)\Big\|_{L^2(\pa F)}\\
	&\leq C\big(\|\nabla_{\pa F}\Delta^m_{\pa F}u_{G,F}\|_{L^2(\pa F)}+\|\Delta^m_{\pa F}\xi_{G,F}\|_{L^2(\pa F)}+h\big)\big(\|\Delta^m_{\pa F}\xi_{G,F}\|_{L^2(\pa F)}+h\big)\\
	&\leq\frac{\mu_1}{8}\|\nabla_{\pa F}\Delta^m_{\pa F}u_{G,F}\|^2_{L^2(\pa F)}+C\big(\|\Delta^m_{\pa F}\xi_{G,F}\|^2_{L^2(\pa F)}+h^2\big).
\end{split}
\]
	\noindent\textit{Estimate of $J_5$.} Arguing as in Step~3 of the proof of Lemma~\ref{lem:estimate_R3} and using~\eqref{eq:iter_C1} and~\eqref{eq:iter_v_xi}, we deduce
\[
\begin{split}
	\|\widetilde R_0^{G,F}\|_{H^{2m-1}(\pa F)}&\leq C\sqrt h\,\big(\|\nabla_{\pa F}\Delta^m_{\pa F}u_{G,F}\|_{L^2(\pa F)}+h\big)+C\big(\|\Delta^m_{\pa F}u_{G,F}\|_{L^2(\pa F)}+h+\|u_{G,F}\|_{C^1(\pa F)}\big)\\
	&\leq C\sqrt h\,\|\nabla_{\pa F}\Delta^m_{\pa F}u_{G,F}\|_{L^2(\pa F)}+C\big(\|\Delta^m_{\pa F}\xi_{G,F}\|_{L^2(\pa F)}+h\big).
\end{split}
\]
Moreover, by~\eqref{eq:iter_rho},
\[
\begin{split}
	\Big\|\nabla_{\pa F}\Delta^m_{\pa F}\Big(\frac{u_{G,F}}{\psi^0(\nu_F)}\Big)\Big\|_{L^2(\pa F)}&\leq C\,\|\nabla_{\pa F}\Delta^m_{\pa F}u_{G,F}\|_{L^2(\pa F)}+\|\rho\|_{L^2(\pa F)}\\
	&\leq C\big(\|\nabla_{\pa F}\Delta^m_{\pa F}u_{G,F}\|_{L^2(\pa F)}+\|\Delta^m_{\pa F}\xi_{G,F}\|_{L^2(\pa F)}+h\big).
\end{split}
\]
Combining this estimate with Young's inequality, we conclude that
\[
\begin{split}
	|J_5|&\leq C\|\widetilde R_0^{G,F}\|_{H^{2m-1}(\pa F)}\Big\|\nabla_{\pa F}\Delta^m_{\pa F}\Big(\frac{u_{G,F}}{\psi^0(\nu_F)}\Big)\Big\|_{L^2(\pa F)}\\
	&\leq C\big(\sqrt h\,\|\nabla_{\pa F}\Delta^m_{\pa F}u_{G,F}\|_{L^2(\pa F)}+\|\Delta^m_{\pa F}\xi_{G,F}\|_{L^2(\pa F)}+h\big)\\
	&\quad\times\big(\|\nabla_{\pa F}\Delta^m_{\pa F}u_{G,F}\|_{L^2(\pa F)}+\|\Delta^m_{\pa F}\xi_{G,F}\|_{L^2(\pa F)}+h\big)\\
	&\leq\Big(C\sqrt h+\frac{\mu_1}{8}\Big)\|\nabla_{\pa F}\Delta^m_{\pa F}u_{G,F}\|^2_{L^2(\pa F)}+C\big(\|\Delta^m_{\pa F}\xi_{G,F}\|^2_{L^2(\pa F)}+h^2\big).
\end{split}
\]

	\smallskip
\noindent\textit{Step 4: Conclusion.} Combining~\eqref{eq:iter_identity} with the estimates of Step~3, we get
\[
\begin{split}
	\frac{1}{h}\|\Delta^m_{\pa F}\xi_{G,F}\|^2_{L^2(\pa F)}&+\int_{\pa F}\frac{1}{\psi^0(\nu_F)}\,\mathcal{A}(\nu_F)\nabla_{\pa F}\Delta^m_{\pa F}u_{G,F}\cdot\nabla_{\pa F}\Delta^m_{\pa F}u_{G,F}\,d\mathcal{H}^{n-1}\\
	\leq&-\int_{\pa F}\Delta^m_{\pa F}H^\varphi_F\,\Delta^m_{\pa F}\xi_{G,F}\,d\mathcal{H}^{n-1}+\Big(\frac{3\mu_1}{8}+C\sqrt h\Big)\|\nabla_{\pa F}\Delta^m_{\pa F}u_{G,F}\|^2_{L^2(\pa F)}\\
	&+C\big(\|\Delta^m_{\pa F}\xi_{G,F}\|^2_{L^2(\pa F)}+h^2\big).
\end{split}
\]
Choosing $h_6\in(0,h_5]$, depending only on $n$, $\varphi$, $\psi$, $R_0$, $r_0$ and $K_0$, small enough, we deduce~\eqref{eq:iter_coercive} from this estimate and~\eqref{eq:iter_coerc}, since $\frac{3\mu_1}{8}+C\sqrt h\leq\frac{\mu_1}{2}$ for $h\leq h_6$.
\end{proof}
 We are now in a position to establish the main result of this section.
\begin{lemma}[Iteration]\label{lem:iteration}
	Let $E$, $F$ and $G$ be as at the beginning of the section, let $\xi_{G,F}$ be defined in~\eqref{eq:iter_xi}, and set
	\begin{equation}\label{eq:iter_xi_FE}
		U_{F,E}(x):=x+u_{F,E}(x)\nu_E(x) \quad \text{for } x\in\pa E, \qquad \xi_{F,E}:=d^\psi_E\circ U_{F,E}=\frac{u_{F,E}}{\psi^0(\nu_E)}+R_3 \qquad \text{on } \pa E,
	\end{equation}
	where $R_3$ is defined in~\eqref{un_resto_da_stimare} with $u=u_{F,E}$. Then there exist constants $M>0$ and $h_7\in(0,h_6]$, depending only on $n$, $\varphi$, $\psi$, $R_0$, $r_0$ and $K_0$, such that, for every $h\leq h_7$,
	\begin{equation}\label{eq:iteration}
		\begin{split}
			\|\Delta^m_{\pa F}\xi_{G,F}\|^2_{L^2(\pa F)}&+h\int_{\pa F}\frac{1}{\psi^0(\nu_F)}\,\mathcal{A}(\nu_F)\nabla_{\pa F}\Delta^m_{\pa F}u_{G,F}\cdot\nabla_{\pa F}\Delta^m_{\pa F}u_{G,F}\,d\mathcal{H}^{n-1}\\
			&\leq(1+Mh)\|\Delta^m_{\pa E}\xi_{F,E}\|^2_{L^2(\pa E)}+Mh^3 .
		\end{split}
	\end{equation}
\end{lemma}
\begin{proof}
	Throughout the proof, $C$ denotes a positive constant depending only on $n$, $\varphi$, $\psi$, $R_0$, $r_0$ and $K_0$, whose value may change from line to line. We denote by $g_{\pa E}$ the metric of $\pa E$.
	We divide the proof into four steps.
	
	\smallskip
	\noindent\textit{Step 1.} We start by observing that, by~\eqref{eq:geometric-curv-bound}, \eqref{eq:iter_upg_FE}, \eqref{eq:iter_FE}, \eqref{eq:upg_uB} and the Sobolev embedding, we have
		\begin{equation}\label{eq:it_u}
			\begin{split}
		&\|u_{F,E}\|_{L^\infty(\pa E)}+\|u_{F,E}\|_{C^1(\pa E)}+\|u_{F,E}\|_{H^{2m}(\pa E)}+\|u_{F,E}B_E\|_{H^{2m}(\pa E)}\leq Ch ,\\
		& \|B_E\|_{C^1(\pa E)}+\|B_E\|_{H^{2m}(\pa E)}\leq C.
	\end{split}
	\end{equation}
Moreover, by~\eqref{eq:georeg_w}, applied with $L_0=\sqrt{C_1}$, we have
\begin{equation}\label{eq:it_w}
	\|\xi_{F,E}\|_{H^{2m}(\pa E)}=\|d^\psi_E\circ U_{F,E}\|_{H^{2m}(\pa E)}\leq Ch .
\end{equation}
Since $h\leq h_4$, we may apply Lemma~\ref{lem:transfer_sobolev_norms} to $E$ and $F$ (see Step~4 of the proof of Lemma~\ref{lem:geometric_regularity_F}). In particular, $U_{F,E}:\pa E\to\pa F$ is a $C^{2m+2}$-diffeomorphism. Moreover, with the notation of the proof of Lemma~\ref{lem:transfer_sobolev_norms}, the metric $\hat g:=U_{F,E}^*g_{\pa F}$ on $\pa E$ satisfies $\hat g=g_{\pa E}+S$, with $S$ given by~\eqref{eq:transfer_metric_frame}. Finally, the difference $D:=\widehat\nabla-\overline\nabla_{\pa E}$ between the Levi-Civita connections of $\hat g$ and $g_{\pa E}$ can be written as
\begin{equation}\label{04_12_2026_form1}
	D=M_1(V)\star\overline\nabla_{\pa E} V_1+M_2(V)\star\overline\nabla_{\pa E} V_2, \qquad V=(V_1,V_2):=(u_{F,E}B_E,\overline\nabla_{\pa E} u_{F,E}),
\end{equation}
where $M_1$ and $M_2$ are smooth functions whose values are tensors built from $g_{\pa E}$ only. By~\eqref{eq:it_u} we have
\begin{equation}\label{eq:it_SV}
	\begin{split}
		&\|S\|_{L^\infty(\pa E)}+\|V\|_{L^\infty(\pa E)}\leq C\big(\|u_{F,E}\|_{L^\infty(\pa E)}+\|u_{F,E}\|_{C^1(\pa E)}^2+\|u_{F,E}\|_{C^1(\pa E)}\big)\leq Ch,\\
		&\|V\|_{H^{2m-1}(\pa E)}\leq Ch .
	\end{split}
\end{equation}
	\smallskip
\noindent\textit{Step 2: Comparison of $\Delta^m_{\pa F}$ and $\Delta^m_{\pa E}$.} In this step we prove the following claim: for every $f\in C^{2m}(\pa E)$,
\begin{equation}\label{eq:it_transport}
	\big\|\Delta^m_{\pa F}(f\circ U_{F,E}^{-1})\big\|_{L^2(\pa F)}\leq(1+Ch)\|\Delta^m_{\pa E}f\|_{L^2(\pa E)}+Ch\|f\|_{H^{2m}(\pa E)} .
\end{equation}
	Denote by $\Delta_{\hat g}$ the Laplace--Beltrami operator of $(\pa E,\hat g)$ and by $\widehat\nabla$ its Levi-Civita connection. Since $U_{F,E}:(\pa E,\hat g)\to(\pa F,g_{\pa F})$ is an isometry, and both the Levi-Civita connection and the Laplace--Beltrami operator are invariant under isometries (see, e.g., \cite[Proposition~5.13]{LeeBook2018} and the coordinate expression of the Laplacian in~\cite[Chapter~2]{LeeBook2018}), we have $\big(\Delta^m_{\pa F}(f\circ U_{F,E}^{-1})\big)\circ U_{F,E}=\Delta^m_{\hat g}f$. Therefore, using that $d{\rm vol}_{\hat g}=\sqrt{\det(I+S)}\,d{\rm vol}_{g_{\pa E}}$ together with~\eqref{eq:it_SV}, we get
	\[
	\big\|\Delta^m_{\pa F}(f\circ U_{F,E}^{-1})\big\|^2_{L^2(\pa F)}=\int_{\pa E}|\Delta^m_{\hat g}f|^2\,d{\rm vol}_{\hat g}\leq(1+Ch)\|\Delta^m_{\hat g}f\|^2_{L^2(\pa E)} .
	\]
	Recall that, since $\widehat\nabla\hat g^{-1}=0$ and $\overline\nabla_{\pa E}g_{\pa E}^{-1}=0$, the functions $\Delta^m_{\hat g}f$ and $\Delta^m_{\pa E}f$ are obtained by contracting $m$ pairs of indices of $\widehat\nabla^{2m}f$ and $\overline\nabla_{\pa E}^{2m}f$ by means of $\hat g^{-1}$ and $g_{\pa E}^{-1}$, respectively. Hence, writing $\hat g^{-1}=(I+S)^{-1}$ in a local orthonormal frame of $g_{\pa E}$ and using~\eqref{eq:it_SV}, we get, pointwise on $\pa E$,
	\[
	\big|\Delta^m_{\hat g}f-\Delta^m_{\pa E}f\big|\leq C|S|\,\big|\widehat\nabla^{2m}f\big|+C\big|\widehat\nabla^{2m}f-\overline\nabla_{\pa E}^{2m}f\big|\leq Ch\big|\overline\nabla_{\pa E}^{2m}f\big|+C\big|\widehat\nabla^{2m}f-\overline\nabla_{\pa E}^{2m}f\big| .
	\]
		By~\eqref{eq:transfer_conn}, $\widehat\nabla^{2m}f-\overline\nabla_{\pa E}^{2m}f=\sum_{j=1}^{2m-1}\mathcal{T}_{2m-j}\star\overline\nabla_{\pa E}^jf$, where $\mathcal{T}_i$ is a finite sum of tensor fields of the form $\overline\nabla_{\pa E}^{c_1}D\star\cdots\star\overline\nabla_{\pa E}^{c_r}D$, with $r\geq1$ and $\sum_{s=1}^r(c_s+1)=i$. Using~\eqref{04_12_2026_form1} and the chain rule, we see that every term of $\mathcal{T}_{2m-j}\star\overline\nabla_{\pa E}^jf$ is of the form
		\[
		(\pa^\beta M)(V)\star\overline\nabla_{\pa E}^{\gamma_1}V_{i_1}\star\cdots\star\overline\nabla_{\pa E}^{\gamma_p}V_{i_p}\star\overline\nabla_{\pa E}^{j-1}\big(\overline\nabla_{\pa E} f\big), \qquad p\geq1,\quad \gamma_s\geq1,\quad \sum_{s=1}^p\gamma_s=2m-j,
		\]
		where $(\pa^\beta M)(V)$ denotes a product of derivatives of $M_1$ and $M_2$ evaluated at $V$, which is bounded by a constant $C$. The total number of derivatives falling on the factors $V_{i_1},\dots,V_{i_p}$ and $\overline\nabla_{\pa E} f$ is $2m-1$. Therefore, by Lemma~\ref{lem:Leibniz} with $k=2m-1$, by~\eqref{eq:it_SV} and by the Sobolev embedding, we obtain
		\[
		\begin{split}
			\big\|\widehat\nabla^{2m}f-\overline\nabla_{\pa E}^{2m}f\big\|_{L^2(\pa E)}&\leq C\Big(\|V\|_{L^\infty(\pa E)}^p\|\overline\nabla_{\pa E} f\|_{H^{2m-1}(\pa E)}+\|V\|_{L^\infty(\pa E)}^{p-1}\|V\|_{H^{2m-1}(\pa E)}\|\overline\nabla_{\pa E} f\|_{L^\infty(\pa E)}\Big)\\
			&\leq Ch\|f\|_{H^{2m}(\pa E)} .
		\end{split}
		\]
		Combining the last three estimates, we get $\|\Delta^m_{\hat g}f\|_{L^2(\pa E)}\leq\|\Delta^m_{\pa E}f\|_{L^2(\pa E)}+Ch\|f\|_{H^{2m}(\pa E)}$, and~\eqref{eq:it_transport} follows. 
		
		\smallskip
		\noindent\textit{Step 3: Estimate of the right-hand side of~\eqref{eq:iter_coercive}.} By~\eqref{eq:georeg_EL} and~\eqref{eq:iter_xi_FE}, and since $m\geq1$, we deduce that
		\[
		\Delta^m_{\pa F}H^\varphi_F=-\frac{1}{h}\,\Delta^m_{\pa F}\big(\xi_{F,E}\circ U_{F,E}^{-1}\big) \qquad \text{on } \pa F .
		\] 
		Therefore, by the Cauchy--Schwarz and Young inequalities, by~\eqref{eq:it_transport} with $f=\xi_{F,E}$, and by~\eqref{eq:it_w}, we get
		\[
		\begin{split}
			-\int_{\pa F}\Delta^m_{\pa F}H^\varphi_F\,\Delta^m_{\pa F}\xi_{G,F}\,d\mathcal{H}^{n-1}&=\frac{1}{h}\int_{\pa F}\Delta^m_{\pa F}\big(\xi_{F,E}\circ U_{F,E}^{-1}\big)\,\Delta^m_{\pa F}\xi_{G,F}\,d\mathcal{H}^{n-1}\\
			&\leq\frac{1}{2h}\big\|\Delta^m_{\pa F}(\xi_{F,E}\circ U_{F,E}^{-1})\big\|^2_{L^2(\pa F)}+\frac{1}{2h}\|\Delta^m_{\pa F}\xi_{G,F}\|^2_{L^2(\pa F)}\\
			&\leq\frac{1+Ch}{2h}\|\Delta^m_{\pa E}\xi_{F,E}\|^2_{L^2(\pa E)}+\frac{1}{2h}\|\Delta^m_{\pa F}\xi_{G,F}\|^2_{L^2(\pa F)}+Ch^2 .
		\end{split}
		\]
			\smallskip
		\noindent\textit{Step 4: Conclusion.} Combining Lemma~\ref{lem:iter_coercive} with Step~3, we obtain, for $h\leq h_6$,
		\[
		\begin{split}
			\Big(\frac{1}{2h}-C\Big)\|\Delta^m_{\pa F}\xi_{G,F}\|^2_{L^2(\pa F)}&+\frac12\int_{\pa F}\frac{1}{\psi^0(\nu_F)}\,\mathcal{A}(\nu_F)\nabla_{\pa F}\Delta^m_{\pa F}u_{G,F}\cdot\nabla_{\pa F}\Delta^m_{\pa F}u_{G,F}\,d\mathcal{H}^{n-1}\\
			&\leq\frac{1+Ch}{2h}\|\Delta^m_{\pa E}\xi_{F,E}\|^2_{L^2(\pa E)}+Ch^2 .
		\end{split}
		\]
		Multiplying this inequality by $2h$ and choosing $h_7\in(0,h_6]$ small enough, depending only on $n$, $\varphi$, $\psi$, $R_0$, $r_0$ and $K_0$, we easily deduce~\eqref{eq:iteration}.
\end{proof}
\section{Proof of the main theorems}\label{sec:proof_main}

This section is devoted to the statement and the proof of the main results of the paper. We follow the strategy developed in \cite[Theorems~1.1 and~1.2]{CFJKsd}, \cite[Theorems~6.2, 6.4 and~7.1]{Kub2026}. We first state a lemma which allows us to compare the sets of the scheme with the initial set, in order to prevent the radius of the uniform ball condition from decreasing at every step of the scheme. Since its proof is analogous to that of~\cite[Lemma~5.2]{CFJKsd}, with Lemma~\ref{lem:omega-mini} in place of~\cite[Lemma~2.8]{CFJKsd}, we omit it.
\begin{lemma}
	\label{lem:keep-UBC}
	Let $E_0 \subset \R^n$ be a $C^{2m+3}$-regular set satisfying~\eqref{diogene_e_la_scuola_cinica}, with $m=\lceil\frac{n+3}{4}\rceil$, and let $F \subset \R^n$ be a $C^{2m+3}$-regular set which is a $(\Lambda,\rho_0)$-minimizer of the anisotropic perimeter in the sense of Definition~\ref{def:lambda-mini}, for some $\Lambda>0$ and $\rho_0 \in (0,+\infty]$. Assume that
	\[
	\|B_F\|_{L^\infty(\pa F)} \leq K \qquad \text{and} \qquad \|H_F\|_{H^{2m}(\pa F)} \leq K
	\]
	for some $K>0$. Then there exists $\delta_1>0$, depending only on $n$, $\varphi$, $R_0$, $r_0$, $K_0$, $\Lambda$, $\rho_0$ and $K$, such that, if $F \Delta E_0 \subset \mathcal{I}_{\delta_1}(\pa E_0)$, then $F$ satisfies the \textsc{UBC} with radius $\frac{r_0}{2}$.
\end{lemma}
Before proving the main theorems, we fix some notation for sets whose boundary is a normal graph over $\pa E_0$. Throughout the rest of this section, $m:=\lceil\frac{n+3}{4}\rceil$ and $E_0\subset\R^n$ is a bounded $C^{2m+3}$-regular set such that $|E_0|=1$, $E_0\subset B_{R_0}$ and $E_0$ satisfies the \textsc{UBC} with radius $r_0$, for some $r_0,R_0>0$, and we set $K_0:=\max\{1,\|H_{E_0}\|_{H^{2m}(\pa E_0)}\}$; in particular, $|\kappa_i| \leq \frac{1}{r_0}$ on $\pa E_0$ for $i=1,\dots,n-1$. For $f \in C^2(\pa E_0)$ with $\|f\|_{L^\infty(\pa E_0)} \leq \frac{r_0}{4}$ we set
\[
\Phi_f(x):= x+f(x)\nu_{E_0}(x) \qquad \text{for } x \in \pa E_0,
\]
and we denote by $E_f$ the bounded set such that $\pa E_f=\Phi_f(\pa E_0)$ and $E_f \Delta E_0 \subset {\rm cl}\big(\mathcal{I}_{r_0/4}(\pa E_0)\big)$, so that $\pa E_f$ is a normal graph over $\pa E_0$ with height function $f$. Moreover, we set
\begin{equation}\label{eq:st_N}
	N_f(x):= \nu_{E_0}(x)-\big(I+f(x)B_{E_0}(x)\big)^{-1}\nabla_{\pa E_0}f(x) \qquad \text{for } x \in \pa E_0.
\end{equation}
\begin{remark}\label{rem:st_graphs}{\rm
		Let $f$ be as above. We collect some elementary facts that will be used in the proofs of the main theorems.
		\begin{itemize}
			\item[(i)] For $x\in\pa E_0$ and $\tau \in T_x\pa E_0$ we have $\nabla_{\pa E_0}\Phi_f(x)\,\tau=\big(I+f(x)B_{E_0}(x)\big)\tau+\big(\nabla_{\pa E_0}f(x)\cdot\tau\big)\,\nu_{E_0}(x)$. Since $I+fB_{E_0}$ is symmetric, we get $N_f\cdot\nabla_{\pa E_0}\Phi_f\,\tau=0$; moreover, $N_f\cdot\nu_{E_0}=1$. Hence
			\begin{equation}\label{eq:st_normal}
				\nu_{E_f}\circ\Phi_f=\frac{N_f}{|N_f|}, \qquad \nu_{E_0}\cdot\big(\nu_{E_f}\circ\Phi_f\big)=\frac{1}{|N_f|}, \qquad |N_f|^2=1+\big|\big(I+fB_{E_0}\big)^{-1}\nabla_{\pa E_0}f\big|^2 .
			\end{equation}
			\item[(ii)] By~\eqref{26082026Jaco} and~\eqref{eq:st_normal}, the tangential Jacobian of $\Phi_f$ is
			\begin{equation}\label{eq:st_Jacobian}
				J_{\pa E_0}\Phi_f=\det\big(I+fB_{E_0}\big)\,|N_f| , \qquad \text{where} \quad \det\big(I+fB_{E_0}\big)=\prod_{i=1}^{n-1}(1+f\kappa_i) .
			\end{equation}
			\item[(iii)] Since the map $(x,\tau)\mapsto x+\tau\nu_{E_0}(x)$ is a diffeomorphism from $\pa E_0\times(-r_0,r_0)$ onto $\mathcal{I}_{r_0}(\pa E_0)$, with Jacobian $\det\big(I+\tau B_{E_0}(x)\big)$, we have
			\begin{equation}\label{eq:st_volume}
				|E_f|=|E_0|+\int_{\pa E_0}\int_0^{f(x)}\det\big(I+\tau B_{E_0}(x)\big)\,d\tau\,d\mathcal{H}^{n-1}(x).
			\end{equation}
			\item[(iv)] By Lemma~\ref{lem:expand-mean-curv}, we may write
			\begin{equation}\label{eq:st_curv_operator}
				H^\varphi_{E_f}\circ\Phi_f=-\big\la \mathbf{A}(\cdot,f,\overline\nabla f),\overline\nabla^2 f\big\ra+\mathbf{b}(\cdot,f,\overline\nabla f) \qquad \text{on } \pa E_0,
			\end{equation}
			where, for $x\in\pa E_0$, $s \in [-\frac{r_0}{4},\frac{r_0}{4}]$ and $p\in T_x\pa E_0$,
			\[
			\begin{split}
				&\mathbf{A}(x,s,p):=\nabla^2\varphi\big(\nu_{E_0}(x)\big)-A_1\big(sB_{E_0}(x),p,\nu_{E_0}(x)\big),\\
				&\mathbf{b}(x,s,p):=H^\varphi_{E_0}(x)+\big\la A_2\big(sB_{E_0}(x),p,\nu_{E_0}(x)\big),p\otimes B_{E_0}(x)+s\,\overline\nabla B_{E_0}(x)\big\ra+a_0\big(s,p,B_{E_0}(x),\nu_{E_0}(x)\big),
			\end{split}
			\]
			and $A_1$, $A_2$ and $a_0$ are given by Lemma~\ref{lem:expand-mean-curv}. Since $\pa E_0$ is $C^{2m+3}$-regular, $\mathbf{A}$ and $\mathbf{b}$ are smooth with respect to $(s,p)$ and of class $C^1$ with respect to $x$, with bounds depending only on $n$, $\varphi$ and $E_0$, uniformly for $(s,p)$ in compact sets. Moreover, since $A_1(0,0,\cdot)=0$ and $\nabla^2\varphi(\nu_{E_0})\tau\cdot\tau\geq J_\varphi|\tau|^2$ for $\tau\in T_x\pa E_0$ by~\eqref{ellipticity_phi}, there exists $\varepsilon_1=\varepsilon_1(n,\varphi,r_0)\in(0,1]$ such that, whenever $\|f\|_{C^1(\pa E_0)}\leq\varepsilon_1$,
			\begin{equation}\label{eq:st_elliptic}
				\mathbf{A}\big(x,f(x),\overline\nabla f(x)\big)\tau\cdot\tau\geq\frac{J_\varphi}{2}|\tau|^2 \qquad \text{for every } x\in\pa E_0 \text{ and } \tau\in T_x\pa E_0 .
			\end{equation}
			\item[(v)] By the area formula, the quantity $\overline{H}{}^\varphi_{E_f}$ defined in~\eqref{eq:main} can be written as
			\begin{equation}\label{eq:st_Hbar}
				\overline{H}{}^\varphi_{E_f}=\frac{\int_{\pa E_0}\psi^0(N_f)\det\big(I+fB_{E_0}\big)\,\big(H^\varphi_{E_f}\circ\Phi_f\big)\,d\mathcal{H}^{n-1}}{\int_{\pa E_0}\psi^0(N_f)\det\big(I+fB_{E_0}\big)\,d\mathcal{H}^{n-1}} ,
			\end{equation}
				since $\psi^0(N_f)\det(I+fB_{E_0})=\psi^0\big(\nu_{E_f}\circ\Phi_f\big)\,J_{\pa E_0}\Phi_f$ by~\eqref{eq:st_normal}, \eqref{eq:st_Jacobian} and the $1$-homogeneity of $\psi^0$. Moreover, by~\eqref{26_11_26_prima_pranzo} we have $\frac{1}{C_\psi}|\eta|\leq\psi^0(\eta)\leq\frac{1}{c_\psi}|\eta|$ for every $\eta\in\R^n$, and $|f\kappa_i|\leq\frac14$ for $i=1,\dots,n-1$; since $|N_f|\geq1$, we deduce that
				\begin{equation}\label{eq:st_bounds}
					\psi^0(N_f)\geq\frac{1}{C_\psi} \qquad \text{and} \qquad \det\big(I+fB_{E_0}\big)\geq\Big(\frac34\Big)^{n-1}.
				\end{equation}
				If in addition $\|f\|_{C^1(\pa E_0)}\leq\varepsilon_1$, then $|N_f|\leq2$ by~\eqref{eq:st_normal}, and hence $\psi^0(N_f)\leq\frac{2}{c_\psi}$.
		\end{itemize}
		\fr}
\end{remark}
Let $\sigma>0$ and let $(F_t)_{t\in[0,\sigma]}$ be a family of sets such that $F_t=E_{v(\cdot,t)}$ for every $t\in[0,\sigma]$, for a function $v:\pa E_0\times[0,\sigma]\to\R$ such that $v(\cdot,t)$ is as above. If $t\mapsto v(x,t)$ is differentiable at $t$, the normal velocity of the family at the point $\Phi_{v(\cdot,t)}(x)\in\pa F_t$ is, by~\eqref{eq:st_normal},
\[
V_t\big(\Phi_{v(\cdot,t)}(x)\big):=\pa_t v(x,t)\,\nu_{E_0}(x)\cdot\nu_{F_t}\big(\Phi_{v(\cdot,t)}(x)\big)=\frac{\pa_t v(x,t)}{|N_{v(\cdot,t)}(x)|}.
\]
Therefore, by Remark~\ref{rem:st_graphs}(i) and~(v) and the $1$-homogeneity of $\psi^0$, the sets $F_t$ satisfy~\eqref{eq:main} at time $t$ if and only if
\begin{equation}\label{eq:st_PDE}
	\pa_t v=\psi^0(N_v)\big(\overline{H}{}^\varphi_{E_v}-H^\varphi_{E_v}\circ\Phi_v\big) \qquad \text{on } \pa E_0, \quad \text{where } v=v(\cdot,t).
\end{equation}
\begin{definition}[Strong solution]\label{def:st_strong_solution}
	Let $\sigma>0$. We say that a family of sets $(F_t)_{t\in[0,\sigma]}$ is a \emph{strong solution of~\eqref{eq:main} in $[0,\sigma]$ with initial datum $E_0$} if $F_t=E_{v(\cdot,t)}$ for every $t\in[0,\sigma]$, where the function $v:\pa E_0\times[0,\sigma]\to\R$ satisfies:
	\begin{itemize}
		\item[(a)] $v(\cdot,0)=0$, $\sup_{t\in[0,\sigma]}\|v(\cdot,t)\|_{L^\infty(\pa E_0)}\leq\frac{r_0}{4}$ and $\sup_{t\in[0,\sigma]}\|v(\cdot,t)\|_{C^2(\pa E_0)}<+\infty$;
		\item[(b)] $v\in W^{1,\infty}\big(0,\sigma;L^2(\pa E_0)\big)$ and~\eqref{eq:st_PDE} holds in $L^2(\pa E_0)$ for a.e.\ $t\in(0,\sigma)$.
	\end{itemize}
\end{definition}
We recall the definition of a classical solution of~\eqref{eq:main}; see, for instance, \cite{MantegazzaBook2011} for the mean curvature flow and \cite{JN,KLMP2025,KimKwon2025} for its volume-preserving and anisotropic versions.
\begin{definition}[Classical solution]\label{def:classical_solution}
	Let $E_0$ be as above and let $T^*\in(0,+\infty]$. We say that a family of bounded sets $(E(t))_{t\in[0,T^*)}$ is a \emph{classical solution of~\eqref{eq:main} in $[0,T^*)$ with initial datum $E_0$} if $E(0)=E_0$ and, for every $T\in(0,T^*)$, there exists a map $X:\pa E_0\times[0,T]\to\R^n$ such that:
	\begin{itemize}
		\item[(a)] for every $t\in[0,T]$, the map $X(\cdot,t)$ is an embedding of $\pa E_0$ into $\R^n$ and $\pa E(t)=X(\pa E_0,t)$;
		\item[(b)] $X\in C^0\big([0,T];C^{2m+3}(\pa E_0;\R^n)\big)\cap C^1\big([0,T];C^0(\pa E_0;\R^n)\big)$;
		\item[(c)] for every $x\in\pa E_0$ and $t\in[0,T]$, setting $y:=X(x,t)$, we have
		\[
		\pa_tX(x,t)\cdot\nu_{E(t)}(y)=\psi^0\big(\nu_{E(t)}(y)\big)\Big(\overline{H}{}^\varphi_{E(t)}-H^\varphi_{E(t)}(y)\Big).
		\]
	\end{itemize}
\end{definition}
We are now in a position to state and prove the first main result of the paper, namely the short-time existence and regularity of the discrete flat flows and of the strong solution of~\eqref{eq:main}.
\begin{theorem}[Short-time existence and regularity]
	\label{thm:short_time}
	Let $m:= \lceil \frac{n+3}{4} \rceil$ and let $E_0 \subset \R^n$ be a bounded $C^{2m+3}$-regular set such that $|E_0|=1$. Let $r_0,R_0>0$ be such that $E_0 \subset B_{R_0}$ and $E_0$ satisfies the \textsc{UBC} with radius $r_0$, and set $K_0:=\max\{1,\|H_{E_0}\|_{H^{2m}(\pa E_0)}\}$. Then there exist $\sigma_0>0$, $h_0>0$ and $C_0>0$, depending only on $n$, $\varphi$, $\psi$, $r_0$, $R_0$ and $K_0$, with the following property. Let $h \leq h_0$ and let $(E^h_t)_{t \geq 0}$ be a discrete flat flow with initial datum $E_0$ and time step $h$. Then, for every $t \in [0,\sigma_0]$, the set $E^h_t$ is $C^{2m+2}$-regular, $|E^h_t|=1$ and $\pa E^h_t$ is a normal graph over $\pa E_0$, that is,
	\[
	\pa E^h_t = \{ x + u^h(x,t)\, \nu_{E_0}(x) : \, x \in \pa E_0\},
	\]
	where the height functions $u^h(\cdot,t)$ satisfy
	\[
	\|u^h(\cdot,t)\|_{C^{2,\beta}(\pa E_0)}+\|H_{E^h_t}\|_{H^{2m}(\pa E^h_t)} \leq C_0(\beta) \qquad \text{and} \qquad \|u^h(\cdot,t)-u^h(\cdot,s)\|_{L^\infty(\pa E_0)} \leq C_0\big(|t-s|+h\big)
	\]
	for all $s,t \in [0,\sigma_0]$ and $\beta\in(0,1)$, where $C_0(\beta)$ depends also on $\beta$. Moreover, $\|u^h(\cdot,t)\|_{H^{2m+2}(\pa E_0)}\leq C_0'$ for all $t\in[0,\sigma_0]$, where the constant $C_0'$ depends also on $E_0$. Moreover, as $h \to 0$, the functions $u^h$ converge in $L^\infty\big(0,\sigma_0; C^{2,\alpha}(\pa E_0)\big)$, for every $\alpha \in (0,1)$, to a function $u$ such that the family $(E_t)_{t \in [0,\sigma_0]}$ defined by
	\[
	\pa E_t = \{ x + u(x,t)\, \nu_{E_0}(x) : \, x \in \pa E_0\}
	\]
	is the unique strong solution of~\eqref{eq:main} in $[0,\sigma_0]$ with initial datum $E_0$.
\end{theorem}
\begin{proof}[Proof of Theorem~\ref{thm:short_time}]
Throughout the proof, unless otherwise stated, $C$ denotes a positive constant depending only on $n$, $\varphi$, $\psi$, $r_0$, $R_0$ and $K_0$, whose value may change from line to line; the same dependence holds, unless otherwise stated, for all the constants introduced below. Given $h>0$, we consider a discrete flat flow $(E^h_t)_{t\geq0}$ with initial datum $E_0$ and time step $h$, see Definition~\ref{12092023def1}, and we write $E_k:=E^h_{kh}$ for $k\in\N$, so that $E_k\in\arg\min\{\mathcal{F}_h(F,E_{k-1}): F\subset\R^n \text{ Borel}\}$ for every $k\geq1$. Whenever $\pa E_k$ is a normal graph over $\pa E_{k-1}$, we denote by $u_k:=u_{E_k,E_{k-1}}$ its height function, we set $U_k(x):=x+u_k(x)\nu_{E_{k-1}}(x)$ for $x\in\pa E_{k-1}$ and, according to~\eqref{eq:iter_xi_FE},
\begin{equation}\label{05_12_26_form1}
\xi_k:=\xi_{E_k,E_{k-1}}=d^\psi_{E_{k-1}}\circ U_k \quad \text{on } \pa E_{k-1}, \qquad a_k:=\|\Delta^m_{\pa E_{k-1}}\xi_k\|^2_{L^2(\pa E_{k-1})}.
\end{equation}
Finally, we denote by $\lambda_k$ the Lagrange multiplier appearing in the Euler--Lagrange equation~\eqref{eq:Euler_Lagrange_F} satisfied by $E_k$, that is, $H^\varphi_{E_k}+\frac1h d^\psi_{E_{k-1}}=\lambda_k$ on $\pa E_k$. We divide the proof into seven steps.
	
\smallskip
\noindent\textit{Step 1: First step of the scheme and choice of the constants}.

	\noindent\textit{Claim 1.} There exist constants $\widetilde{L}\geq1$ and $\widetilde{h}>0$ such that, for every $h\leq \widetilde{h}$, $\pa E_1$ is a normal graph over $\pa E_0$ and
\begin{equation}\label{eq:st_a1}
a_1:=\|\Delta^m_{\pa E_0}\xi_1\|^2_{L^2(\pa E_0)}\leq \widetilde{L}^2h^2 .
\end{equation}

Since $E_0$ is a $C^{2m+3}$-regular set satisfying~\eqref{diogene_e_la_scuola_cinica} with $K_0\geq1$, we may take $\widetilde{h}$ equal to the constant $h_4$ given by Lemma~\ref{lem:geometric_regularity_F} with the constants $R_0$, $r_0$ and $K_0$. Then, by Proposition~\ref{lem:upgrade_regularity_u}, $\pa E_1$ is a normal graph over $\pa E_0$. Moreover, estimate~\eqref{eq:it_w} holds with $E=E_0$ and $F=E_1$, since its proof (Step~1 of the proof of Lemma~\ref{lem:iteration}) only uses that $E$ is a $C^{2m+3}$-regular set satisfying~\eqref{diogene_e_la_scuola_cinica} with $K_0\geq1$, that $h\leq h_4$ and that $F$ is a minimizer of~\eqref{cosa_c'e'}. Hence $\|\xi_1\|_{H^{2m}(\pa E_0)}\leq Ch$, and~\eqref{eq:st_a1} follows. We stress that $\widetilde{L}$ and $\widetilde{h}$ depend only on $n$, $\varphi$, $\psi$, $r_0$, $R_0$ and $K_0$, and in particular not on the constant $K$ chosen below.

Let $C_2$ and $\widehat{L}$ be the constants given by Lemmas~\ref{lem:geometric_regularity_F} and~\ref{lem:geometric_regularity_xi}, respectively, with $2R_0$ and $\frac{r_0}{2}$ in place of $R_0$ and $r_0$, and set $C_2':=C_2\big(1+\widehat{L}\big)$; note that $C_2'$ depends only on $n$, $\varphi$, $\psi$, $r_0$ and $R_0$. Since $1-\frac{1}{2m}<1$, we may fix a constant $K\geq K_0$, depending only on $n$, $\varphi$, $\psi$, $r_0$, $R_0$ and $K_0$, such that
\begin{equation}\label{eq:st_K}
	C_2'\big(1+L_1+K^{1-\frac{1}{2m}}\big)\leq K ,
\end{equation}
where $L_1:=\sqrt e\,(\widetilde{L}+1)$.

We say that a set $E\subset\R^n$ is \emph{admissible} if it is $C^{2m+3}$-regular and satisfies~\eqref{diogene_e_la_scuola_cinica} with $2R_0$, $\frac{r_0}{2}$ and $K$ in place of $R_0$, $r_0$ and $K_0$, that is, $E\subset B_{2R_0}$, $|E|=1$, $E$ satisfies the \textsc{UBC} with radius $\frac{r_0}{2}$ and $\|H_E\|_{H^{2m}(\pa E)}\leq K$. Since $K\geq K_0$, the set $E_0$ is admissible.

Let $\Lambda_1$ and $C$ be the constants given by Lemmas~\ref{lemma:F_Lambda_min} and~\ref{lemma:vicinanza_h}, respectively, both with $\frac{r_0}{2}$ and $2R_0$ in place of $r_0$ and $R_0$, set $\widehat{C}:=\frac{2C}{r_0}$ and $\widetilde{C}:=4\widehat{C}$, let $M\geq1$ be given by Lemma~\ref{lem:iteration} with $2R_0$, $\frac{r_0}{2}$ and $K$ in place of $R_0$, $r_0$ and $K_0$, and let $c_0=c_0(n,\psi)$ be the constant introduced in the proof of Proposition~\ref{prop:regularity_F}. We fix
\begin{equation}\label{eq:st_eps}
	\varepsilon:=\min\Big\{\varepsilon_1,\frac{r_0}{32},\frac{r_0}{16C_n}\Big\},
\end{equation}
where $\varepsilon_1$ is given by Remark~\ref{rem:st_graphs}(iv) and $C_n=C(n)\geq1$ is such that $|\nu_G(z)-\nu_G(z')|\leq\frac{C_n}{r_0}|z-z'|$ for all $z,z'\in\pa G$ with $|z-z'|\leq\frac{r_0}{8}$, for every set $G$ satisfying the \textsc{UBC} with radius $\frac{r_0}{2}$. We set $\delta:=\min\{\delta_0,\delta_1,R_0\}$, where $\delta_0=\delta_0(\varepsilon)$ is given by Lemma~\ref{lem:omega-mini} with $E=E_0$, $\Lambda=\Lambda_1$, $\rho_0=+\infty$ and $\gamma=\frac14$, and $\delta_1$ is given by Lemma~\ref{lem:keep-UBC} with $\Lambda=\Lambda_1$, $\rho_0=+\infty$ and $K':=\max\{K,\frac{4\sqrt{n-1}}{r_0}\}$ in place of $K$. Finally, we set $\widetilde{T}:=\frac1M$, $\sigma_0:=\min\{\frac{\widetilde{T}}{2},\frac{\delta}{2\widetilde{C}}\}$, and we fix $h_0>0$ such that
\begin{equation}\label{eq:st_sigma0}
	h_0\leq\sigma_0, \qquad C_\psi \widetilde{C}h_0\leq\frac{c_0r_0}{4},
\end{equation}
and so small that, for every $h\leq h_0$ and every admissible set $E$, we may apply Lemmas~\ref{lemma:vicinanza_h}, \ref{lemma:F_Lambda_min}, \ref{lem:geometric_regularity_F}, \ref{lem:geometric_regularity_xi} and~\ref{lem:iteration} and Proposition~\ref{lem:upgrade_regularity_u}, and that Claim~1 holds. All these constants depend only on $n$, $\varphi$, $\psi$, $r_0$, $R_0$ and $K_0$. From now on, and up to the end of Step~3, we fix $h\leq h_0$, and we denote by $k_0\in\N$ the largest integer such that
\begin{equation}\label{eq:st_k0}
	k_0h\leq \widetilde{T} \qquad \text{and} \qquad E_k\Delta E_0\subset\mathcal{I}_\delta(\pa E_0) \quad \text{for every } 0\leq k\leq k_0 .
\end{equation}

\smallskip
\noindent\textit{Step 2: Uniform regularity estimates.}

\noindent\textit{Claim 2.} For every $0\leq k\leq k_0$ the set $E_k$ is admissible and, if $k\geq1$, $\pa E_k$ is a normal graph over $\pa E_{k-1}$ and
\begin{equation}\label{eq:st_ak}
	a_k\leq L_1^2h^2 ,
\end{equation}
where $a_k$ was defined in \eqref{05_12_26_form1}.

We prove that
\begin{equation}\label{04122026notte}
	a_k\leq(1+Mh)^{k-1}\big(a_1+(k-1)Mh^3\big)
\end{equation}
for every $1\leq k\leq k_0$; indeed, \eqref{eq:st_ak} easily follows from~\eqref{04122026notte}, by~\eqref{eq:st_a1} and since $kh\leq k_0h\leq \widetilde{T}=\frac1M$. We argue by induction on $k$. For $k=0$ the claim holds, since $E_0$ is admissible. Let $1\leq k\leq k_0$ and assume that $E_j$ is admissible for every $0\leq j\leq k-1$ and that~\eqref{04122026notte} holds for every $1\leq j\leq k-1$. Since $E_{k-1}$ is admissible and $h\leq h_0$, by Proposition~\ref{lem:upgrade_regularity_u}, $\pa E_k$ is a normal graph over $\pa E_{k-1}$, with height function $u_k\in C^{2m+2}(\pa E_{k-1})$.

We prove~\eqref{04122026notte} for $k$. If $k=1$ there is nothing to prove. If $k\geq2$, since $E_{k-2}$ is admissible, $E_{k-1}\in\arg\min\mathcal{F}_h(\cdot,E_{k-2})$, $E_k\in\arg\min\mathcal{F}_h(\cdot,E_{k-1})$ and $h\leq h_0$, we may apply Lemma~\ref{lem:iteration} with $E=E_{k-2}$, $F=E_{k-1}$ and $G=E_k$, so that $\xi_{G,F}=\xi_k$ and $\xi_{F,E}=\xi_{k-1}$. Since the second term on the left-hand side of~\eqref{eq:iteration} is nonnegative by~\eqref{eq:iter_coerc}, using the induction assumption we obtain
\[
a_k\leq(1+Mh)\,a_{k-1}+Mh^3\leq(1+Mh)^{k-1}\big(a_1+(k-2)Mh^3\big)+Mh^3\leq(1+Mh)^{k-1}\big(a_1+(k-1)Mh^3\big),
\]
that is,~\eqref{04122026notte}.

	We now prove that $E_k$ is admissible. By~\eqref{eq:st_ak} we have $\|\Delta^m_{\pa E_{k-1}}\xi_k\|_{L^2(\pa E_{k-1})}\leq L_1h$. Therefore, we may apply Lemma~\ref{lem:geometric_regularity_xi} with $E=E_{k-1}$, $F=E_k$ and $L_0=L_1$, and with $2R_0$, $\frac{r_0}{2}$ and $K$ in place of $R_0$, $r_0$ and $K_0$, which gives $\|\Delta^m_{\pa E_{k-1}}u_k\|_{L^2(\pa E_{k-1})}\leq\widehat{L}\big(1+L_1+K^{1-\frac{1}{2m}}\big)h$. Hence, we may apply Lemma~\ref{lem:geometric_regularity_F} with the same choices and with $\widehat{L}\big(1+L_1+K^{1-\frac{1}{2m}}\big)$ in place of $L_0$; since $C_2\big(1+\widehat{L}(1+L_1+K^{1-\frac{1}{2m}})+K^{1-\frac{1}{2m}}\big)\leq C_2'\big(1+L_1+K^{1-\frac{1}{2m}}\big)$, by~\eqref{eq:st_K} we obtain that $E_k$ is $C^{2m+4}$-regular, satisfies the \textsc{UBC} with radius $\frac{r_0}{4}$ (so that $|B_{E_k}|\leq\frac{4\sqrt{n-1}}{r_0}$ on $\pa E_k$) and
\[
\|H_{E_k}\|_{H^{2m}(\pa E_k)}\leq C_2'\big(1+L_1+K^{1-\frac{1}{2m}}\big)\leq K .
\]
	Moreover, $|E_k|=1$ by Lemma~\ref{lemma:vicinanza_h}, and, since $E_k\Delta E_0\subset\mathcal{I}_\delta(\pa E_0)$ by~\eqref{eq:st_k0}, $E_0\subset B_{R_0}$ and $\delta\leq R_0$, we have $E_k\subset B_{2R_0}$. Finally, by Lemma~\ref{lemma:F_Lambda_min}, $E_k$ is a $\Lambda_1$-minimizer of the anisotropic perimeter; since $\|B_{E_k}\|_{L^\infty(\pa E_k)}\leq K'$, $\|H_{E_k}\|_{H^{2m}(\pa E_k)}\leq K\leq K'$ and $E_k\Delta E_0\subset\mathcal{I}_{\delta_1}(\pa E_0)$, Lemma~\ref{lem:keep-UBC} implies that $E_k$ satisfies the \textsc{UBC} with radius $\frac{r_0}{2}$. Hence $E_k$ is admissible, and the claim is proved.
	
		\smallskip
	\noindent\textit{Step 3: Normal graphs over $\pa E_0$ and lower bound on the existence time.}
	
\noindent\textit{Claim 3.} For every $0\leq k\leq k_0$, $\pa E_k$ is a normal graph over $\pa E_0$, that is, $E_k=E_{f_k}$ for a height function $f_k\in C^{2m+2}(\pa E_0)$, and, for every $\beta\in(0,1)$,
	\begin{equation}\label{eq:st_graph}
		\|f_k\|_{C^{1,\frac14}(\pa E_0)}\leq\varepsilon, \qquad \|f_k\|_{C^{2,\beta}(\pa E_0)}\leq C_\beta, \qquad \|f_k\|_{H^{2m+2}(\pa E_0)}\leq C_3,
	\end{equation}
	where $C_\beta$ depends only on $n$, $\varphi$, $\psi$, $r_0$, $R_0$, $K_0$ and $\beta$, while $C_3$ depends also on $E_0$.
	
 We only sketch the main ideas. Let $1\leq k\leq k_0$ (for $k=0$ we take $f_0=0$). By Claim~2, Lemma~\ref{lemma:F_Lambda_min} and~\eqref{eq:st_k0}, $E_k$ is an admissible $\Lambda_1$-minimizer such that $E_k\Delta E_0\subset\mathcal{I}_\delta(\pa E_0)$. Hence, since $\delta\leq\delta_0(\varepsilon)$, Lemma~\ref{lem:omega-mini} yields $E_k=E_{f_k}$ with $\|f_k\|_{C^{1,\frac14}(\pa E_0)}\leq\varepsilon$; moreover, arguing as in Step~1 of the proof of Proposition~\ref{lem:upgrade_regularity_u}, the implicit function theorem gives $f_k\in C^{2m+2}(\pa E_0)$. Finally, since $E_k$ is admissible, the remaining estimates in~\eqref{eq:st_graph} follow easily. The details are left to the reader.
	
		\smallskip
	\noindent\textit{Claim 4.} For every $0\leq k\leq k_0-1$ we have
	\begin{equation}\label{eq:st_step_Linfty}
		\|f_{k+1}-f_k\|_{L^\infty(\pa E_0)}\leq \widetilde{C}h .
	\end{equation}

The claim follows from the fact that $\|f_{k+1}-f_k\|_{L^\infty(\pa E_0)}$ is bounded, up to a multiplicative constant, by $ \sup_{E_{k+1} \Delta E_k} | d_{E_k}| $, which in turn is bounded by $h$, up to a multiplicative constant (see Lemma~\ref{lemma:vicinanza_h}).
	
\smallskip
\noindent\textit{Claim 5.} We have $k_0h\geq\sigma_0$.

We may assume that $k_0h<\frac{\widetilde{T}}{2}$, since otherwise $k_0h\geq\frac{\widetilde{T}}{2}\geq\sigma_0$. Then $(k_0+1)h\leq\widetilde{T}$, because $h\leq h_0\leq\sigma_0\leq\frac{\widetilde{T}}{2}$. Hence, by the maximality of $k_0$ in~\eqref{eq:st_k0}, $E_{k_0+1}\Delta E_0\not\subset\mathcal{I}_\delta(\pa E_0)$. On the other hand, by Claims~3 and~4 and since $f_0=0$, we have $\|f_{k_0}\|_{L^\infty(\pa E_0)}\leq\widetilde{C}k_0h$, so that $\pa E_{k_0}$ and $E_{k_0}\Delta E_0$ are contained in ${\rm cl}\big(\mathcal{I}_{\widetilde{C}k_0h}(\pa E_0)\big)$. Moreover, by Lemma~\ref{lemma:vicinanza_h} applied to the admissible set $E_{k_0}$, $E_{k_0+1}\Delta E_{k_0}\subset{\rm cl}\big(\mathcal{I}_{\widehat{C}h}(\pa E_{k_0})\big)$. Since $\widehat{C}\leq\widetilde{C}$, we deduce that $E_{k_0+1}\Delta E_0\subset{\rm cl}\big(\mathcal{I}_{\widetilde{C}(k_0+1)h}(\pa E_0)\big)$, and therefore $\widetilde{C}(k_0+1)h\geq\delta$. Since $h\leq\sigma_0\leq\frac{\delta}{2\widetilde{C}}$ by~\eqref{eq:st_sigma0}, we conclude that $k_0h\geq\frac{\delta}{2\widetilde{C}}\geq\sigma_0$.

\smallskip
\noindent\textit{Step 4: Estimates in the statement and compactness.} For $t\in[0,\sigma_0]$ we set $u^h(\cdot,t):=f_{\lfloor t/h\rfloor}$, which is well defined since $\lfloor t/h\rfloor\leq k_0$ by Claim~5. Since $\big|\lfloor t/h\rfloor-\lfloor s/h\rfloor\big|\,h\leq|t-s|+h$, the first part of the statement follows from Claims~2, 3 and~4, with $C_0(\beta):=C_\beta+K$, $C_0:=\widetilde{C}$ and $C_0':=C_3$. Moreover, if $0<\alpha<\beta<1$ and $\theta:=\frac{2+\alpha}{2+\beta}$, the interpolation inequality~\eqref{eq:Holder-interpolate}, combined with~\eqref{eq:st_graph} and~\eqref{eq:st_step_Linfty}, gives
\begin{equation}\label{eq:st_equicont}
	\|u^h(\cdot,t)-u^h(\cdot,s)\|_{C^{2,\alpha}(\pa E_0)}\leq C\big(|t-s|+h\big)^{1-\theta} \qquad \text{for every } s,t\in[0,\sigma_0].
\end{equation}
Thus, the functions $u^h$ are bounded in $L^\infty\big(0,\sigma_0;C^{2,\beta}(\pa E_0)\big)$ and, by~\eqref{eq:st_equicont}, equicontinuous in $C^{2,\alpha}(\pa E_0)$ up to an error vanishing as $h\to0$. Therefore, by the refined version of the Ascoli--Arzel\`a theorem in~\cite[Proposition~3.3.1]{AGS2005}, applied in $C^{2,\alpha}(\pa E_0)$, for every sequence $h_j\to0$ there exist a subsequence (not relabeled) and $u\in C^{0,1-\theta}\big([0,\sigma_0];C^{2,\alpha}(\pa E_0)\big)$ such that $u^{h_j}\to u$ in $L^\infty\big(0,\sigma_0;C^{2,\alpha}(\pa E_0)\big)$. Passing to the limit in~\eqref{eq:st_graph} and~\eqref{eq:st_step_Linfty}, and recalling that $u^h(\cdot,0)=f_0=0$, we obtain $u(\cdot,0)=0$ and
\begin{equation}\label{eq:st_u_prop}
	\|u(\cdot,t)\|_{C^{1}(\pa E_0)}\leq\varepsilon, \qquad \|u(\cdot,t)\|_{C^{2,\beta}(\pa E_0)}\leq C_\beta, \qquad \|u(\cdot,t)-u(\cdot,s)\|_{L^\infty(\pa E_0)}\leq \widetilde{C}|t-s|
\end{equation}
for all $s,t\in[0,\sigma_0]$; in particular, since $\varepsilon\leq\frac{r_0}{32}$, $u$ satisfies condition~(a) of Definition~\ref{def:st_strong_solution} with $\sigma=\sigma_0$.

\smallskip
\noindent\textit{Step 5: The limit flow is a strong solution.} In \cite[(5.15)]{CFJKsd}, \cite[(6.14)]{Kub2026}, \cite[(9.13)]{KubKub2026} and \cite[(6.9)]{KLMP2025} the discrete normal velocity is identified by means of an integral identity. Here, since the dissipation is of $L^2$-type, we may replace it by the following pointwise identity: for every $0\leq k\leq k_0-1$,
\begin{equation}\label{eq:st_discrete}
	f_{k+1}-f_k=h\,\psi^0(N_{f_k})\big(\lambda_{k+1}-H^\varphi_{E_{k+1}}\circ\Phi_{f_{k+1}}\big)+h\,e_k \quad \text{on } \pa E_0, \qquad \|e_k\|_{L^\infty(\pa E_0)}\leq Ch .
\end{equation}
Indeed, fix $x\in\pa E_0$ and set $g(\tau):=d^\psi_{E_k}\big(x+\tau\nu_{E_0}(x)\big)$. Then $g(f_k(x))=0$, $g(f_{k+1}(x))=h\big(\lambda_{k+1}-H^\varphi_{E_{k+1}}(\Phi_{f_{k+1}}(x))\big)$ by~\eqref{eq:Euler_Lagrange_F}. Using~\eqref{eq:gradient_d_psi}, \eqref{eq:st_normal} and the $1$-homogeneity of $\psi^0$, we obtain $g'(f_k(x))=\psi^0\big(N_{f_k}(x)\big)^{-1}$. Moreover, by~\eqref{eq:st_step_Linfty} and~\eqref{eq:st_sigma0}, the segment joining $\Phi_{f_k}(x)$ and $\Phi_{f_{k+1}}(x)$ lies in the region where $d^\psi_{E_k}$ is of class $C^2$, with bounded second derivatives. Combining all these facts with Taylor's formula and~\eqref{eq:st_step_Linfty}, we derive~\eqref{eq:st_discrete}.
Multiplying~\eqref{eq:st_discrete} by $\det(I+f_kB_{E_0})$, integrating over $\pa E_0$ and recalling that $|E_{k+1}|=|E_k|=1$, we obtain \begin{equation}\label{eq:st_lambda}
	\bigg|\lambda_{k+1}-\frac{\int_{\pa E_0}\psi^0(N_{f_k})\det(I+f_kB_{E_0})\,H^\varphi_{E_{k+1}}\circ\Phi_{f_{k+1}}\,d\mathcal{H}^{n-1}}{\int_{\pa E_0}\psi^0(N_{f_k})\det(I+f_kB_{E_0})\,d\mathcal{H}^{n-1}}\bigg|\leq Ch ,
\end{equation}
where we used~\eqref{eq:st_volume} and Remark~\ref{rem:st_graphs}(v).	Summing~\eqref{eq:st_discrete} over $k$ and passing to the limit along the sequence $h_j$ of Step~4, by~\eqref{eq:st_equicont}, \eqref{eq:st_lambda}, \eqref{eq:st_Hbar} and the continuity of the maps $f\mapsto\psi^0(N_f)$ and $f\mapsto H^\varphi_{E_f}\circ\Phi_f$ with respect to the $C^2$-convergence, we obtain
\[
u(x,t)=\int_0^t\psi^0\big(N_{u(\cdot,s)}(x)\big)\Big(\overline{H}{}^\varphi_{E_{u(\cdot,s)}}-H^\varphi_{E_{u(\cdot,s)}}\big(\Phi_{u(\cdot,s)}(x)\big)\Big)\,ds
\]
for every $x\in\pa E_0$ and $t\in[0,\sigma_0]$, which corresponds to the identification of the limit normal velocity in \cite[(6.20)]{Kub2026} and \cite[(6.15)]{KLMP2025}. Since the integrand is continuous, $u\in C^1\big([0,\sigma_0];C^0(\pa E_0)\big)$ and~\eqref{eq:st_PDE} holds for $v=u$. Hence, by~\eqref{eq:st_u_prop}, the family $(E_t)_{t\in[0,\sigma_0]}$, $E_t:=E_{u(\cdot,t)}$, is a strong solution of~\eqref{eq:main} in $[0,\sigma_0]$ with initial datum $E_0$.

\smallskip
\noindent\textit{Step 6: Uniqueness of strong solutions.} The proof of the uniqueness of strong solutions is left to the reader, since it follows from a standard application of Gr\"onwall's lemma.

	\smallskip
\noindent\textit{Step 7: Conclusion.} By Steps~5 and~6, $(E_t)_{t\in[0,\sigma_0]}$ is the unique strong solution of~\eqref{eq:main} in $[0,\sigma_0]$ with initial datum $E_0$; in particular, the limit $u$ does not depend on the chosen subsequence. Hence, by Step~4 the whole family $u^h$ converges to $u$ in $L^\infty\big(0,\sigma_0;C^{2,\alpha}(\pa E_0)\big)$ for every $\alpha\in(0,1)$. This concludes the proof of Theorem~\ref{thm:short_time}.
\end{proof}
\begin{remark}\label{rem:cons_quantitative}{\rm
		We may quantify the statement of Theorem~\ref{thm:short_time} more precisely as follows. Let $E\subset\R^n$ be a $C^{2m+3}$-regular set such that $|E|=1$, $E\subset B_{R_0}$, $E$ satisfies the \textsc{UBC} with radius $r_0$ and $\|H_E\|_{H^{2m}(\pa E)}\leq K_0$, for some $r_0,R_0>0$ and $K_0\geq1$. Let $h>0$, let $(E^h_t)_{t\geq0}$ be a discrete flat flow with initial datum $E$ and time step $h$, and set $E_k:=E^h_{kh}$ for $k\in\N$. Assume that $\pa E_1$ is a normal graph over $\pa E$ and that
		\begin{equation}\label{07_12_26_la_formula}
			\|\Delta^m_{\pa E}\xi_{E_1,E}\|_{L^2(\pa E)}\leq\widetilde{L}h
		\end{equation}
				for some $\widetilde{L}\geq1$, where $\xi_{E_1,E}$ is defined in~\eqref{eq:iter_xi_FE}. Then there exist $K\geq K_0$ and $\delta,\sigma_0,h_0>0$, depending only on $n$, $\varphi$, $\psi$, $r_0$, $R_0$, $K_0$ and $\widetilde{L}$, such that, if $h\leq h_0$, then, for every $t\in[0,\sigma_0]$, the set $E^h_t$ is $C^{2m+3}$-regular, $|E^h_t|=1$, $E^h_t\subset B_{2R_0}$, $E^h_t\Delta E\subset\mathcal{I}_\delta(\pa E)$, $E^h_t$ satisfies the \textsc{UBC} with radius $\frac{r_0}{2}$ and
		\[
		\|H_{E^h_t}\|_{H^{2m}(\pa E^h_t)}\leq K .
		\]
		Moreover, for every integer $1\leq k\leq\frac{\sigma_0}{h}$, $\pa E_k$ is a normal graph over $\pa E_{k-1}$ and
		\[
		\|\Delta^m_{\pa E_{k-1}}\xi_{E_k,E_{k-1}}\|_{L^2(\pa E_{k-1})}\leq L_1h,
		\]
		where $L_1:=\sqrt e\,(\widetilde{L}+1)$. \fr}
\end{remark}
\begin{remark}\label{rem:cons_uniqueness}{\rm
		By Step~6 of the proof of Theorem~\ref{thm:short_time}, strong solutions of~\eqref{eq:main} in the sense of Definition~\ref{def:st_strong_solution} are unique. Moreover, the argument in Steps~3--5 of the proof of Theorem~\ref{thm:short_time} implies the following. Let $E$, $r_0$, $R_0$, $K_0$, $K$, $\delta$ and $\sigma_0$ be as in Remark~\ref{rem:cons_quantitative}, let $h_j\to0$ and let $(E^{h_j}_t)_{t\geq0}$ be discrete flat flows with initial datum $E$ and time step $h_j$ such that, for every $j$ and every $t\in[0,\sigma_0]$, the set $E^{h_j}_t$ satisfies the \textsc{UBC} with radius $\frac{r_0}{2}$, $\|H_{E^{h_j}_t}\|_{H^{2m}(\pa E^{h_j}_t)}\leq K$ and $E^{h_j}_t\Delta E\subset\mathcal{I}_\delta(\pa E)$. Then $\pa E^{h_j}_t$ is a normal graph over $\pa E$ for every $j$ and $t\in[0,\sigma_0]$, and, up to a subsequence, the corresponding height functions converge in $L^\infty\big(0,\sigma_0;C^{2,\alpha}(\pa E)\big)$, for every $\alpha\in(0,1)$, to the height function of a strong solution of~\eqref{eq:main} in $[0,\sigma_0]$ with initial datum $E$. In particular, if a classical solution of~\eqref{eq:main} starting from $E$ is a strong solution in $[0,\sigma_0]$, in the sense of Definition~\ref{def:st_strong_solution} with $E$ in place of $E_0$, then the limiting flat flow coincides with it in $[0,\sigma_0]$, and the whole sequence $(E^{h_j}_t)_{t\in[0,\sigma_0]}$ converges to it. \fr}
\end{remark}
We are now in a position to state and prove the second main result of the paper, namely that the flat flow solutions of Definition~\ref{12092023def1} coincide with the classical solution of~\eqref{eq:main}, in the sense of Definition~\ref{def:classical_solution}, as long as the latter exists. In the proof we follow the structure of the proof of~\cite[Theorem~1.2]{CFJKsd}; see also~\cite[Theorem~7.1]{Kub2026}.
\begin{theorem}[Consistency]
	\label{thm:consistency}
	{Let $E_0 \subset \R^n$ be as in Theorem~\ref{thm:short_time}, and assume that the classical solution $(E(t))_{t \in [0,T^*)}$ of~\eqref{eq:main} starting from $E_0$ exists in the time interval $[0,T^*)$, for some $T^*>0$. Then every flat flow solution $(E_t)_{t \geq 0}$ of the anisotropic volume-preserving mean curvature flow with initial datum $E_0$, in the sense of Definition~\ref{12092023def1}, agrees with the classical solution in $[0,T^*)$, that is,
		\[
		|E_t \Delta E(t)| = 0 \qquad \text{for every } t \in [0,T^*) .
		\]
		Moreover, for every $T \in (0,T^*)$ and every $\alpha \in (0,1)$, the discrete flat flows $(E^h_t)_{t \geq 0}$ with initial datum $E_0$ converge to $E(t)$ in $C^{2,\alpha}$ as $h \to 0$, uniformly with respect to $t \in [0,T]$.}
\end{theorem}

\begin{proof}[Proof of Theorem~\ref{thm:consistency}] 
	Let $T < T^*$. Since the classical solution $(E(t))_{t \in [0,T^*)}$ is regular in $[0,T]$, there exist $r_0, R_0>0$ and $K_0,\widetilde{L}\geq1$, depending on $E_0$ and $T$, such that, for every $t \in [0,T]$, the set $E(t)$ is $C^{2m+3}$-regular, $|E(t)|=1$ and
	\begin{equation}\label{eq:cons_classical}
		\begin{split}
			&E(t) \subset B_{\frac{R_0}{2}}, \quad E(t) \text{ satisfies the \textsc{UBC} with radius } 2r_0,\\
			& \|H_{E(t)}\|_{H^{2m}(\pa E(t))} \leq K_0 \quad \text{and} \quad \|\Delta^m_{\pa E(t)} H^\varphi_{E(t)}\|_{L^2(\pa E(t))} \leq \frac{\widetilde{L}}{2} ,
		\end{split}
	\end{equation}
	where we choose $\widetilde{L}$ larger than the constant given by Claim~1 in Step~1 of the proof of Theorem~\ref{thm:short_time}, applied with the constants $r_0$, $R_0$ and $K_0$. We recall that the classical solution is continuous in time with values in $C^{2,\alpha}$, for every $\alpha\in(0,1)$. We divide the proof into several steps.
	
		\smallskip
	\noindent\textit{Step 1: Choice of the constants.} Set $L_1:=\sqrt e\,(\widetilde L+1)$ and let $K\geq K_0$ be a constant satisfying~\eqref{eq:st_K}, where $C_2'$ is defined as in Step~1 of the proof of Theorem~\ref{thm:short_time}, with the constants $r_0$ and $R_0$. We introduce the following class of sets: we say that $E \in \mathcal{C}$ if and only if $E\subset\R^n$ is a $C^{2m+3}$-regular set such that
	\[
	|E|=1, \qquad E\subset B_{R_0}, \qquad E \text{ satisfies the \textsc{UBC} with radius } r_0 \qquad \text{and} \qquad \|H_E\|_{H^{2m}(\pa E)}\leq K .
	\]
	By~\eqref{eq:cons_classical} and since $K\geq K_0$, we clearly have $E(t) \in \mathcal{C}$ for every $t \in [0,T]$. We now make an observation that will be useful later. Let $E\in\mathcal{C}$ and let $E_1$ be a minimizer of~\eqref{cosa_c'e'}; if $\pa E_1$ is a normal graph over $\pa E$ and~\eqref{07_12_26_la_formula} holds, then the estimates obtained in the proof of Theorem~\ref{thm:short_time} and in Remark~\ref{rem:cons_quantitative}, with $E$ as initial datum, hold with the same constant $K$ fixed above and with constants $\delta,\sigma_0,h_0>0$ depending only on $n$, $\varphi$, $\psi$, $r_0$, $R_0$, $K$ and $\widetilde L$, and not on $E$. In addition, up to decreasing $\delta$, $\sigma_0$ and $h_0$, we may assume that Remark~\ref{rem:cons_uniqueness} holds with $2\delta$ in place of $\delta$ for every $E\in\mathcal{C}$. Finally, let $M$ and $\mu_1$ be the constants given by Lemma~\ref{lem:iteration} and by~\eqref{eq:iter_coerc}, respectively, with $2R_0$, $\frac{r_0}{2}$ and $K$ in place of $R_0$, $r_0$ and $K_0$. All these constants depend only on $n$, $\varphi$, $\psi$, $r_0$, $R_0$, $K_0$ and $\widetilde L$. Let $(E_t)_{t \geq 0}$ be a flat flow solution with initial datum $E_0$, let $(E^{h_j}_t)_{t \geq 0}$ be the corresponding discrete flat flows given by Definition~\ref{12092023def1}, and set $E_k:= E^{h_j}_{kh_j}$; we define $u_k$, $\xi_k$, $a_k$ and $\lambda_k$ as in the proof of Theorem~\ref{thm:short_time}, see~\eqref{05_12_26_form1}. Given $t_1\in(0,T]$, we say that \emph{property $(P_{t_1})$ holds} if there exists a subsequence of $(h_j)$, not relabeled, such that, for $j$ large, the estimates
	\begin{equation}\label{eq:cons_uniform}
		\begin{split}
			& E^{h_j}_t \text{ satisfies the \textsc{UBC} with radius } \frac{r_0}{2}, \qquad E^{h_j}_t \subset B_{2R_0}, \qquad \|H_{E^{h_j}_t}\|_{H^{2m}(\pa E^{h_j}_t)} \leq K, \\
			& \pa E_k \text{ is a normal graph over } \pa E_{k-1} \quad\text{and}\quad \|\Delta^m_{\pa E_{k-1}}\xi_k\|_{L^2(\pa E_{k-1})} \leq L_1 h_j ,
		\end{split}
	\end{equation}
	hold for every $t \in [0,t_1]$ and every integer $1\leq k\leq\frac{t_1}{h_j}$, and, moreover, $E^{h_j}_t$ converges to $E(t)$ in $C^{2,\alpha}$ as $j\to\infty$, uniformly with respect to $t\in[0,t_1]$, for every $\alpha\in(0,1)$.
	
	\smallskip
	\noindent\textit{Step 2: $(P_{\sigma_0})$ holds.} By Claim~1 in the proof of Theorem~\ref{thm:short_time} and the choice of $\widetilde L$, \eqref{07_12_26_la_formula} holds with $E=E_0\in\mathcal{C}$ and $h=h_j$, for $j$ large. Hence, by Remark~\ref{rem:cons_quantitative}, \eqref{eq:cons_uniform} holds with $t_1=\sigma_0$. Finally, by~\eqref{eq:st_u_prop}, the continuity of the classical solution and the uniqueness of strong solutions, $(E(t))_{t\in[0,\sigma_0]}$ is a strong solution in $[0,\sigma_0]$, and the convergence follows from Remark~\ref{rem:cons_uniqueness}.
	
	\smallskip
	\noindent\textit{Step 3: If $(P_{t_1})$ holds for some $t_1\in[\sigma_0,T)$, then $(P_{t_2})$ holds with $t_2:=\min\{t_1+\frac{\sigma_0}{2},T\}$.} Throughout this step, $C$ denotes a positive constant depending only on $n$, $\varphi$, $\psi$, $r_0$, $R_0$, $K_0$ and $\widetilde L$, whose value may change from line to line. We divide the proof of this step into six parts.
	
	\noindent\textit{Part 1: Choice of a good index.} By Lemma~\ref{lem:iteration}, \eqref{eq:iteration}, \eqref{eq:iter_coerc} and~\eqref{eq:cons_uniform}, we have
		\begin{equation}\label{eq:cons_iter_step}
		a_k+\mu_1h_j\|\nabla_{\pa E_{k-1}}\Delta^m_{\pa E_{k-1}}u_k\|^2_{L^2(\pa E_{k-1})}\leq(1+Mh_j)\,a_{k-1}+Mh_j^3 \qquad \text{for every } 2\leq k\leq\frac{t_1}{h_j}.
	\end{equation}
Let $J_j$ be the set of integers $k$ such that $t_1-\frac{\sigma_0}{2}\leq(k-1)h_j\leq t_1-\frac{\sigma_0}{4}$. Since $t_1\geq\sigma_0$, every $k\in J_j$ satisfies $2\leq k\leq\frac{t_1}{h_j}$ for $j$ large, and $\frac{\sigma_0}{8h_j}\leq\# J_j\leq\frac{\sigma_0}{h_j}$. Summing~\eqref{eq:cons_iter_step} over $k\in J_j$ and using $a_k\leq L_1^2h_j^2$, we get
\begin{equation}
	\begin{split}
		\mu_1h_j\sum_{k\in J_j}\|\nabla_{\pa E_{k-1}}\Delta^m_{\pa E_{k-1}}u_k\|^2_{L^2(\pa E_{k-1})}&\leq a_{\min J_j-1}+\sum_{k\in J_j}\big(Mh_j\,a_{k-1}+Mh_j^3\big)\\
		&\leq L_1^2h_j^2+M\sigma_0\big(L_1^2+1\big)h_j^2\leq Ch_j^2 .
	\end{split}
\end{equation}
Therefore, there exists $k\in J_j$ such that $\|\nabla_{\pa E_{k-1}}\Delta^m_{\pa E_{k-1}}u_k\|^2_{L^2(\pa E_{k-1})}\leq\frac{8C h_j^2}{\mu_1\sigma_0}$. We set $k_j:=k-1$ and $\hat t_j:=k_jh_j\in[t_1-\frac{\sigma_0}{2},t_1-\frac{\sigma_0}{4}]$. 
By the choice of $k_j$ and by~\eqref{eq:cons_uniform}, we have
\begin{equation}\label{eq:cons_good_index}
	\|\Delta^m_{\pa E_{k_j}}\xi_{k_j+1}\|_{L^2(\pa E_{k_j})}\leq L_1h_j \qquad \text{and} \qquad \|\nabla_{\pa E_{k_j}}\Delta^m_{\pa E_{k_j}}u_{k_j+1}\|_{L^2(\pa E_{k_j})}\leq Ch_j .
\end{equation}

\noindent\textit{Part 2: Uniform $H^{2m+1}$-bounds for the discrete velocity and the Euler--Lagrange equation.} By Lemma~\ref{lem:hilbert-norm} with $k=m+1$, Lemma~\ref{lemma:vicinanza_h}, \eqref{eq:iter_v_xi} and~\eqref{eq:cons_good_index}, we have
\[
\|u_{k_j+1}\|_{H^{2m+1}(\pa E_{k_j})}\leq C\big(\|\nabla_{\pa E_{k_j}}\Delta^m_{\pa E_{k_j}}u_{k_j+1}\|_{L^2(\pa E_{k_j})}+\|u_{k_j+1}\|_{L^\infty(\pa E_{k_j})}\big)\leq Ch_j .
\]
	We define
\[
w_j:=\frac{u_{k_j+1}}{h_j\,\psi^0(\nu_{E_{k_j}})} \qquad \text{on } \pa E_{k_j} .
\]
	By Lemmas~\ref{lem:der_tensor_normal}, \ref{lem:hilbert-norm} and~\ref{lem:Leibniz}, we have $\|\psi^0(\nu_{E_{k_j}})^{-1}\|_{H^{2m+1}(\pa E_{k_j})}\leq C$. Therefore, using Lemma~\ref{lem:Leibniz} again, we obtain
\begin{equation}\label{eq:cons_w_bound}
	\|w_j\|_{H^{2m+1}(\pa E_{k_j})}\leq\frac{C}{h_j}\Big(\|u_{k_j+1}\|_{H^{2m+1}(\pa E_{k_j})}+\|u_{k_j+1}\|_{L^\infty(\pa E_{k_j})}\|\psi^0(\nu_{E_{k_j}})^{-1}\|_{H^{2m+1}(\pa E_{k_j})}\Big)\leq C .
\end{equation}
	Moreover, by the Euler--Lagrange equations~\eqref{eq:Euler_Lagrange_F} and~\eqref{eq:Euler_Lagrange_u}, we have
	\begin{equation}\label{eq:cons_w_EL}
	w_j=\lambda_{k_j+1}-H^\varphi_{E_{k_j+1}}\circ U_{k_j+1}-\frac{1}{h_j}R_3^{E_{k_j+1},E_{k_j}} \qquad \text{on } \pa E_{k_j}.
\end{equation}
	We recall that $|\lambda_{k_j+1}|\leq C$ by Remark~\ref{limitatezadiLagrangeMolt}. Finally, combining~\eqref{eq:upg_R3}, \eqref{eq:iter_R3} and the previous estimates, we have
	\begin{equation}\label{eq:cons_R3}
	\|R_3^{E_{k_j+1},E_{k_j}}\|_{L^\infty(\pa E_{k_j})}+\|R_3^{E_{k_j+1},E_{k_j}}\|_{H^{2m}(\pa E_{k_j})}\leq Ch_j^2 .
\end{equation}

\noindent\textit{Part 3: Passing to the limit.}
Up to a subsequence, we may assume that $\hat t_j\to\hat t\in[t_1-\frac{\sigma_0}{2},t_1-\frac{\sigma_0}{4}]$ and $\lambda_{k_j+1}\to\bar\lambda\in\R$. By $(P_{t_1})$ and the continuity of the classical solution, for $j$ large, $\pa E_{k_j}$ and $\pa E_{k_j+1}$ are normal graphs over $\pa E(\hat t)$, that is, $\pa E_{k_j}=\Psi_j(\pa E(\hat t))$ and $\pa E_{k_j+1}=\widetilde\Psi_j(\pa E(\hat t))$, where $\Psi_j(x):=x+g_j(x)\nu_{E(\hat t)}(x)$, $\widetilde\Psi_j(x):=x+\widetilde g_j(x)\nu_{E(\hat t)}(x)$ and $g_j,\widetilde g_j\to0$ in $C^{2,\alpha}(\pa E(\hat t))$ for every $\alpha\in(0,1)$. Since $\pa E(\hat t)$ is $C^{2m+3}$-regular and $\|H_{E_{k_j}}\|_{H^{2m}(\pa E_{k_j})}\leq K$, arguing as in the proof of Claim~3 in Step~3 of the proof of Theorem~\ref{thm:short_time}, we get $\|g_j\|_{H^{2m+2}(\pa E(\hat t))}\leq C_{\hat t}$, where $C_{\hat t}$ depends also on $E(\hat t)$. Hence, by Proposition~\ref{prop:interpolation},
\[
\eta_j:=\|g_j\|_{C^2(\pa E(\hat t))}+\|g_j\|_{H^{2m+1}(\pa E(\hat t))}+\|g_jB_{E(\hat t)}\|_{H^{2m}(\pa E(\hat t))}\to0 .
\]
	Therefore, for $j$ large we may apply Lemma~\ref{lem:transfer_sobolev_norms} with $\pa E(\hat t)$, $\Psi_j$ and $g_j$ in place of $\pa E$, $U$ and $u$. Combining this with~\eqref{eq:cons_w_bound}, we deduce that
	\begin{equation}\label{eq:cons_wPsi_bound}
		\|w_j\circ\Psi_j\|_{H^{2m+1}(\pa E(\hat t))}\leq C .
	\end{equation}
	Rewriting~\eqref{eq:cons_w_EL} on $\pa E(\hat t)$, we have
	\[
w_j\circ\Psi_j=\lambda_{k_j+1}-\big(H^\varphi_{E_{k_j+1}}\circ\widetilde\Psi_j\big)\circ\Big((\widetilde\Psi_j)^{-1}\circ U_{k_j+1}\circ\Psi_j\Big)-\frac{1}{h_j}R_3^{E_{k_j+1},E_{k_j}}\circ\Psi_j \qquad \text{on } \pa E(\hat t) .
\]
	Since $\widetilde g_j\to0$ in $C^{2,\alpha}(\pa E(\hat t))$, by Lemma~\ref{lem:expand-mean-curv}, the functions $H^\varphi_{E_{k_j+1}}\circ\widetilde\Psi_j$ converge to $H^\varphi_{E(\hat t)}$ in $C^{0,\alpha}(\pa E(\hat t))$. Moreover, since $\|g_j\|_{C^0(\pa E(\hat t))}+\|\widetilde g_j\|_{C^0(\pa E(\hat t))}\to0$ and $\|u_{k_j+1}\|_{L^\infty(\pa E_{k_j})}\leq Ch_j$, the maps $(\widetilde\Psi_j)^{-1}\circ U_{k_j+1}\circ\Psi_j:\pa E(\hat t)\to\pa E(\hat t)$ converge uniformly to the identity. Combining these facts with~\eqref{eq:cons_R3}, we infer that $w_j\circ\Psi_j\to\bar\lambda-H^\varphi_{E(\hat t)}$ uniformly on $\pa E(\hat t)$. Hence, by~\eqref{eq:cons_wPsi_bound}, the convergence also holds in $H^{2m}(\pa E(\hat t))$. In particular, since $m\geq1$, by~\eqref{eq:cons_classical}, we get
\begin{equation}\label{eq:cons_limit}
	\lim_{j\to\infty}\|\Delta^m_{\pa E(\hat t)}(w_j\circ\Psi_j)\|_{L^2(\pa E(\hat t))}=\|\Delta^m_{\pa E(\hat t)} H^\varphi_{E(\hat t)}\|_{L^2(\pa E(\hat t))}\leq\frac{\widetilde L}{2} .
\end{equation}

	\noindent\textit{Part 4: The restart estimate.} By~\eqref{eq:iter_xi}, \eqref{eq:cons_R3} and the definition of $w_j$,
\begin{equation}
	\begin{split}
		\frac{1}{h_j}\|\Delta^m_{\pa E_{k_j}}\xi_{k_j+1}\|_{L^2(\pa E_{k_j})}&\leq\|\Delta^m_{\pa E_{k_j}}w_j\|_{L^2(\pa E_{k_j})}+\frac{C}{h_j}\|R_3^{E_{k_j+1},E_{k_j}}\|_{H^{2m}(\pa E_{k_j})}\\
		&\leq\|\Delta^m_{\pa E_{k_j}}w_j\|_{L^2(\pa E_{k_j})}+Ch_j .
	\end{split}
\end{equation}
Arguing as in Step~2 of the proof of Lemma~\ref{lem:iteration}, with $\pa E(\hat t)$, $\Psi_j$ and $g_j$ in place of $\pa E$, $U_{F,E}$ and $u_{F,E}$ (the bounds of order $h$ used there being replaced by bounds of order $\eta_j$), by~\eqref{eq:it_transport} we get
\[
\|\Delta^m_{\pa E_{k_j}}w_j\|_{L^2(\pa E_{k_j})}\leq(1+C\eta_j)\|\Delta^m_{\pa E(\hat t)}(w_j\circ\Psi_j)\|_{L^2(\pa E(\hat t))}+C\eta_j\|w_j\circ\Psi_j\|_{H^{2m}(\pa E(\hat t))} .
\]
Combining the last two estimates with~\eqref{eq:cons_wPsi_bound} and~\eqref{eq:cons_limit}, and recalling that $\eta_j,h_j\to0$, we deduce that $\limsup_{j}\frac{1}{h_j}\|\Delta^m_{\pa E_{k_j}}\xi_{k_j+1}\|_{L^2(\pa E_{k_j})}\leq\frac{\widetilde L}{2}$, which implies that, for $j$ large,
\begin{equation}\label{eq:cons_restart}
	\|\Delta^m_{\pa E_{k_j}}\xi_{k_j+1}\|_{L^2(\pa E_{k_j})}\leq\widetilde Lh_j .
\end{equation}

	\noindent\textit{Part 5: Restart of the scheme.} We start by observing that $E_{k_j}\in\mathcal C$ for $j$ large; the details are left to the reader. We consider the discrete flat flow with initial datum $E_{k_j}$ and time step $h_j$, that is, $(E_{k_j+k})_{k\geq0}$. By~\eqref{eq:cons_restart}, we may apply Remark~\ref{rem:cons_quantitative} with $E_{k_j}$ in place of $E$ (see Step~1), and we obtain that the estimates~\eqref{eq:cons_uniform} hold for every $t\in[\hat t_j,\hat t_j+\sigma_0]$ and every integer $k_j+1\leq k\leq k_j+\frac{\sigma_0}{h_j}$, and that $E^{h_j}_t\Delta E_{k_j}\subset\mathcal I_\delta(\pa E_{k_j})$ for every $t\in[\hat t_j,\hat t_j+\sigma_0]$. Recalling that $\hat{t}_j \in[t_1-\frac{\sigma_0}{2},t_1-\frac{\sigma_0}{4}]$, so that $\hat t_j\leq t_1$ and $\hat t_j+\sigma_0\geq t_2$, and combining this with $(P_{t_1})$, we deduce that~\eqref{eq:cons_uniform} holds for every $t\in[0,t_2]$ and every integer $1\leq k\leq\frac{t_2}{h_j}$, for $j$ large.
    
    \noindent\textit{Part 6: Convergence.} It remains to prove the convergence part of $(P_{t_2})$.
 By $(P_{t_1})$, it suffices to consider $t\in[t_1,t_2]\subset[\hat t_j,\hat t_j+\sigma_0]$. By Part~5 and since $g_j\to0$ in $C^{2,\alpha}(\pa E(\hat t))$, we have $E^{h_j}_t\Delta E(\hat t)\subset\mathcal I_{2\delta}(\pa E(\hat t))$ for $t\in[\hat t_j,\hat t_j+\sigma_0]$ and $j$ large. Hence, we may argue as in Step~2, with $E(\hat t)$, $(E_{k_j+k})_{k\geq0}$ and $[0,t_2-\hat t]$ in place of $E_0$, $(E_k)_{k\geq0}$ and $[0,\sigma_0]$, using Remark~\ref{rem:cons_uniqueness} and Definition~\ref{def:classical_solution}; the only difference is that the initial height functions $g_j$ are not zero but converge to $0$ in $C^{2,\alpha}(\pa E(\hat t))$, which is harmless by~\eqref{eq:st_equicont}. Since $\hat t_j\to\hat t$, we deduce that $E^{h_j}_t\to E(t)$ in $C^{2,\alpha}$, uniformly with respect to $t\in[t_1,t_2]$. This proves $(P_{t_2})$.
 
 \smallskip
 \noindent\textit{Step 4: Conclusion.} By Steps~2 and~3, after at most $\lceil\frac{2T}{\sigma_0}\rceil$ iterations, $(P_T)$ holds; at each iteration we pass to a further subsequence, but this is harmless since we iterate only finitely many times. Moreover, the convergence holds in $C^{2,\alpha}$, uniformly with respect to $t\in[0,T]$, and the limit does not depend on the subsequence or on the choice of the discrete flat flows. In particular, since $|E^{h_j}_t\Delta E_t|\to0$ by Definition~\ref{12092023def1}, we get $|E_t\Delta E(t)|=0$ for every $t\in[0,T]$, and the conclusion follows since $T<T^*$ is arbitrary.
\end{proof}

\appendix
\section{Commutator formulas on hypersurfaces} \label{appendix}
 The aim of this appendix is to compute the commutator between the powers $\Delta^m_{\pa E}$ of the Laplace--Beltrami operator and the divergence-form operator $u \mapsto \div_{\pa E}\big(\mathcal{A}(\nu_E)\nabla_{\pa E}u\big)$ appearing in the Euler--Lagrange equation~\eqref{eq:Euler_Lagrange_u}. To this end, we first recall some properties of the covariant derivative and prove some auxiliary results. For further details, we refer the reader to~\cite[Chapter 4]{LeeBook} and~\cite[Chapters 4, 5, 7 and 8]{LeeBook2018}. In what follows, $E \Subset \R^n$ is a set with smooth boundary. We emphasize that all the results of this appendix are stated for smooth objects; however, their proofs clearly hold under weaker regularity assumptions. We denote by $\Delta_{\pa E}$, $\nabla_{\pa E}$, $\div_{\pa E}$ and $\overline{\nabla}$ the Laplace--Beltrami operator, the tangential gradient, the tangential divergence and the Levi-Civita connection on $\pa E$, respectively. Given $x \in \pa E$, we fix a local orthonormal frame $\{E_1,\dots,E_{n-1}\}$ in a neighborhood of $x$. Since the frame is orthonormal, we identify vector fields with $1$-forms and, for a covariant tensor field $T$ of order $p$, we write
\[
T_{a_1\dots a_p}:=T(E_{a_1},\dots,E_{a_p}), \qquad T_{a_1\dots a_p;b}:=(\overline{\nabla}T)(E_{a_1},\dots,E_{a_p},E_b),
\]
and similarly, for higher-order covariant derivatives, $T_{a_1\dots a_p;bc}:=(\overline{\nabla}^2T)(E_{a_1},\dots,E_{a_p},E_b,E_c)$, and so on.
 With this notation, for every $f \in C^\infty(\pa E)$ and every vector field $X$ on $\pa E$, we have
\[
(\nabla_{\pa E} f)_a=f_{;a}, \qquad \Delta_{\pa E}f=f_{;aa}, \qquad \div_{\pa E}X=X_{a;a},
\]
and we extend the Laplace--Beltrami operator to tensor fields by setting $(\Delta_{\pa E}T)_{a_1\dots a_p}:=T_{a_1\dots a_p;bb}$, that is, $\Delta_{\pa E}T={\rm tr}_g\big(\overline{\nabla}^2T\big)$. We recall that $\overline{\nabla}$ satisfies the Leibniz rule with respect to tensor products and commutes with contractions. Moreover, denoting by $R$ the Riemann curvature tensor of $\pa E$, the Ricci identities (see~\cite[Theorem~7.14]{LeeBook2018}) read
\begin{equation}\label{eq:Ricci_identity}
	T_{a_1\dots a_p;bc}-T_{a_1\dots a_p;cb}=(R \star T)_{a_1\dots a_p bc},
\end{equation}
where $R\star T$ is linear in $T$, and, by the Gauss equation (see~\cite[Chapter~6, Theorem~2.5]{DoCarmobook}, \cite[Theorem~8.13 and~(8.19)]{LeeBook2018} and~\cite[Section~1.1]{MantegazzaBook2011}),
\begin{equation}\label{eq:Gauss_equation}
	R=B_E \star B_E, \qquad \overline{\nabla}R= B_E \star \overline{\nabla}B_E.
\end{equation}
From now on, we denote by $A \in C^\infty(\mathbb{S}^{n-1},\R^{n \times n})$ a function such that $A(\nu_E(x))$ maps $T_x \pa E$ into itself for every $x \in \pa E$, so that $x \mapsto A(\nu_E(x))$ is a $(1,1)$-tensor field on $\pa E$. Given an integer $k \geq 0$, let $c \in T^{(0,k)}(T\mathbb{S}^{n-1})$ be a smooth covariant $k$-tensor field on $\mathbb{S}^{n-1}$. Since $T_x\pa E=\langle \nu_E(x) \rangle^\perp=T_{\nu_E(x)}\mathbb{S}^{n-1}$ for every $x \in \pa E$, setting
\[
c(\nu_E)(x):=c(\nu_E(x)) \qquad \text{for every } x \in \pa E,
\]
we obtain a smooth covariant $k$-tensor field $c(\nu_E) \in T^{(0,k)}(T\pa E)$. We set $c_A(\nu)(v,w):=A(\nu)w \cdot v$ for $\nu \in \mathbb{S}^{n-1}$ and $v,w \in \nu^\perp$; since $A(\nu_E(x))$ maps $T_x \pa E$ into itself, $c_A(\nu_E)$ is the covariant tensor field associated with the $(1,1)$-tensor field $A(\nu_E)$. Given $c$ as above, we denote by $\mathcal{P}_0$ any tensor field of the form $c(\nu_E)$ and, for every $j \geq 1$, we denote by $\mathcal{P}_j$ any finite sum of tensor fields of the form
\[
c(\nu_E) \star \overline{\nabla}^{a_1} B_E \star \cdots \star \overline{\nabla}^{a_\ell} B_E, \qquad \text{with } \ell \geq 1 \text{ and } \sum_{i=1}^{\ell}(a_i+1)=j.
\]
Throughout the appendix, $c$ denotes a tensor field as above, which may change from line to line. Since tensor products and contractions of tensor fields of the form $c(\nu_E)$ are again of this form, we have
	\begin{equation}\label{eq:P_j_product}
		\mathcal{P}_i \star \mathcal{P}_j=\mathcal{P}_{i+j} \qquad \text{for every } i,j\geq 0.
\end{equation}
When we want to emphasize the dependence of $\mathcal{P}_j$ on $A$, we write $\mathcal{P}_j^A$.
\begin{lemma}\label{lem:iterated_commutator}
	Let $u \in C^\infty(\pa E)$. Then, for every integer $m \geq 1$, we have
	\begin{equation} \label{LapDivgradDivgradLap}
		\Delta_{\pa E}^m \div_{\pa E} \big(A(\nu_E ) \nabla_{\pa E}u \big)= \div_{\pa E} \big(A(\nu_E) \nabla_{\pa E}\Delta_{\pa E}^m u \big)+ r, \qquad r=\sum_{j=1}^{2m+1} \mathcal{P}_j^A \star \overline{\nabla}^{\,2m+2-j} u,
	\end{equation}
where the tensor fields $c$ appearing in the terms $\mathcal{P}_j^A$ depend only on $A$ and $m$.
\end{lemma}
\begin{remark}\label{rem:iterated_commutator_finite_regularity} {\rm 
	Lemma~\ref{lem:iterated_commutator} is stated for a set $E$ with smooth boundary and for $u \in C^\infty(\pa E)$, but it can also be used when $\pa E$ is only of class $C^l$. More precisely, let $E \Subset \R^n$ be a $C^l$-regular set, for some integer $l \geq 4$, and let $m$ be an integer such that
	\begin{equation}\label{eq:range_m_finite_regularity}
		1 \leq m \leq \Big\lfloor \frac{l}{2} \Big\rfloor - 1, \qquad \text{that is,} \qquad 2m+2 \leq l.
	\end{equation}
	Then, for every $u \in C^{2m+2}(\pa E)$, identity~\eqref{LapDivgradDivgradLap} holds pointwise on $\pa E$, with a remainder $r$ of the same form, where the tensor fields $c$ appearing in the terms $\mathcal{P}_j^A$ are smooth on $\mathbb{S}^{n-1}$ and depend only on $A$ and $m$; moreover, all the terms in~\eqref{LapDivgradDivgradLap} are continuous on $\pa E$. \fr}
\end{remark}

Before proving Lemma~\ref{lem:iterated_commutator}, we establish the following auxiliary result.
\begin{lemma}\label{lem:der_tensor_normal}
	Let $c$ be as above. Then $\overline{\nabla}^i \big(c(\nu_E)\big)=\mathcal{P}_i$ for every $i \geq 1$. In particular, $\overline{\nabla} \mathcal{P}_j=\mathcal{P}_{j+1}$ for every $j \geq 0$.
\end{lemma}

\begin{proof}
	We prove only the case $i=1$, since the general case follows by induction on $i$, using the Leibniz rule and the fact that $\overline{\nabla}$ commutes with contractions. We denote by $\nabla^{\mathbb{S}^{n-1}}$ the Levi-Civita connection on $\mathbb{S}^{n-1}$. Let $X_1,\dots,X_k,Y$ be tangent vector fields on $\pa E$, let $x \in \pa E$, let $\gamma$ be a smooth curve in $\pa E$ with $\gamma(0)=x$ and $\gamma'(0)=Y(x)$, and set $\sigma:=\nu_E \circ \gamma$, so that $\sigma'(0)=B_E(x)Y(x)$. Since $T_{\gamma(t)}\pa E=\sigma(t)^\perp=T_{\sigma(t)}\mathbb{S}^{n-1}$, each $X_l \circ \gamma$ is also a vector field along the curve $\sigma$ in $\mathbb{S}^{n-1}$, and, by the Gauss formula along a curve (see~\eqref{Gauss_formula} and~\cite[Corollary~8.3]{LeeBook2018}), its covariant derivatives along $\gamma$ in $\pa E$ and along $\sigma$ in $\mathbb{S}^{n-1}$ coincide, both being the orthogonal projection of $\frac{d}{dt}X_l(\gamma(t))$ onto $\sigma(t)^\perp$. Therefore, differentiating the function $t \mapsto c(\sigma(t))\big(X_1(\gamma(t)),\dots,X_k(\gamma(t))\big)$ at $t=0$, both on $\pa E$ and on $\mathbb{S}^{n-1}$, we obtain
	\[
		\big(\overline{\nabla}_Y c(\nu_E)\big)(X_1,\dots,X_k)(x)= \big(\nabla^{\mathbb{S}^{n-1}}_{B_E(x) Y(x)}\, c\big)(\nu_E(x))\big(X_1(x),\dots,X_k(x)\big),
	\]
	that is, $\overline{\nabla}\big(c(\nu_E)\big)=\big(\nabla^{\mathbb{S}^{n-1}}c\big)(\nu_E) \star B_E$. Since $\nabla^{\mathbb{S}^{n-1}}c$ is a smooth covariant $(k+1)$-tensor field on $\mathbb{S}^{n-1}$, we conclude that $\overline{\nabla}\big(c(\nu_E)\big)=\overline{\nabla}\big(\mathcal{P}_0\big)=\mathcal{P}_1$.
\end{proof}

We now state a technical lemma, which will be used in the proof of Lemma~\ref{lem:iterated_commutator}; since its proof is standard, we omit it.
\begin{lemma}\label{lem:commutators}
	Let $f \in C^\infty(\pa E)$, let $X$ be a smooth vector field on $\pa E$ and let $M$ be a smooth $(1,1)$-tensor field on $\pa E$. Then
	\begin{align}
		\label{eq:comm_Lap_grad}&\Delta_{\pa E} \nabla_{\pa E}f=\nabla_{\pa E}\Delta_{\pa E}f+ B_E \star B_E \star \overline{\nabla}f,\\
		\label{eq:comm_Lap_div}&\Delta_{\pa E}\div_{\pa E}X=\div_{\pa E}\Delta_{\pa E}X+ B_E \star B_E \star \overline{\nabla}X+ B_E \star \overline{\nabla}B_E \star X,\\
		\label{eq:Lap_AX}&\Delta_{\pa E}\big(MX\big)=(\Delta_{\pa E}M)X+M\,\Delta_{\pa E}X+2\,{\rm tr}\big(\overline{\nabla}M\,\overline{\nabla}X\big),
	\end{align}
	where ${\rm tr}\big(\overline{\nabla}M\,\overline{\nabla}X\big)_a:=M_{ab;c}X_{b;c}$.
\end{lemma}

\begin{proof}[Proof of Lemma~\ref{lem:iterated_commutator}]
	To simplify the notation, we write $A$ in place of $A(\nu_E)$, which we identify with $c_A(\nu_E)$. By Lemma~\ref{lem:der_tensor_normal}, we have $A=\mathcal{P}_0$, $\overline{\nabla}A=\mathcal{P}_1$ and $\Delta_{\pa E}A=\mathcal{P}_2$, while, by~\eqref{eq:Gauss_equation}, we have $R=\mathcal{P}_2$ and $\overline{\nabla}R=\mathcal{P}_3$. Moreover, by Lemma~\ref{lem:der_tensor_normal} and~\eqref{eq:P_j_product}, for every $j,s\geq 0$, we have
	\[
	\overline{\nabla}\big(\mathcal{P}_j \star \overline{\nabla}^s u\big)=\mathcal{P}_{j+1} \star \overline{\nabla}^s u+\mathcal{P}_j \star \overline{\nabla}^{s+1} u,
	\]
	and, since $\div_{\pa E}$ and $\Delta_{\pa E}$ are obtained by contracting $\overline{\nabla}$ and $\overline{\nabla}^2$, respectively, we have
	\begin{equation}\label{eq:Lap_P_j_f}
		\begin{split}
			&\div_{\pa E}\big(\mathcal{P}_j \star \overline{\nabla}^s u\big)=\mathcal{P}_{j+1} \star \overline{\nabla}^s u+\mathcal{P}_j \star \overline{\nabla}^{s+1} u,\\
			&\Delta_{\pa E}\big(\mathcal{P}_j \star \overline{\nabla}^s u\big)=\mathcal{P}_{j+2} \star \overline{\nabla}^s u+\mathcal{P}_{j+1} \star \overline{\nabla}^{s+1} u+\mathcal{P}_j \star \overline{\nabla}^{s+2} u.
		\end{split}
	\end{equation}
	We divide the proof into two steps.

	\smallskip
	\noindent\textit{Step 1: The case $m=1$.} Combining~\eqref{eq:comm_Lap_div} with $X=A\nabla_{\pa E}u$, \eqref{eq:Lap_AX} with $M=A$ and~\eqref{eq:comm_Lap_grad}, we obtain
	\[
	\begin{split}
		\Delta_{\pa E}\div_{\pa E}\big(A\nabla_{\pa E}u\big)&=\div_{\pa E}\Delta_{\pa E}\big(A\nabla_{\pa E}u\big)+R\star \overline{\nabla}\big(A\nabla_{\pa E}u\big)+\overline{\nabla}R\star A\nabla_{\pa E}u\\
		&=\div_{\pa E}\big(A\,\Delta_{\pa E}\nabla_{\pa E}u\big)+\div_{\pa E}\Big((\Delta_{\pa E}A)\nabla_{\pa E}u+2\,{\rm tr}\big(\overline{\nabla}A\,\overline{\nabla}^2u\big)\Big)\\
		&\quad+R\star \overline{\nabla}\big(A\nabla_{\pa E}u\big)+\overline{\nabla}R\star A\nabla_{\pa E}u\\
		&=\div_{\pa E}\big(A\nabla_{\pa E}\Delta_{\pa E}u\big)+\div_{\pa E}\big(A\, (R\star \overline{\nabla}u)\big)+\div_{\pa E}\Big((\Delta_{\pa E}A)\nabla_{\pa E}u+2\,{\rm tr}\big(\overline{\nabla}A\,\overline{\nabla}^2u\big)\Big)\\
		&\quad+R\star \overline{\nabla}\big(A\nabla_{\pa E}u\big)+\overline{\nabla}R\star A\nabla_{\pa E}u\\
		&=\div_{\pa E}\big(A\nabla_{\pa E}\Delta_{\pa E}u\big)+\mathcal{P}_1\star\overline{\nabla}^3u+\mathcal{P}_2\star\overline{\nabla}^2u+\mathcal{P}_3\star\overline{\nabla}u,
	\end{split}
	\]
	where, in the last equality, we have used~\eqref{eq:Lap_P_j_f} together with the observations made at the beginning of the proof. Therefore, \eqref{LapDivgradDivgradLap} holds for $m=1$.

	\smallskip
	\noindent\textit{Step 2: Induction.} Assume that~\eqref{LapDivgradDivgradLap} holds for some $m \geq 1$. By Step 1 applied to $\Delta^m_{\pa E}u$ in place of $u$, we have
	\[
	\Delta_{\pa E}\div_{\pa E}\big(A\nabla_{\pa E}\Delta^m_{\pa E}u\big)=\div_{\pa E}\big(A\nabla_{\pa E}\Delta^{m+1}_{\pa E}u\big)+\sum_{j=1}^{3}\mathcal{P}_j\star\overline{\nabla}^{4-j}\Delta^m_{\pa E}u.
	\]
	Since $\overline{\nabla}^{4-j}\Delta^m_{\pa E}u$ is a contraction of $\overline{\nabla}^{2(m+1)+2-j}u$, combining this identity with the induction hypothesis and~\eqref{eq:Lap_P_j_f}, we obtain~\eqref{LapDivgradDivgradLap} with $m+1$ in place of $m$.
\end{proof}

\section{An elliptic estimate for the anisotropic mean curvature} \label{appendixb}
This appendix is devoted to the proof of an anisotropic counterpart of the estimates for $B_E$ in Lemma~\ref{lem:hilbert-norm}; this counterpart is used in the proof of Lemma~\ref{lem:geometric_regularity_F}.
\begin{lemma}\label{lem:elliptic_anisotropic_curvature}
	Let $G\subset\R^n$ be a bounded $C^{2m+2}$-regular set satisfying the \textsc{UBC} with radius $r>0$ and such that $\mathcal{H}^{n-1}(\pa G)\leq A$, where $m= \lceil \frac{n+3}{4} \rceil$. Then
	\begin{equation}\label{eq:georeg_elliptic}
		\|B_G\|_{H^{2m}(\pa G)}\leq C(n,\varphi,r,A)\big(1+\|H^\varphi_G\|_{H^{2m}(\pa G)}\big).
	\end{equation}
\end{lemma}
\begin{proof}
 	The proof follows the strategy of~\cite[Lemma~2.5 and Proposition~2.6]{JN}. Throughout the proof, $C$ denotes a positive constant depending only on $n$, $\varphi$, $r$ and $A$, whose value may change from line to line. We divide the proof into four steps.
	
	\smallskip
	\noindent\textit{Step 1.} Fix $x\in\pa G$. By~\eqref{24112025form1}, with $r$ in place of $r_0$, up to an isometry of $\R^n$ mapping $x$ to $0$ and $\nu_G(x)$ to $e_n$, we have $B_{r/2}\cap G=B_{r/2}\cap\{(y,t)\in\R^n:\,t\leq g(y)\}$, where $g(0)=0$, $\nabla g(0)=0$ and
	\begin{equation}\label{eq:appB_graph}
		\|\nabla g\|_{L^\infty(B'_{r/2})}\leq C, \qquad \|\nabla^2 g\|_{L^\infty(B'_{r/2})}\leq\frac{C}{r} .
	\end{equation}
	Since $G$ is $C^{2m+2}$-regular, $g$ is of class $C^{2m+2}$. Let $\rho_0:=\frac{r}{2\sqrt{1+C^2}}$, where $C$ is the constant in~\eqref{eq:appB_graph}, so that $X(y):=(y,g(y))$ maps $B'_{\rho_0}$ into $\pa G\cap B_{r/2}$. Set $\widetilde H:=H^\varphi_G\circ X$. By~\eqref{def_anis_curv}, arguing as for~\eqref{eq:Euler_Lagrange_graph}, we have
	\begin{equation}\label{eq:appB_eq}
		-\div\big(\nabla\Theta(\nabla g)\big)=\widetilde H \quad \text{in } B'_{\rho_0}, \qquad \text{where } \Theta(p):=\varphi(-p,1).
	\end{equation}
We observe that, by~\eqref{ellipticity_phi} and the $(-1)$-homogeneity of $\nabla^2\varphi$, the matrix $\nabla^2 \Theta$ satisfies the ellipticity condition
\[
\nabla^2\Theta(p)\xi\cdot\xi\geq\frac{J_\varphi}{(1+|p|^2)^{\frac32}}|\xi|^2  \quad \text{ for all } p,\xi\in\R^{n-1},
\]
where $J_\varphi$ is the constant in~\eqref{ellipticity_phi}. Moreover, $\|\widetilde H\|_{L^\infty(B'_{\rho_0})}\leq C|B_G|\leq\frac{C}{r}$. By~\eqref{eq:appB_graph} and the previous inequality, the matrix field $\nabla^2\Theta(\nabla g)$ is uniformly elliptic in $B'_{\rho_0}$, with constants depending only on $n$ and $\varphi$, and $\|\nabla^2g\|_{L^\infty(B'_{\rho_0})}+\big\|\nabla\big(\nabla^2\Theta(\nabla g)\big)\big\|_{L^\infty(B'_{\rho_0})}\leq\frac{C}{r}$. In the following steps we repeatedly use Lemma~\ref{lem:Leibniz} in the Euclidean setting on the balls $B'_s$, with $s\in[\frac{\rho_0}{2},\rho_0]$ (see~\cite[Chapter~13, Section~3]{Taylor}), applied to products of the form \begin{equation}\label{06_12_2026_fomrzzzz}
	F(\nabla g)\,\pa^{\gamma_1}\nabla^2g\cdots\pa^{\gamma_\ell}\nabla^2g\;\pa^{\gamma_0}(f\circ X),
\end{equation}
where $F$ is smooth and $f$ is a function on $\pa G$. Since $\|\nabla^2g\|_{L^\infty(B'_{\rho_0})}\leq\frac{C}{r}$, the resulting estimates are linear with respect to the $H^k$-norms of $\nabla^2g$ and $f\circ X$.

\smallskip
\noindent\textit{Step 2.} In the coordinates given by $X$, the metric, the Christoffel symbols and the second fundamental form of $\pa G$ are given by $\delta_{ij}+\pa_ig\,\pa_jg$, $\Gamma^i_{jk}=\frac{\pa_ig\,\pa_{jk}g}{1+|\nabla g|^2}$ and $-\frac{\pa_{ij}g}{\sqrt{1+|\nabla g|^2}}$, respectively. Hence, for every function $f$ on $\pa G$, the components of $\overline\nabla^jf$ are given by $\pa^j(f\circ X)$ plus a sum of products of the form~\eqref{06_12_2026_fomrzzzz} with $\ell\geq1$ and $\sum_{i=1}^\ell(|\gamma_i|+1)+|\gamma_0|=j$; the same holds for $B_G$, with $f\circ X$ replaced by $-\frac{\pa_{ij}g}{\sqrt{1+|\nabla g|^2}}$. Therefore, by Lemma~\ref{lem:Leibniz} in the Euclidean setting and an induction on $k$, for every $s\in[\frac{\rho_0}{2},\rho_0]$ and $1\leq k\leq2m$ we have
\begin{align}
	\|f\circ X\|_{H^k(B'_s)}&\leq C\Big(\|f\|_{H^k(\pa G)}+\|f\|_{L^\infty(\pa G)}\big(1+\|\nabla^2g\|_{H^{k-1}(B'_s)}\big)\Big), \label{eq:appB_back1}\\
	\|B_G\|_{H^{2m}(X(B'_s))}&\leq C\big(1+\|\nabla^2g\|_{H^{2m}(B'_s)}\big). \label{eq:appB_back2}
\end{align}

\smallskip
\noindent\textit{Step 3.} For $k\geq0$ we set $\rho_k:=\frac{\rho_0}{2}\big(1+2^{-k}\big)$, and we prove by induction that, for every $0\leq k\leq2m$,
\begin{equation}\label{eq:appB_claim}
	\|\nabla^2g\|_{H^k(B'_{\rho_k})}\leq C\big(1+\|H^\varphi_G\|_{H^{k}(\pa G)}\big).
\end{equation}
For $k=0$ this follows from~\eqref{eq:appB_graph}. Let $1\leq k\leq2m$ and let $\alpha=e_l+\alpha'$ be a multi-index with $|\alpha|=k$. Applying $\pa^{\alpha'}\pa_l$ to~\eqref{eq:appB_eq}, we get
\[
-\div\big(\nabla^2\Theta(\nabla g)\nabla\pa^\alpha g\big)=\pa^\alpha\widetilde H+\sum_{0<\beta\leq\alpha'}\binom{\alpha'}{\beta}\div\Big(\pa^\beta\big(\nabla^2\Theta(\nabla g)\big)\nabla\pa^{\alpha-\beta}g\Big) \quad \text{in } B'_{\rho_0},
\]
and the interior $W^{2,2}$-estimate~\cite[Theorem~8.8]{GilTru} gives
\begin{equation}\label{eq:appB_GT}
	\begin{split}
		\|\nabla^2\pa^\alpha g\|_{L^2(B'_{\rho_k})}\leq C\Big(&\|\pa^\alpha g\|_{W^{1,2}(B'_{\rho_{k-1}})}+\|\pa^\alpha\widetilde H\|_{L^2(B'_{\rho_{k-1}})}\\
		&+\sum_{0<\beta\leq\alpha'}\Big\|\pa^\beta\big(\nabla^2\Theta(\nabla g)\big)\nabla\pa^{\alpha-\beta}g\Big\|_{W^{1,2}(B'_{\rho_{k-1}})}\Big).
	\end{split}
\end{equation}
By the chain rule, every term of the function $\pa^\beta\big(\nabla^2\Theta(\nabla g)\big)\nabla\pa^{\alpha-\beta}g$ and of its gradient is of the form $F(\nabla g)\,\pa^{\gamma_0}\nabla^2g\cdots\pa^{\gamma_\ell}\nabla^2g$, with $\sum_i|\gamma_i|\leq k-1$. Combining this with Lemma~\ref{lem:Leibniz}, applied in the Euclidean setting, and using~\eqref{eq:appB_back1} with $f=H^\varphi_G$ and $\|H^\varphi_G\|_{L^\infty(\pa G)}\leq C$, we deduce that the right-hand side of~\eqref{eq:appB_GT} is bounded by $C\big(1+\|H^\varphi_G\|_{H^k(\pa G)}+\|\nabla^2g\|_{H^{k-1}(B'_{\rho_{k-1}})}\big)$. Summing over $|\alpha|=k$ and using the induction hypothesis, we obtain~\eqref{eq:appB_claim}.

\smallskip
\noindent\textit{Step 4.} By~\eqref{eq:appB_back2} and~\eqref{eq:appB_claim} with $k=2m$, since $\pa G\cap B_{\rho_{2m}}(x)\subset X(B'_{\rho_{2m}})$, we have $\|B_G\|_{H^{2m}(\pa G\cap B_{\rho_{2m}}(x))}\leq C\big(1+\|H^\varphi_G\|_{H^{2m}(\pa G)}\big)$ for every $x\in\pa G$. Therefore, the conclusion follows from a standard covering argument with balls of radius $\rho_{2m}$ centered on $\pa G$. We observe that, since $\mathcal{H}^{n-1}(\pa G)\leq A$ and $\pa G$ is a Lipschitz graph in each of these balls by Step~1, the number of balls in the covering can be bounded by a constant $C$.
\end{proof}

	\section*{Acknowledgments}
I was supported by the Academy of Finland grant 347550 and by the FNRS through the MIS-Ulysse project F.6002.25. I would like to thank Professor Massimiliano Morini for many fruitful discussions on the topic of this paper, which took place at the University of Jyv\"askyl\"a.
	
\end{document}